\documentclass[12pt,letterpaper]{amsart}
\usepackage[T1]{fontenc}
\usepackage[utf8]{inputenc}
\usepackage{lmodern}
\usepackage[letterpaper,margin=1in,headheight=14pt,headsep=15pt,footskip=14pt]{geometry}
\usepackage{amssymb,mathtools}
\usepackage{booktabs}
\usepackage{microtype}
\usepackage{hyperref}
\hypersetup{
            colorlinks=true,
            linkcolor=red,
            anchorcolor=blue,
            citecolor=green}

\numberwithin{equation}{section}
\newtheorem{theorem}{Theorem}[section]
\newtheorem{lemma}[theorem]{Lemma}
\newtheorem{proposition}[theorem]{Proposition}
\newtheorem{corollary}[theorem]{Corollary}
\theoremstyle{remark}
\newtheorem{remark}[theorem]{Remark}

\newcommand{\C}{\mathbf C}
\newcommand{\R}{\mathbf R}
\newcommand{\N}{\mathbf N}
\newcommand{\e}{\mathrm e}

\DeclareMathOperator{\tr}{tr}

\DeclareMathOperator{\lcm}{lcm}
\newcommand{\Q}{\mathbf Q}
\newcommand{\Z}{\mathbf Z}
\newcommand{\one}{\mathbf 1}

\allowdisplaybreaks[1]

\newtheorem{example}[theorem]{Example}
\theoremstyle{definition}
\newtheorem{hypothesis}[theorem]{Hypothesis}
\newtheorem{conjecture}[theorem]{Conjecture}
\newcommand{\T}{\mathbf T}
\newcommand{\Sf}{\mathfrak S}
\newcommand{\Mfr}{\mathfrak M}
\newcommand{\mfr}{\mathfrak m}
\newcommand{\supp}{\operatorname{supp}}
\newcommand{\htp}{\operatorname{ht}}
\newcommand{\vol}{\operatorname{vol}}
\newcommand{\tsmo}{T_{\mathrm{smo}}}
\newcommand{\sstar}{s_{\ast}}
\newcommand{\dd}{\,\mathrm d}

\hypersetup{
  pdftitle={Birch-Type Results for Homogeneous Forms with Friable Coordinates},
  pdfauthor={Nanxiang Wang},
  pdfsubject={The circle method for homogeneous equations in friable integers},
  pdfkeywords={Birch's theorem, friable integers, diagonal forms, smooth Weyl sums},
  bookmarksdepth=2}

\title[Homogeneous Forms with Friable Coordinates]
{Birch-Type Results for Homogeneous Forms\protect\\ with Friable Coordinates}
\author{Nanxiang Wang}
\thanks{N. X. Wang, School of Mathematics and Statistics, Qingdao University, 308 Ningxia Road, Qingdao, Shandong 266071, P. C. China, \href{mailto:wangnanxiang@qdu.edu.cn}{\texttt{wangnanxiang@qdu.edu.cn}}.}
\date{}

\begin{document}

\begin{abstract}
We count solutions of $F(\mathbf x)=t$ in a Euclidean ball of
radius $B$, with each coordinate nonzero and free of prime factors
exceeding $y$. Here $F$ is an integral form of degree $D\ge3$.
For singular-locus codimension at least $2^{D+1}-3$, a sieve on the
hypersurface gives an asymptotic formula when $\log y/\log B\to1$.
For sufficiently large fixed $A$ we obtain a uniform formula for
$(\log B)^A\le y\le B$ when the codimension exceeds
$(2D+6)2^D-12$. The proof takes high even moments of an
operator integrated over the minor arcs. A dimension estimate
for a cycle of mixed terms treats the complementary case.
The same range holds for a family linear in one block at
codimension $2^{D+1}-3$ and for a nonempty Zariski-open family
of cubics in 24 variables. For $y=B^\eta$ with $0<\eta<1$
fixed, seven pairs suffice for cubic mixed terms
$\sum_i c_i x_i z_i^2$ with $c_i\ne0$.
For diagonal
forms of degrees three through six, respectively, $9,15,25,35$
variables suffice in this full range and $8,12,19,25$ suffice
up to a small fixed power of $B$. The formulae have uniform
additive errors for all integer targets. We also prove a
mean-square formula for nonzero levels, including diagonal cubics
in four variables, and give examples of accumulating families at
smaller friability bounds.
\end{abstract}
\maketitle
\tableofcontents
\newpage

\section{Introduction and main results}\label{sec:intro}

Let $\N=\{1,2,\ldots\}$, put $P^+(1)=1$, and let $P^+(m)$ be the largest
prime factor of $m>1$. For $y\ge1$ write
\[
\mathcal S(y)=\{m\in\N:P^+(m)\le y\},\qquad
\mathcal S_\pm(y)=\{m\in\Z\setminus\{0\}:|m|\in\mathcal S(y)\},
\]
and $\Psi(X,y)=\#(\mathcal S(y)\cap[1,X])$ for real $X\ge0$,
with the count interpreted as zero when $X<1$.
Throughout the paper, $F\in\Z[x_1,\ldots,x_n]$ is a nonzero homogeneous
form of degree $D\ge3$. For real $B\ge2$, $y\ge1$ and $t\in\Z$, define
\begin{align}
N_t(F,y,B)&=\#\{\mathbf x\in\mathcal S_\pm(y)^n:
 F(\mathbf x)=t,\ \|\mathbf x\|_2\le B\},\label{eq:Ndef}\\
M_t(F,B)&=\#\{\mathbf x\in\Z^n:
 F(\mathbf x)=t,\ \|\mathbf x\|_2\le B\}.\label{eq:Mdef}
\end{align}
Thus zero coordinates are permitted only in the unrestricted count.
The norms $\|\cdot\|_2$ and $\|\cdot\|_\infty$ denote the Euclidean and
maximum norms. Unless a different field is specified, dimensions
of algebraic sets are taken over $\C$.
Set
\begin{equation}\label{eq:rank}
\begin{gathered}
 \Sigma_F=\{\mathbf z\in\C^n:\nabla F(\mathbf z)=0\},\\
 r(F)=n-\dim\Sigma_F,\qquad C_D=(D-1)2^{D-1},\qquad K_D=2^{D+1}-4.
\end{gathered}
\end{equation}
The origin belongs to $\Sigma_F$. In particular, $r(F)=n$ when the
projective hypersurface defined by $F$ is nonsingular. For a form
$G$ in a different number of variables we use its own ambient
dimension in defining $r(G)$, with $r(0)=0$.

Birch's condition for a single form is $r(F)>2C_D$ \cite{Birch}.
For the homogeneous problem, Diao and Wurzinger \cite{DW} recently
obtained the smooth Hasse principle for $r(F)>K_D$ by dilated
differencing. We study the additional restriction that every
coordinate be friable. When $\log y/\log B\to1$, the excluded integers have
density zero in $[-B,B]$. This observation alone gives no control
on their frequency among solutions of $F(\mathbf x)=t$. We obtain
such control in two ways. A bound for individual coordinate
fibres handles arbitrary deletions. A sieve for the prime factors
of one coordinate requires less rank when the deleted values
are the nonfriable integers and zero.

The distinction already appears for $y=B/\log B$, which is in
the density-one range even though $y/B\to0$.

For $y=B^\eta$ with $0<\eta<1$ fixed or $y=(\log B)^A$ with
$A>1$ fixed, a positive proportion of the integers must be excluded.
Drappeau and Shao \cite{DS} treated Waring's problem with friable
variables, including the range of large logarithmic powers. Rome
and Yamagishi \cite[Theorem~1.5]{RY} obtained an asymptotic formula
for systems of diagonal equations of degree $D\ge5$ in a positive
cube, subject to a condition on the coefficient matrix, with a
small fixed power as the friability bound. For one diagonal equation we
treat both signs, a sharp Euclidean ball and varying targets. We keep
the friability bound fixed as the sides of the auxiliary rectangles
vary. This permits a common normalization in the passage to the ball.
For general forms we give a sufficient rank condition of
order $D2^D$ for the whole range $(\log B)^A\le y\le B$
with $A$ sufficiently large. The proof applies to singular
hypersurfaces and does not require a diagonal summand.

\subsection{Local factors and notation}
Write $\e(v)=\exp(2\pi i v)$ and $\T=\R/\Z$, with Lebesgue
measure of total mass one. Set $\|\theta\|_\T=\min_{a\in\Z}|\theta-a|$.
A star on a residue sum restricts it to reduced residues. For a prime
$p$ put $\mathbf F_p=\Z/p\Z$ and write $\overline{\mathbf F}_p$
for its algebraic closure. We denote by
$\Z_p$ and $\Q_p$ the $p$-adic integers and numbers, respectively,
and by $v_p$ the valuation normalized by $v_p(p)=1$, with
$v_p(0)=+\infty$. For an integral polynomial $g$ in $m$
variables, define
\begin{align}
A_g(q,a)&=\sum_{\mathbf r\in(\Z/q\Z)^m}
 \e(ag(\mathbf r)/q),\label{eq:complete-def}\\
\Sf_g(t)&=\sum_{q=1}^{\infty}q^{-m}
 \sum_{\substack{a\bmod q\\(a,q)=1}}
 A_g(q,a)\e(-at/q).\label{eq:series-def}
\end{align}
At $q=1$ there is one residue class and its contribution is $1$.
For a real polynomial $h$ and a real-valued weight
$w\in C_c^\infty(\R^m)$, put
\begin{equation}\label{eq:real-def}
\begin{aligned}
 I_{h,w}(\gamma)&=\int_{\R^m}w(\mathbf z)\e(\gamma h(\mathbf z))\dd\mathbf z,\\
 J_{h,w}(\tau)&=\int_\R I_{h,w}(\gamma)\e(-\gamma\tau)\dd\gamma.
\end{aligned}
\end{equation}
We use these expressions in ranges of absolute convergence.
Section~\ref{sec:polylog-proof} uses separate notation for a series
summed first over the reduced numerators at each modulus.
For the ball, the real density is
\begin{equation}\label{eq:ball-density}
J_F(\tau)=\lim_{\delta\downarrow0}\frac1{2\delta}
\vol\{\mathbf z:\|\mathbf z\|_2\le1,\ |F(\mathbf z)-\tau|\le\delta\}.
\end{equation}
Proposition~\ref{prop:real-measure} proves that this limit exists and is
finite for all $\tau\in\R$ whenever $r(F)>K_D$. The level set
may meet the singular locus. Retaining the argument $\tau=t/B^D$
allows targets of the same order as the values of $F$ on the ball.

Unless stated otherwise, a smooth weight is real-valued and compactly
supported. We write
\[
N_t^w(F,y,B)=\sum_{\substack{\mathbf x\in\mathcal S_\pm(y)^n\\F(\mathbf x)=t}}
w(\mathbf x/B),\qquad
M_t^w(F,B)=\sum_{\substack{\mathbf x\in\Z^n\\F(\mathbf x)=t}}w(\mathbf x/B).
\]
Constants in $O$- and $\ll$-notation may depend on parameters displayed
as subscripts. Other fixed data in a statement are understood to remain
fixed. The notation $A\asymp B$ means that each nonnegative quantity is
bounded by a positive constant times the other. All logarithms are natural.
The friability bound $y=y(B)$ limits the prime factors of each
$|x_j|$. When we restrict the targets, $T(B)\ge0$ denotes the
upper bound in $|t|\le T(B)$. A limit along a prescribed function
may depend on that function. In statements uniform over an interval
of $y$, the error is uniform over all choices in that interval.
For example, $y(B)=B^{1/2}$ and $T(B)=B^{D-1}$
impose $P^+(|x_j|)\le B^{1/2}$ on every coordinate and
$|t|\le B^{D-1}$ on the level. The auxiliary parameter $T$ used to define arcs in
Section~\ref{sec:conditional} is independent of $T(B)$.

\subsection{Uniform comparison and its consequences}
Write
\begin{equation}\label{eq:Delta}
E(B,y)=2\bigl(\lfloor B\rfloor-\Psi(B,y)\bigr)+1.
\end{equation}
This is exactly the number of integers in $[-B,B]$ that are zero or
whose absolute values fail to be $y$-friable.

\begin{theorem}[Uniform comparison]\label{thm:comparison}
Suppose
\begin{equation}\label{eq:main-rank}
r(F)>K_D+2,\qquad\text{equivalently}\qquad r(F)\ge2^{D+1}-1.
\end{equation}
There is $K_F>0$ such that, for $B\ge2$, $2\le y\le B$, and every
$t\in\Z$,
\begin{equation}\label{eq:comparison}
0\le M_t(F,B)-N_t(F,y,B)
 \le nK_F E(B,y)B^{n-1-D}.
\end{equation}
Consequently, if $\log y/\log B\to1$, then
\[
N_t(F,y,B)=M_t(F,B)+o_F(B^{n-D})
\]
uniformly for all integer targets $t$.
\end{theorem}

A coordinate restriction can cost two units of rank.
Proposition~\ref{prop:deletions} shows that it suffices to have
$r(F|_{x_j=0})>K_D$ for every $j$.

\begin{samepage}
For projectively nonsingular forms the table gives sufficient
variable counts for the density-one asymptotic. The first two
columns of bounds use coordinate fibres. The third uses the
sieve of Theorem~\ref{thm:sieve}.
\begin{center}
\begin{tabular}{@{}cccc@{}}
\toprule
Degree & $n>2C_D+2$ & $n>K_D+2$ & $n>K_D$\\
\midrule
3 & 19 & 15 & 13\\
4 & 51 & 31 & 29\\
5 & 131 & 63 & 61\\
6 & 323 & 127 & 125\\
\bottomrule
\end{tabular}
\end{center}
\end{samepage}
Put $\omega_F=(r(F)-K_D)/C_D$. The next estimate gives separate
error terms for unrestricted counting and for deleting coordinates
that violate the friability condition.

\begin{theorem}[Weighted asymptotic and moving targets]\label{thm:weighted}
Assume \eqref{eq:main-rank} and let $w\in C_c^\infty((-1,1)^n)$.
For every $0<\varepsilon<\omega_F$ we have
\begin{align}
N_t^w(F,y,B)
={}&\Sf_F(t)J_{F,w}(t/B^D)B^{n-D}\notag\\
&+O_{F,w,\varepsilon}\bigl(B^{n-D-\varepsilon}
       +E(B,y)B^{n-1-D}\bigr),\label{eq:weighted-main}
\end{align}
uniformly for $2\le y\le B$ and all $t\in\Z$. In particular, if
$\log y/\log B\to1$, the error is $o_{F,w}(B^{n-D})$, uniformly in $t$.
The same qualitative conclusion holds for any fixed compactly supported
smooth weight.
\end{theorem}

\begin{corollary}[Sharp balls]\label{cor:ball}
Assume \eqref{eq:main-rank}. For $\kappa,\theta>0$ put
\begin{equation}\label{eq:sharp-exponent}
 X_n(\kappa,\theta)=
 \min\left\{\frac{n\kappa}{n+3+2\kappa},
 \frac{2n\kappa\theta}{(n+3)\theta+(n+2\theta)\kappa}\right\}.
\end{equation}
Write $\xi_F=X_n(\omega_F,\min\{1,\omega_F\})$.
For $0<\varepsilon<\xi_F$, uniformly for $2\le y\le B$ and $t\in\Z$,
\begin{equation}\label{eq:ball-main}
\begin{aligned}
 N_t(F,y,B)
 &=\Sf_F(t)J_F(t/B^D)B^{n-D}\\
 &\quad+O_{F,\varepsilon}\bigl(B^{n-D-\varepsilon}
                         +E(B,y)B^{n-D-1}\bigr).
\end{aligned}
\end{equation}
In particular, if $\log y/\log B\to1$ the error is $o_F(B^{n-D})$.
On $|t|\le T(B)=o(B^D)$, replacing $J_F(t/B^D)$ by $J_F(0)$ costs
a further $o_F(B^{n-D})$.
\end{corollary}

For friability itself one can dispense with the requirement on
coordinate sections. This gives a lower rank threshold at the
cost of a coarser estimate when $y$ is very close to $B$.

\begin{theorem}[Density-one friability]\label{thm:dense}
Suppose $r(F)>K_D$, equivalently $r(F)\ge 2^{D+1}-3$.
Uniformly for $2\le y\le B$ and $t\in\Z$,
\begin{equation}\label{eq:dense}
 N_t(F,y,B)=B^{n-D}\left(
 \Sf_F(t)J_F(t/B^D)+O_F\left(\frac{\log(2B/y)}{\log B}\right)\right).
\end{equation}
For any fixed smooth compactly supported weight the analogous
formula holds with $N_t^w$ and $J_{F,w}$, allowing dependence on
$w$. In particular, both errors are $o(B^{n-D})$ whenever
$\log y/\log B\to1$.
\end{theorem}

The Dickman function $\rho$ is the continuous function on $[0,\infty)$
specified by
\[
\rho(u)=1\quad(0\le u\le1),\qquad
u\rho'(u)+\rho(u-1)=0\quad(u>1).
\]
It is positive for finite $u\ge0$ and satisfies
$\Psi(B,B^{1/u})=\rho(u)B+o_u(B)$ for fixed $u\ge1$ \cite{HT}.

\begin{corollary}[A fixed exponent below one]\label{cor:existence}
Assume \eqref{eq:main-rank}, fix $t\in\Z$, and suppose
$c_{F,t}=\Sf_F(t)J_F(0)>0$. For every fixed $u>1$,
\begin{equation}\label{eq:lower-bound}
\liminf_{B\to\infty}B^{D-n}N_t(F,B^{1/u},B)
\ge c_{F,t}-2nK_F\bigl(1-\rho(u)\bigr).
\end{equation}
In particular,
\begin{equation}\label{eq:order}
N_t(F,B^\eta,B)\asymp_{F,t,\eta} B^{n-D}
\end{equation}
for every fixed
\begin{equation}\label{eq:eta-explicit}
\max\left\{\frac12,\exp\left(-\frac{c_{F,t}}{2nK_F}\right)\right\}
 <\eta<1.
\end{equation}
\end{corollary}

Corollary~\ref{cor:existence} gives the order of magnitude for a
fixed exponent close to one. Determining the leading coefficient
for general $F$ requires further information. For fixed $0<\eta<1$,
Theorem~\ref{thm:conditional} gives the weighted coefficient
$\rho(1/\eta)^n\Sf_F(t)J_{F,w}(t/B^D)$ under a minor-arc hypothesis.

Theorem~\ref{thm:dw} extends the estimates in the preprint
\cite{DW} to a common exceptional set of frequencies for a family
of polynomials. This uniformity controls coordinate
fibres, divisibility conditions and local factors with varying
modulus and phase. A quadratic twist handles the boundary
of the ball. An independent argument using the Weyl estimate of
Browning and Prendiville \cite{BP} gives the same comparison under
$r(F)>2C_D+2$. In this range, writing $\lambda_F=r(F)/C_D$, one
can obtain \eqref{eq:weighted-main} for $\varepsilon<\lambda_F-2$
and \eqref{eq:ball-main} for $\varepsilon<X_n(\lambda_F-2,1)$
without the results of \cite{DW}. The sieve and
Theorem~\ref{thm:dense} likewise have independent proofs for
$r(F)>2C_D$.

\subsection{Diagonal forms over a range of friability bounds}
For $D\ge3$ define
\[
 \sstar(D)=
 \begin{cases}
  7.5907,&D=3,\\
  11.95597,&D=4,\\
  18,&D=5,\\
  24,&D=6,\\
  8D-23.09,&7\le D\le20,\\
  D(\log D+4.20032),&D\ge21.
 \end{cases}
\]
To cover the full range of $y$ we use an even exponent $m_D$.
With $Q_D=D(D+1)$ and $u_j=\min\{2^j,j(j+1)\}$, let
\begin{equation}\label{eq:RD}
 R_D=\min_{1\le j<D}\left\{Q_D-\frac{Q_D-u_j}{D+1-j}\right\},
 \qquad m_D=2\lceil R_D/2\rceil .
\end{equation}
For $3\le D\le9$ these even integers are
$8,14,24,34,46,62,78$, respectively. In degrees three, four and seven
the interpolation in Lemma~\ref{lem:endpoint} reaches an even
integer exactly. The small power loss in that lemma can be
absorbed in the argument for friable sums.

For $B$ sufficiently large and $y>\log B$, define
\[
 H_B=\Psi(B,y),\qquad \sigma_B=1-\frac{\log\log B}{\log y}.
\]
The local factors $\Sf_{F,\sigma}(t)$ and $J_{F,\sigma}(\tau)$
are defined in \eqref{eq:polylog-series} and \eqref{eq:diagonal-tube}.
They correspond to divisibility probabilities $p^{-\sigma}$ and
to the real weight $\sigma^n\prod_j|z_j|^{\sigma-1}$. At $\sigma=1$
they reduce to $\Sf_F(t)$ and $J_F(\tau)$. In $J_{F,\sigma}$ the
second subscript is a real parameter and the region is the unit ball.
For a test weight $w$ we write $J_{F,w,\sigma}$, with
$J_{F,w,1}=J_{F,w}$.

\begin{theorem}[Uniform diagonal asymptotic]\label{thm:polylog}
Let $D\ge3$ and $F(\mathbf x)=\sum_{j=1}^n a_jx_j^D$ with
$a_j\in\Z\setminus\{0\}$. Suppose $n>\sstar(D)$. There exists
$A_0=A_0(D,n)>1$ such that for each fixed $A>A_0$ there is
$\eta_0=\eta_0(D,n,A)>0$ for which
\begin{equation}\label{eq:polylog-main}
 N_t(F,y,B)=\frac{H_B^n}{B^D}
 \bigl(\Sf_{F,\sigma_B}(t)J_{F,\sigma_B}(t/B^D)+o_{F,A}(1)\bigr)
\end{equation}
uniformly for every $t\in\Z$ and every
$(\log B)^A\le y\le B^{\eta_0}$.
If $n>m_D$, we may take $\eta_0=1$.
The local factors converge absolutely. For a fixed $t$ the product
$\Sf_{F,\sigma_B}(t)J_{F,\sigma_B}(0)$ is positive if $F=t$ has
a nonsingular solution in $\Z_p^n$ at every prime and $F=0$ has
a nonzero real solution.
\end{theorem}

For $y=(\log B)^A$ the parameter $\sigma_B$ is exactly $1-1/A$.
Within the stated range, if $\log y/\log\log B\to\infty$, the
two ordinary local factors
may be used, with the normalization $H_B^n/B^D$ unchanged.
Theorem~\ref{thm:diagonal} treats fixed powers uniformly in the
exponent on compact subintervals.

\begin{samepage}
For sufficiently large $A$ the following variable counts suffice
for every integer target.
\begin{center}
\begin{tabular}{@{}ccc@{}}
\toprule
Degree & $(\log B)^A\le y\le B^{\eta_0}$ & $(\log B)^A\le y\le B$\\
\midrule
$3$ & $8$ & $9$\\
$4$ & $12$ & $15$\\
$5$ & $19$ & $25$\\
$6$ & $25$ & $35$\\
$7$ & $33$ & $47$\\
$20$ & $137$ & $391$\\
\bottomrule
\end{tabular}
\end{center}
\end{samepage}
Section~\ref{sec:linear} records a further linear bound for
higher degrees conditional on the moment estimates in Appendix~A
of Wooley's preprint \cite{Wlinear}.

The formula for $A_0$ in \eqref{eq:polylog-A0} uses the constants
in Drappeau and Shao \cite{DS}. A fractional power of each Weyl sum
is reserved for the pointwise estimate. With twice as many factors,
the same argument and Bessel's inequality yield a mean-square
asymptotic over levels when $2n>\sstar(D)$ and $n>D+1$
(Theorem~\ref{thm:almost}). This includes diagonal quintics in ten
variables for sufficiently large logarithmic powers.
For nonzero levels grouping the complete sums by modulus removes
the requirement $n>D+1$ in the mean-square formula. In particular,
four variables suffice for almost all levels of a diagonal cubic
in the first range (Theorem~\ref{thm:grouped}).
Theorem~\ref{thm:split} permits the addition of any integral form
of the same degree in separate variables. Under local solubility
conditions Corollary~\ref{cor:progression} gives a relative
asymptotic on an arithmetic progression of targets.
Corollary~\ref{cor:dense-progression} gives the corresponding
conclusions for general forms in the density-one range.

For $y=(\log B)^A$ with $A>1$ the weighted diagonal double series
converges absolutely exactly when $n(1-1/A)>D+1$. For $n>D+1$
this means $A>n/(n-D-1)$, and for $n\le D+1$ it never holds.
This local condition alone cannot give the asymptotic at each level.
Proposition~\ref{prop:paired-obstruction} exhibits nonsingular
forms for which a family of solutions exceeds the predicted scale,
even when the scale grows and the series converges absolutely.

\subsection{A sufficient condition involving the mixed terms}

For a partition $\mathbf u=(\mathbf x,\mathbf z)$ into two
nonempty blocks form the polynomial
\[
 G=F(\mathbf x,\mathbf z)-F(\mathbf x',\mathbf z)
   -F(\mathbf x,\mathbf z')+F(\mathbf x',\mathbf z').
\]
Theorem~\ref{thm:mixed} proves \eqref{eq:polylog-main} for every
integer $t$ throughout $(\log B)^A\le y\le B$, for sufficiently
large $A$, if
\[
 r(G)>4K_D.
\]
Here $r(G)$ is computed in $2n$ variables. The condition is
unchanged by adding arbitrary forms in the two blocks separately.
The proof uses Cauchy--Schwarz twice to replace the weighted
exponential sum by a fourth root of a sum for $G$. On arcs about
rationals of moderate denominator the loss from the sparsity of
the variables would be too large. We smooth the distribution in
each residue class in the real variable and use a linear mean
value estimate of Drappeau and Shao \cite{DS} to bound the loss
in terms of the denominator and the width of the arc.

\subsection{A rank condition for general forms}
Theorem~\ref{thm:entire} gives \eqref{eq:polylog-main} uniformly for
$(\log B)^A\le y\le B$ and every $t\in\Z$ for sufficiently large
fixed $A$, provided
\[
 r(F)>3K_D+4D2^{D-1}=(2D+6)2^D-12.
\]
In particular, for each fixed $\eta_1>0$ and $\eta_1\le\eta\le1$,
uniformly in $\eta$ and $t$, we have
\[
 N_t(F,B^\eta,B)=\rho(1/\eta)^n\Sf_F(t)J_F(t/B^D)B^{n-D}
                    +o_{F,\eta_1}(B^{n-D}).
\]
An argument independent of \cite{DW} gives the full range under
$r(F)>14C_D$. Here are sufficient ranks in small degrees.
\begin{center}
\begin{tabular}{@{}lrrrr@{}}
\toprule
Degree $D$&3&4&5&6\\
\midrule
Density-one range, Theorem~\ref{thm:dense}&13&29&61&125\\
Full range, Theorem~\ref{thm:entire}&85&213&501&1141\\
Full range without \cite{DW}&113&337&897&2241\\
\bottomrule
\end{tabular}
\end{center}

We partition the variables into two blocks. If both restrictions
have large rank, the trace estimate of
Theorem~\ref{thm:trace} controls the integral on the minor arcs.
Otherwise we use the mixed part of the form, as in the division
into cases for prime variables in \cite[Sections~4--6]{Yam}.
In this case Lemma~\ref{lem:cycle-geometry} converts the rank
of the mixed part into a lower bound for the rank of a form
on a cycle of arbitrarily large even length.

For the family $\sum_{i=1}^s x_i z_i^{D-1}+Q(\mathbf z)$,
Theorem~\ref{thm:linear-block} and the directional derivative test
of Section~\ref{sec:newminor} give the full range
$(\log B)^A\le y\le B$ for sufficiently large fixed $A$ and
$s>K_D$, with no restriction on the integral form
$Q$ of degree $D$. Here $r(F)=s$. For general forms,
Proposition~\ref{prop:marginal} gives the joint friability law
for any set of fewer than $r(F)-K_D$ coordinates.
Corollary~\ref{cor:explicit-eta} gives an explicit lower bound
when the fixed exponent is sufficiently close to one.

\subsection{A rank condition on directional derivatives}
For a partition $(x,z)$ into $s$ and $m$ variables, respectively,
Section~\ref{sec:newminor} proves Hypothesis~\ref{hyp:minor}
using the ranks of the forms $u\cdot\nabla_x F(0,z)$ in $z$.
It suffices, for instance, that the codimension of
\[
 \{(u,z)\in\C^s\times\C^m:\nabla_z(u\cdot\nabla_x F(0,z))=0\}
\]
exceed $K_D$. With two separate shift lengths we obtain the
more flexible criterion in Theorem~\ref{thm:h5-pencil}.
In degree three this test gives the full range of $y$ for a nonempty
Zariski-open family in $24$ variables. For
$P(x)+Q(z)+\sum_{i=1}^s c_i x_i z_i^{D-1}$ with all $c_i\ne0$,
Theorem~\ref{thm:h5-paired} gives another criterion. Seven pairs
suffice in degree three for every fixed $0<\eta<1$, even when
$P=0$ and the rank is seven.

\section{Uniform estimates for polynomials}\label{sec:uniform}

Let $G\in\Z[z_1,\ldots,z_m]$ be a fixed form of degree $D\ge3$. Put
\[
\lambda=\frac{r(G)}{C_D},\qquad c=\frac{m}{2^{D-1}}.
\]
For $\nu\in\Z_{\ge0}^m$ write $|\nu|=\nu_1+\cdots+\nu_m$ and
$\mathbf z^\nu=z_1^{\nu_1}\cdots z_m^{\nu_m}$. The height of a polynomial
$h=\sum_{|\nu|\le D}c_\nu\mathbf z^\nu$ is
$\htp(h)=\max_{|\nu|\le D}|c_\nu|$. We consider integral polynomials
$g_B$ with leading form $G$ subject to the condition
\begin{equation}\label{eq:scaled-height}
h_B(\mathbf z)=B^{-D}g_B(B\mathbf z),\qquad \htp(h_B)\le C,
\end{equation}
where $B\ge2$ and $C$ is fixed. The lower-degree coefficients of $g_B$
may vary with $B$. The target $t$ is unrestricted.

\subsection{The Weyl estimate}
We call
a pair $(q,\alpha)\in\N\times\R$ primitive if there is an integer $a$
with $(a,q)=1$ and $\|q\alpha\|_{\T}=|q\alpha-a|$.

\begin{lemma}[Browning--Prendiville]\label{lem:weyl}
Let $g\in\Z[\mathbf z]$ have leading form $G$, let
$w\in C_c^\infty(\R^m)$, and put $H=\max\{1,\htp(G)\}$. Write
\[
S_{g,w}(\alpha;P)=\sum_{\mathbf z\in\Z^m}
w(\mathbf z/P)\e(\alpha g(\mathbf z)).
\]
For $P\ge2$ and every primitive pair $(q,\alpha)$,
\begin{align}
|S_{g,w}(\alpha;P)|\ll_{D,m,w}
P^m(\log(2P))^c
\biggl(&P^{1-D}+H\|q\alpha\|_{\T}+qP^{-D}\notag\\
&+\min\{H/q,(P^D\|q\alpha\|_{\T})^{-1}\}\biggr)^\lambda.
\label{eq:weyl}
\end{align}
The implied constant is uniform in $G$ with the height dependence
shown, and independent of all lower-degree coefficients of $g$. The reciprocal in \eqref{eq:weyl} is interpreted as $+\infty$
when $\|q\alpha\|_{\T}=0$.
\end{lemma}

\begin{proof}
For a fixed nonnegative $w$ choose $R,M\ge1$ so that
$w_0(\mathbf z)=M^{-1}w(R\mathbf z)$ is supported in
$(-1/4,1/4)^m$ and $\|w_0\|_\infty<1/2$. In
\cite[Definition~3.1]{BP} take the support constant $1/4$ and
the zeroth derivative bound $c_0=1/2$. For $j\ge1$ choose $c_j$
larger than $c_{j-1}$, the norms of all derivatives of order $j$,
and all products $c_i c_{j-i}$ with $0<i<j$. This gives the
required sequence of derivative bounds. Apply
\cite[Remark~3.2 and Lemma~3.3]{BP} to $w_0$ at scale $RP$ and
take the $2^{D-1}$-st root. Since
$S_{g,w}(\alpha;P)=M S_{g,w_0}(\alpha;RP)$ and the bracket in
\eqref{eq:weyl} cannot increase on replacing $P$ by $RP$,
the fixed rescaling costs only a constant depending on $D,m,w$.
After $D-1$ differences the lower-degree terms enter the final
linear phase only through its constant term.
For a real weight $w$, take a nonnegative
$\chi\in C_c^\infty(\R^m)$ equal to one on $\supp w$ and apply the
estimate to $w+\|w\|_\infty\chi$ and $\|w\|_\infty\chi$.
For a complex weight apply this argument to its real and imaginary
parts separately.
\end{proof}

\subsection{Complete sums and real integrals}
\begin{lemma}\label{lem:local-bounds}
Suppose $\lambda>2$. Uniformly for integral $g$ with leading form $G$,
\begin{equation}\label{eq:complete-bound}
q^{-m}|A_g(q,a)|\ll_G q^{-\lambda}(\log(2q))^c
\qquad ((a,q)=1).
\end{equation}
For fixed $w\in C_c^\infty(\R^m)$, uniformly for real $h$ with leading
form $G$ and $\htp(h)\le C$,
\begin{equation}\label{eq:osc-bound}
|I_{h,w}(\gamma)|\ll_{G,C,w}
(1+|\gamma|)^{-\lambda}(\log(2+|\gamma|))^c.
\end{equation}
Consequently, the series and Fourier integral in
\eqref{eq:series-def}--\eqref{eq:real-def} converge absolutely and are
bounded uniformly in $g,h,t,\tau$ within these families.
\end{lemma}

\begin{proof}
Choose a nonnegative $v\in C_c^\infty(\R^m)$ with
$\sum_{\mathbf k\in\Z^m}v(\mathbf u+\mathbf k)=1$ for all $\mathbf u$.
For instance, divide a smooth nonnegative function positive on $[0,1]^m$
and of compact support by the sum of its integer translates.
Periodicity gives
\[
A_g(q,a)=\sum_{\mathbf z\in\Z^m}v(\mathbf z/q)\e(ag(\mathbf z)/q).
\]
For $q\ge2$, apply Lemma~\ref{lem:weyl} at scale $P=q$ with frequency
$a/q$ and denominator $q$. The bracket is $O_G(q^{-1})$, proving
\eqref{eq:complete-bound}. The case $q=1$ is immediate. In particular,
for $Q\ge1$,
\begin{equation}\label{eq:series-tail}
\sum_{q>Q}q^{-m}\sum_{\substack{a\bmod q\\(a,q)=1}}|A_g(q,a)|
\ll_G Q^{2-\lambda}(\log(2Q))^c.
\end{equation}

To prove \eqref{eq:osc-bound} for $|\gamma|\ge2$, put
$P=\lceil|\gamma|^{\lambda+2}\rceil$ and write
$h(\mathbf z)=G(\mathbf z)+\sum_{|\nu|<D}c_\nu\mathbf z^\nu$.
Choose integers $b_{\nu,P}$ with
$|b_{\nu,P}-P^{D-|\nu|}c_\nu|\le1/2$ and put
\[
f_P(\mathbf z)=G(\mathbf z)+\sum_{|\nu|<D}b_{\nu,P}\mathbf z^\nu,
\qquad h_P(\mathbf z)=P^{-D}f_P(P\mathbf z).
\]
On each fixed compact set $K$ we have
$\|h_P-h\|_{C^1(K)}\ll_{G,K}P^{-1}$ and
$\|h_P\|_{C^1(K)}\ll_{G,C,K}1$.
Apply Lemma~\ref{lem:weyl} to $f_P$ with $\alpha=\gamma/P^D$ and $q=1$.
The nearest integer to $\alpha$ is zero, so the pair is primitive.
The bracket in \eqref{eq:weyl} is
\[
\ll_G P^{1-D}+|\gamma|P^{-D}+P^{-D}+|\gamma|^{-1}
\ll_G |\gamma|^{-1}.
\]
Thus
\[
P^{-m}|S_{f_P,w}(\gamma/P^D;P)|
\ll_{G,w}|\gamma|^{-\lambda}(\log(2+|\gamma|))^c.
\]
The normalized sum is a Riemann sum for $I_{h_P,w}(\gamma)$ of mesh
$P^{-1}$. The integrand has first derivatives
$O_{G,C,w}(1+|\gamma|)$ on its fixed support, so the error is
$O_{G,C,w}((1+|\gamma|)/P)$. Replacing $h_P$ by $h$ costs
$O_{G,w}(|\gamma|/P)$. Since $(1+|\gamma|)/P\ll|\gamma|^{-\lambda-1}$,
this proves \eqref{eq:osc-bound} for $|\gamma|\ge2$. The bound for
$|\gamma|<2$ follows by absolute values. Hence, for $Q\ge1$,
\begin{equation}\label{eq:real-tail}
\int_{|\gamma|>Q}|I_{h,w}(\gamma)|\dd\gamma
\ll_{G,C,w}Q^{1-\lambda}(\log(2Q))^c.
\end{equation}
The conclusions follow from \eqref{eq:series-tail} and
\eqref{eq:real-tail}.
\end{proof}

\subsection{A uniform polynomial asymptotic}
\begin{theorem}\label{thm:uniform-polynomial}
Suppose $\lambda>2$ and \eqref{eq:scaled-height} holds. For every fixed
$w\in C_c^\infty(\R^m)$ and $0<\varepsilon<\lambda-2$ one has
\begin{align}
\sum_{\substack{\mathbf z\in\Z^m\\g_B(\mathbf z)=t}}w(\mathbf z/B)
={}&\Sf_{g_B}(t)J_{h_B,w}(t/B^D)B^{m-D}\notag\\
&+O_{G,C,w,\varepsilon}(B^{m-D-\varepsilon}),
\label{eq:poly-asymptotic}
\end{align}
uniformly in $t\in\Z$ and in the indicated family of polynomials.
Moreover,
\begin{equation}\label{eq:L1}
\int_0^1|S_{g_B,w}(\alpha;B)|\dd\alpha\ll_{G,C,w}B^{m-D}.
\end{equation}
\end{theorem}

\begin{proof}
Write $S_B(\alpha)=S_{g_B,w}(\alpha;B)$. Choose $0<\delta<1$ with
$(1-\delta)(\lambda-2)>\varepsilon$, and put $Q=B^{1-\delta}$.
Define
\[
\Mfr(Q)=\bigcup_{\substack{q\le Q\\a\bmod q,\ (a,q)=1}}
\left\{\alpha\in\T:\left\|\alpha-\frac aq\right\|_{\T}
       \le\frac{Q}{qB^D}\right\},
\qquad \mfr(Q)=\T\setminus\Mfr(Q).
\]
The arcs are disjoint for large $B$, since distinct reduced fractions
of denominators $q,q'$ are separated by at least $1/(qq')$ on $\T$
and $Q(q+q')\le2Q^2<B^D$.

On a major arc write $\alpha=a/q+\beta$ and $\gamma=B^D\beta$, so that
$|\gamma|\le Q/q$. For
$W_\gamma(\mathbf u)=w(\mathbf u)\e(\gamma h_B(\mathbf u))$ adopt the
Fourier transform
\[
\widehat W_\gamma(\boldsymbol\xi)=
\int_{\R^m}W_\gamma(\mathbf u)\e(-\boldsymbol\xi\cdot\mathbf u)
\dd\mathbf u.
\]
By \eqref{eq:scaled-height}, every derivative of $h_B$ is bounded
uniformly on $\supp w$. For any integer $M>m$, integration by parts
in a coordinate of largest $|\xi_j|$ gives
\[
|\widehat W_\gamma(\boldsymbol\xi)|
\ll_{G,C,w,M}(1+|\gamma|)^M(1+\|\boldsymbol\xi\|_2)^{-M}.
\]
Poisson summation on the class $\mathbf r\bmod q$ gives
\[
\sum_{\mathbf z\equiv\mathbf r\bmod q} W_\gamma(\mathbf z/B)
=\left(\frac Bq\right)^m
 \sum_{\boldsymbol\ell\in\Z^m}
 \e(\boldsymbol\ell\cdot\mathbf r/q)
 \widehat W_\gamma(B\boldsymbol\ell/q).
\]
Multiply by $\e(ag_B(\mathbf r)/q)$ and sum over $\mathbf r\bmod q$.
The zero frequency contributes the complete sum times
$(B/q)^m I_{h_B,w}(\gamma)$. The remaining frequencies contribute
\[
\ll_{G,C,w,M} B^m
 \left(\frac{q(1+|\gamma|)}B\right)^M
 \sum_{\mathbf 0\ne\boldsymbol\ell\in\Z^m}\|\boldsymbol\ell\|_2^{-M}
 \ll_{G,C,w,M} B^{m-M\delta},
\]
since $q(1+|\gamma|)\le2Q$. Thus
\begin{equation}\label{eq:major-approx}
S_B(a/q+\beta)=\left(\frac Bq\right)^m A_{g_B}(q,a)I_{h_B,w}(\gamma)
 +O_{G,C,w,M}(B^{m-M\delta}).
\end{equation}

For $q\ge1$ and $L\ge1$, define
\begin{align*}
b_{g_B}(q;t)&=q^{-m}\sum_{\substack{a\bmod q\\(a,q)=1}}
 A_{g_B}(q,a)\e(-at/q),\\
J_{h_B,w}(\tau;L)&=\int_{|\gamma|\le L} I_{h_B,w}(\gamma)
 \e(-\gamma\tau)\dd\gamma.
\end{align*}
Writing $\varphi$ for Euler's totient function, we have
\[
\int_{\Mfr(Q)}\dd\alpha
\le 2QB^{-D}\sum_{q\le Q}\frac{\varphi(q)}q\ll Q^2B^{-D}.
\]
Choose $M>m$ so large that $M\delta>2(1-\delta)+\varepsilon$.
Integrating \eqref{eq:major-approx} with $\tau=t/B^D$ gives
\begin{align}
B^{D-m}\int_{\Mfr(Q)}S_B(\alpha)\e(-t\alpha)\dd\alpha
={}&\sum_{q\le Q}b_{g_B}(q;t)J_{h_B,w}(\tau;Q/q)\notag\\
&+O_{G,C,w,M}(Q^2B^{-M\delta}).
\label{eq:major-integrated}
\end{align}
The error from $q>Q$ in completing the sum is
$O_{G,C,w}(Q^{2-\lambda}(\log(2Q))^c)$ by \eqref{eq:series-tail}
and \eqref{eq:osc-bound}. For $q\le Q$, the discarded parts of the
integrals satisfy, by \eqref{eq:complete-bound} and \eqref{eq:real-tail},
\begin{align}
\sum_{q\le Q}|b_{g_B}(q;t)|
\int_{|\gamma|>Q/q}|I_{h_B,w}(\gamma)|\dd\gamma
&\ll (\log(2Q))^{2c}\sum_{q\le Q}q^{1-\lambda}(Q/q)^{1-\lambda}
\notag\\
&\ll Q^{2-\lambda}(\log(2Q))^{2c}.
\label{eq:major-tail}
\end{align}
Hence the right side of \eqref{eq:major-integrated} equals
$\Sf_{g_B}(t)J_{h_B,w}(\tau)+O_{G,C,w,\varepsilon}(B^{-\varepsilon})$.
Taking absolute values in \eqref{eq:major-approx} before integrating
and using Lemma~\ref{lem:local-bounds} also gives
\begin{equation}\label{eq:major-L1}
\int_{\Mfr(Q)}|S_B(\alpha)|\dd\alpha
\ll B^{m-D}\bigl(1+Q^2B^{-M\delta}\bigr)
\ll B^{m-D}.
\end{equation}

For the minor arcs, apply Dirichlet approximation with
$R=\lfloor B^{D/2}\rfloor$. For every $\alpha$ there are coprime
$a,q$ such that
\[
1\le q\le R,\qquad |q\alpha-a|\le R^{-1}\ll B^{-D/2}.
\]
For large $B$ this gives a primitive pair. Write $\beta=\alpha-a/q$.
The first three terms in the bracket of \eqref{eq:weyl} are
$O_G(B^{-D/2})$, since $D\ge3$. The remaining term is
$\ll_G q^{-1}(1+B^D|\beta|)^{-1}$, whence
\begin{equation}\label{eq:balanced-weyl}
|S_B(\alpha)|\ll_{G,w}B^m(\log(2B))^c
\left(B^{-D\lambda/2}+q^{-\lambda}(1+B^D|\beta|)^{-\lambda}\right).
\end{equation}
The pointwise estimate \eqref{eq:balanced-weyl} is valid for every
positive rank and is independent of the lower coefficients.
For the integration we now use $\lambda>2$.
Integrate the first term over the whole circle. For the second term
we sum the nonnegative majorants over all approximants, allowing
overlap. For $q>Q$, we extend the integral in $\gamma=B^D\beta$ to
$\R$. For $q\le Q$, membership in $\mfr(Q)$ forces $|\gamma|>Q/q$.
After division by $B^{m-D}(\log(2B))^c$ the second term contributes
\begin{align*}
&\ll\sum_{q>Q}q^{1-\lambda}
 +\sum_{q\le Q}q^{1-\lambda}
       \int_{|\gamma|>Q/q}(1+|\gamma|)^{-\lambda}\dd\gamma\\
&\ll Q^{2-\lambda}+\sum_{q\le Q}q^{1-\lambda}(Q/q)^{1-\lambda}
 \ll Q^{2-\lambda}.
\end{align*}
Consequently,
\begin{equation}\label{eq:minor-L1}
\int_{\mfr(Q)}|S_B(\alpha)|\dd\alpha
\ll_{G,w}B^{m-D}(\log(2B))^c
\left(B^{-D(\lambda-2)/2}+Q^{2-\lambda}\right).
\end{equation}
Both $D(\lambda-2)/2$ and $(1-\delta)(\lambda-2)$ exceed
$\varepsilon$. The minor arcs therefore contribute
$O_{G,w,\varepsilon}(B^{m-D-\varepsilon})$.
Orthogonality and the evaluation of \eqref{eq:major-integrated}
prove \eqref{eq:poly-asymptotic}. All bounds are uniform in $t$,
since the target phases have modulus one. For \eqref{eq:L1} take
$\varepsilon=(\lambda-2)/2$ in \eqref{eq:major-L1}
and \eqref{eq:minor-L1}, so that $\delta$ and $M$ may be chosen
in terms of $G$ alone. Enlarging the constants covers bounded $B$.
\end{proof}

\begin{corollary}[Uniform counting bound]\label{cor:uniform-count}
If $r(G)>2C_D$ and \eqref{eq:scaled-height} holds, then
\begin{equation}\label{eq:uniform-count}
\#\{\mathbf z\in[-B,B]^m\cap\Z^m:g_B(\mathbf z)=t\}
\ll_{G,C} B^{m-D}
\end{equation}
uniformly in $t$ and the lower-degree coefficients.
\end{corollary}
\begin{proof}
Take a fixed nonnegative smooth weight at least one on $[-1,1]^m$.
Orthogonality and \eqref{eq:L1} give the assertion.
\end{proof}

\subsection{A wider rank range by dilated differencing}\label{sec:dw}

Put
\[
K_D=2^{D+1}-4,\qquad \omega_G=\frac{r(G)-K_D}{C_D}.
\]
We adapt the dilated differencing argument of Diao and Wurzinger
\cite[Sections~2--4]{DW} to the family \eqref{eq:scaled-height}.
The key point is that the exceptional set of frequencies in their
argument can be chosen independently of the lower-degree coefficients.
This allows us to take suprema before integrating and, in particular,
to estimate local factors even when the polynomial varies with the
modulus or frequency. We also allow a real quadratic phase in the
minor-arc estimate. For $v\in\R$ define
\begin{align*}
 S^{(v)}_{g_B,w}(\alpha;B)
 &=\sum_{\mathbf x\in\Z^m}w(\mathbf x/B)
   \e\bigl(\alpha g_B(\mathbf x)+v\|\mathbf x/B\|_2^2\bigr),\\
 U_B(\alpha)&=B^{-m}\sup_{g_B}\sup_{v\in\R}
    |S^{(v)}_{g_B,w}(\alpha;B)|,
\end{align*}
where $g_B$ ranges over \eqref{eq:scaled-height}. For fixed $B$ and
$C$ there are only finitely many such polynomials. We take
$C\ge\htp(G)$. Since the sum is periodic in $v$ with period $B^2$,
the supremum may be taken over a compact interval and $U_B$ is
continuous.

\begin{theorem}\label{thm:dw}
Suppose $r(G)>K_D$. For the family \eqref{eq:scaled-height} and every
fixed $w\in C_c^\infty(\R^m)$, formula \eqref{eq:poly-asymptotic}
holds for every $0<\varepsilon<\omega_G$, uniformly in $g_B$ and
$t\in\Z$. The bounds \eqref{eq:L1} and \eqref{eq:uniform-count}
hold in the same rank range. For the minor arcs $\mfr(Q)$ defined
in the proof of Theorem~\ref{thm:uniform-polynomial}, we have
\begin{equation}\label{eq:dw-minor}
\int_{\mfr(Q)} U_B(\alpha)\dd\alpha
 \ll_{G,C,w,\nu} B^{-D+\nu}Q^{-\omega_G}
 \qquad (1\le Q\le B,\ \nu>0).
\end{equation}

Let $g$ run over all integral polynomials with leading form $G$, and
$h$ over all real polynomials with leading form $G$ and $\htp(h)\le C$.
For every $\nu>0$ and $Y\ge1$ we have
\begin{align}
\sum_{Y<q\le2Y}q^{-m}
  \sum_{\substack{a\bmod q\\(a,q)=1}}\sup_g |A_g(q,a)|
 &\ll_{G,\nu}Y^{-\omega_G+\nu},\label{eq:dw-series}\\
\int_{Y<|\gamma|\le2Y}\sup_h |I_{h,w}(\gamma)|\dd\gamma
 &\ll_{G,C,w,\nu}Y^{-\omega_G+\nu}.\label{eq:dw-real}
\end{align}
In particular, the series and integral in
\eqref{eq:series-def}--\eqref{eq:real-def} converge absolutely and
are bounded uniformly in $g,h,t,\tau$.
\end{theorem}

\begin{proof}
Write $r=r(G)$. In the proof, implied constants may depend on
$G,C,w$.

\emph{Large values.}
We show that some constant $C_*>0$ satisfies
\begin{equation}\label{eq:dw-large}
\operatorname{meas}\{\alpha\in\T:U_B(\alpha)>C_*T^{-r}\}
 \ll_\nu B^{-D+\nu}T^{K_D}
 \qquad (1\le T\le B^{1/4})
\end{equation}
for every $\nu>0$. Here $\operatorname{meas}$ is Lebesgue measure
on $\T$ of total mass one. We give the details of the uniformity
needed in applying \cite[Propositions~2.1 and 3.1]{DW}.

Set $H_i=T^{2^i}$ for $0\le i\le D-2$. Let $k$ be the largest such
index with $H_k\le\sqrt B$, and put $P=(B/H_k)^2$. The restriction
$T\le B^{1/4}$ ensures $H_1\le\sqrt B$, so that $k\ge1$.
Use the set
$\mathcal Q$ of denominators
\[
q=p m_1\cdots m_k,\qquad P<p\le2P,\qquad
 \frac{B}{2H_i}<m_i\le\frac B{H_i}\quad(1\le i\le k),
\]
where $p,m_1,\ldots,m_k$ are primes.
By the covering estimate in the proof of
\cite[Proposition~3.1, equations (3.2)--(3.7)]{DW}, the set of
$\alpha$ for which there is no reduced fraction $a/q$ with
$q\in\mathcal Q$ and $\|\alpha-a/q\|_{\T}\le B^{-D}$ has measure
$\ll_\nu B^{D+\nu}/R_k^2$, where
\[
R_j=\left(\frac{B}{H_j}\right)^2\prod_{i=1}^j\frac B{H_i}
    =B^{j+2}T^{-(2^{j+2}-2)}.
\]
Since $R_j/R_{j-1}=B/H_j^2<1$ for $j>k$, we have
$R_k\ge R_{D-2}=B^DT^{-(2^D-2)}$. Thus the uncovered set has
measure $\ll_\nu B^{-D+\nu}T^{K_D}$.

For a covered frequency write $\alpha=a/q+\beta$ modulo one,
$|\beta|\le B^{-D}$. Start with
\[
 g_0=g_B,\qquad w_0(\mathbf z)=w(\mathbf z)
 \e(\beta B^D h_B(\mathbf z)),\qquad \alpha_0=a/q.
\]
Keep the twist $\psi_0(\mathbf x)=v\|\mathbf x/B\|_2^2$ separate.
For $1\le i\le k$ and $\mathbf u_i\in\Z^m$ with
$\|\mathbf u_i\|_\infty<H_i$, define
\begin{align*}
 g_i(\mathbf x)&=
 \frac{g_{i-1}(\mathbf x+m_i\mathbf u_i)-g_{i-1}(\mathbf x)}{m_i},
 &\alpha_i&=m_i\alpha_{i-1},\\
 w_i(\mathbf z)&=w_{i-1}(\mathbf z+m_i\mathbf u_i/B)
                  \overline{w_{i-1}(\mathbf z)},\\
 \psi_i(\mathbf x)&=\psi_{i-1}(\mathbf x+m_i\mathbf u_i)
                 -\psi_{i-1}(\mathbf x).
\end{align*}
All $g_i$ are integral polynomials of degree at most $D-i$.
Their homogeneous parts $G_i$ of degree $D-i$ satisfy
$G_0=G$ and $G_i=\mathbf u_i\cdot\nabla G_{i-1}$, even when
$G_i$ vanishes. The supports of all $w_i$ lie in $\supp w$.
By \eqref{eq:scaled-height} and $|\beta|B^D\le1$, their derivatives
through order $m+1$ are bounded uniformly in the shifts and $g_B$.

For a form $H$ let $s_p(H)$ denote the dimension over
$\overline{\mathbf F}_p$ of the affine locus $\nabla H=0$ after
reduction modulo $p$, with $s_p(0)=m$. Put
\[
 \Sigma_i=B^{-m}\sum_{\mathbf x\in\Z^m}
 w_i(\mathbf x/B)\e\bigl(\alpha_i g_i(\mathbf x)+\psi_i(\mathbf x)\bigr).
\]
We prove by descending induction that
$|\Sigma_i|\ll H_i^{s_p(G_i)-m}$.
At $i=k$ we have $\alpha_k=a/p$, $p\ge B$ and
$\sqrt p/B\le\sqrt2/H_k$. Since $k\ge1$, the polynomial
$\psi_k(\mathbf x)=\theta_0+\boldsymbol\theta\cdot\mathbf x$
is at most linear, and $\boldsymbol\theta=\mathbf 0$ when $k\ge2$.
Choose $\mathbf b,\mathbf l\in\Z^m$ such that
\[
 \boldsymbol\xi=\boldsymbol\theta-a\mathbf b/p-\mathbf l,
 \qquad \|\boldsymbol\xi\|_\infty\le (2p)^{-1}.
\]
This is possible since $p\nmid a$. In $\Sigma_k$ replace $g_k$ by
$g_k+\mathbf b\cdot\mathbf x$ and $w_k(\mathbf z)$ by
$w_k(\mathbf z)\e(\theta_0+B\boldsymbol\xi\cdot\mathbf z)$,
omitting $\psi_k$ from the phase. This preserves the sum and the
form $G_k$ of degree $D-k\ge2$. The new weight has the same uniform
derivative bounds since $B\|\boldsymbol\xi\|_\infty\le1/2$.
Thus \cite[Lemma~2.3]{DW}, which is uniform in all lower-degree
coefficients, gives $|\Sigma_k|\ll(\sqrt p/B)^{m-s_p(G_k)}$.
If $G_k$ vanishes modulo $p$, the trivial bound suffices.

For $i\ge1$ the Cauchy--Schwarz argument of \cite[Lemma~2.2]{DW}
applies to the twisted summand since the shifted product replaces
$\psi_{i-1}$ by $\psi_i$ and leaves the support bound unchanged.
Using the induction hypothesis and \cite[Lemma~2.4]{DW} gives
\[
 |\Sigma_{i-1}|^2
 \ll H_i^{-m}\sum_{\|\mathbf u_i\|_\infty<H_i}
 H_i^{s_p(\mathbf u_i\cdot\nabla G_{i-1})-m}
 \ll H_i^{s_p(G_{i-1})-m}.
\]
Indeed, $m_iH_i\le B$, $H_i<p/2$ for large $B$, and $G_{i-1}$
has prescribed degree $D-i+1\ge3$ or is zero. Since $H_i=H_{i-1}^2$,
this proves the induction step. For all sufficiently large primes
$p$, the fixed form $G$ has $s_p(G)=m-r$, as in
\cite[proof of Proposition~2.1]{DW}. We conclude that
$B^{-m}|S^{(v)}_{g_B,w}(\alpha;B)|=|\Sigma_0|\ll T^{-r}$
for every $g_B$ and every $v$ on the same covered set. This proves
\eqref{eq:dw-large}.

\emph{Minor arcs.}
For $1\le Q\le B$ take the arcs $\Mfr(Q),\mfr(Q)$ of the proof of
Theorem~\ref{thm:uniform-polynomial}, with radii $Q/(qB^D)$.
The pointwise bound \eqref{eq:balanced-weyl} uses no lower bound
on $\lambda$. For irrational $\alpha$, choose integers $l_j$ with
$l_j\alpha\to v/B^2$ in $\T$. Apply that bound to
$g_B(\mathbf x)+l_j\|\mathbf x\|_2^2$, which has the same leading
form since $D\ge3$. Lemma~\ref{lem:weyl} is independent of the
lower-degree coefficients, so letting $j\to\infty$ in the finite
sum gives the same bound for $S^{(v)}_{g_B,w}(\alpha;B)$.
In the Dirichlet approximation there, either $q>Q$ or
$qB^D|\beta|>Q$ on $\mfr(Q)$. Since $U_B$ is continuous and
$\mfr(Q)$ is open, it follows that
\[
\sup_{\alpha\in\mfr(Q)} U_B(\alpha)
 \ll (\log(2B))^c Q^{-r/C_D}.
\]
Increase $C_*$ if necessary so that $U_B\le C_*$ everywhere, and let
$V$ be the supremum on these minor arcs. For
$C_* B^{-r/4}\le u\le V$, take $T=(C_*/u)^{1/r}$ in
\eqref{eq:dw-large}. Integrating the distribution function and
using $K_D/r<1$, we obtain
\begin{align*}
\int_{\mfr(Q)} U_B(\alpha)\dd\alpha
 &\ll_\nu B^{-r/4}
  + B^{-D+\nu/2}\int_0^V u^{-K_D/r}\dd u\\
 &\ll_\nu B^{-D+\nu}Q^{-\omega_G}.
\end{align*}
Indeed, $V^{1-K_D/r}\ll(\log(2B))^c Q^{-\omega_G}$, and
\[
 \frac r4-D-\omega_G
 =\frac{K_D}4-D+(r-K_D)\left(\frac14-\frac1{C_D}\right)>0
\]
since $K_D\ge4D$ and $C_D>4$ for $D\ge3$. This proves
\eqref{eq:dw-minor}. The remaining arguments use only the case $v=0$. In both local
estimates we first realize a family of local factors as normalized
sums at a common, larger scale. This is why the supremum in
\eqref{eq:dw-minor} is taken before integration.

\emph{Arithmetic factors.}
To prove \eqref{eq:dw-series}, take $Y$ large, $B=Y^2$, $Q=Y/2$
and a fixed nonnegative $w$ of integral one. For each reduced
$a/q$ with $Y<q\le2Y$, choose an integral polynomial $g$ attaining
the supremum in \eqref{eq:dw-series}. This is possible because
the lower-degree coefficients may be reduced modulo $q$.
Choose their representatives in $[0,q)$, so the rescaled polynomial
$h_B$ has height bounded in terms of $G$ alone. On $\supp w$ these
polynomials are uniformly bounded. Thus for some fixed $b>0$,
$|I_{h_B,w}(\gamma)|\ge1/2$ whenever $|\gamma|\le b$.
The Poisson calculation leading to \eqref{eq:major-approx}, with
$q(1+|\gamma|)/B\ll Y^{-1}$, gives for every integer $M>m$
\[
 q^{-m}\sup_g |A_g(q,a)|
 \ll_M U_B(a/q+\gamma/B^D)+Y^{-M}
 \qquad (|\gamma|\le b).
\]
The intervals of radius $bB^{-D}$ about these fractions are disjoint
and contained in $\mfr(Q)$. Indeed, distinct reduced fractions with
denominators at most $2Y$ have distance at least $(2Y)^{-2}$,
whereas $(Q+2b)B^{-D}=o(Y^{-2})$.
Integrating in $\gamma$ and summing, we bound the left side of
\eqref{eq:dw-series} by
\[
 \ll_M B^D\int_{\mfr(Q)} U_B(\alpha)\dd\alpha+Y^{2-M}
 \ll_{M,\nu}Y^{-\omega_G+\nu}+Y^{2-M},
\]
by \eqref{eq:dw-minor} with $\nu/2$. Choose $M>2+\omega_G$ as well.
The auxiliary weight here can be fixed in terms of $m$ alone.

\emph{Real factors.}
Fix $L>2+\omega_G$ and now use $B=Y^L$, $Q=Y/2$. For each admissible
$h$, the rounding argument of Lemma~\ref{lem:local-bounds} at scale
$B$ gives an integral polynomial $g_B$ with leading form $G$ and
$\htp(h_B)\le C+1$. The Riemann sum and the change of phase there give
\[
 |I_{h,w}(\gamma)|\le U_B(\gamma/B^D)+O_{G,C,w}(Y/B)
 \qquad (Y<|\gamma|\le2Y),
\]
where $U_B$ uses the enlarged height bound. This majorant is
independent of $h$. The supremum on the left is measurable by
continuity in the coefficients on a compact set. The frequencies
$\gamma/B^D$ lie outside the arc at zero since $|\gamma|>Q$,
and outside all other arcs since $(2Y+Q)B^{-D}<1/Q$ for large $Y$.
Their parametrization modulo one is injective. Thus the left side
of \eqref{eq:dw-real} is
\[
 \ll B^D\int_{\mfr(Q)} U_B(\alpha)\dd\alpha+Y^2/B
 \ll_\nu Y^{-\omega_G+\nu},
\]
on using \eqref{eq:dw-minor} with $\nu/L$. Bounded $Y$ is covered
by the trivial estimates in both \eqref{eq:dw-series} and
\eqref{eq:dw-real}.

\emph{Completion of the asymptotic formula.}
For $0<\nu<\omega_G$, summing \eqref{eq:dw-series} and
\eqref{eq:dw-real} over dyadic intervals gives the corresponding tails
beyond $Y$ with bound $O_\nu(Y^{-\omega_G+\nu})$.
This proves absolute convergence, including uniform bounds on the
full series and integral. Given $0<\varepsilon<\omega_G$, choose
$0<\delta<1$ and $\nu>0$ so small that
$(1-\delta)(\omega_G-2\nu)>\varepsilon$ and
$(1-\delta)\omega_G-\nu>\varepsilon$. Put $Q=B^{1-\delta}$.
The Poisson calculation through \eqref{eq:major-integrated} still
applies. With $M>m$ and $M\delta>2(1-\delta)+\varepsilon$,
its normalized error is $O(B^{-\varepsilon})$.

For $q>Q$ the normalized truncation error is
$O_\nu(Q^{-\omega_G+\nu})$. For $q\le Q$, group the omitted
integrals $|\gamma|>Q/q$ according to $V\le q<2V$, where $V$ runs
over powers of two. For each block the absolute contribution is
\[
 \ll_\nu V^{-\omega_G+\nu}(Q/V)^{-\omega_G+\nu}
 =Q^{-\omega_G+\nu},
\]
using the full integral bound when $V>Q/2$. Summation gives
$O_\nu(Q^{-\omega_G+2\nu})$. Finally \eqref{eq:dw-minor} bounds the
normalized minor-arc contribution by $O_\nu(B^\nu Q^{-\omega_G})$.
These errors are all $O_{G,C,w,\varepsilon}(B^{-\varepsilon})$,
uniformly in $t$. Orthogonality gives \eqref{eq:poly-asymptotic}.
Taking absolute values in \eqref{eq:major-approx} and integrating,
the uniform absolute convergence just proved gives
\eqref{eq:major-L1}. Combining this with \eqref{eq:dw-minor} for
a fixed admissible choice of parameters depending only on $G$ proves
\eqref{eq:L1}. The smooth majorant used in
Corollary~\ref{cor:uniform-count} now gives \eqref{eq:uniform-count}.
\end{proof}

The next result allows us to take fractional powers before integrating.
We shall use $b=1/4$ for the fourfold product in Section~\ref{sec:mixed}
and $b=1/2$ for the linear family in Theorem~\ref{thm:linear-block}.

\begin{corollary}[Fractional moments]\label{cor:fractional}
Let $0<b\le1$, put $r=r(G)$, and suppose $br>K_D$. Write
$\kappa_b=(br-K_D)/C_D$. With $U_B$, $g$ and $h$ as in
Theorem~\ref{thm:dw}, for every $\nu>0$, $1\le Q\le B$ and $Y\ge1$
we have
\begin{align}
 \int_{\mfr(Q)} U_B(\alpha)^b\dd\alpha
 &\ll B^{-D+\nu}Q^{-\kappa_b},\label{eq:fractional-minor}\\
 \sum_{Y<q\le2Y}\sum_{\substack{a\bmod q\\(a,q)=1}}
   \sup_g\bigl(q^{-m}|A_g(q,a)|\bigr)^b
 &\ll Y^{-\kappa_b+\nu},\label{eq:fractional-series}\\
 \int_{Y<|\gamma|\le2Y}\sup_h |I_{h,w}(\gamma)|^b\dd\gamma
 &\ll Y^{-\kappa_b+\nu}.\label{eq:fractional-real}
\end{align}
The implied constants may depend on $G,C,w,b,\nu$, and in
\eqref{eq:fractional-series} only on $G,b,\nu$.
If $br>2C_D$, all three bounds follow independently of \cite{DW}
with $\kappa_b=b\lambda-2$.
\end{corollary}

\begin{proof}
Let $V=\sup_{\alpha\in\mfr(Q)} U_B(\alpha)$. As in the proof of
Theorem~\ref{thm:dw}, we have $V\ll(\log(2B))^c Q^{-r/C_D}$.
Integrating the distribution function with weight $bu^{b-1}$,
we use the trivial measure bound for $u\le C_*B^{-r/4}$ and
\eqref{eq:dw-large} with $T=(C_*/u)^{1/r}$ above this threshold.
Since $b>K_D/r$, this gives
\begin{align*}
 \int_{\mfr(Q)} U_B(\alpha)^b\dd\alpha
 &\ll B^{-br/4}+B^{-D+\nu/2}
             \int_0^V u^{b-1-K_D/r}\dd u\\
 &\ll B^{-br/4}+B^{-D+\nu/2}V^{b-K_D/r}
 \ll B^{-D+\nu}Q^{-\kappa_b}.
\end{align*}
Here $br/4-D>\kappa_b$ since $K_D\ge4D$ and $C_D>4$.

For the local estimates we may suppose that $Y$ is large.
Use $Q=Y/2$ and first take $B=Y^2$ and the fixed auxiliary weight
of integral one used in the proof of \eqref{eq:dw-series}. Reducing
the lower-degree coefficients modulo $q$ and applying the same Poisson
estimate gives, for $Y<q\le2Y$, $(a,q)=1$ and $|\gamma|\le b_0$
with some fixed $b_0>0$,
\[
 \sup_g\bigl(q^{-m}|A_g(q,a)|\bigr)^b
 \ll_M U_B(a/q+\gamma/B^D)^b+Y^{-Mb}.
\]
We used $(x+y)^b\le x^b+y^b$ for $x,y\ge0$. The intervals in
$\alpha$ are disjoint and contained in $\mfr(Q)$. Integrating in
$\gamma$ and summing over the fractions bounds the left side of
\eqref{eq:fractional-series} by
\[
 \ll_M B^D\int_{\mfr(Q)} U_B(\alpha)^b\dd\alpha+Y^{2-Mb}
 \ll_M Y^{-\kappa_b+\nu},
\]
by \eqref{eq:fractional-minor} with $\nu/2$ and an integer $M>m$
such that $Mb>2+\kappa_b$.

For \eqref{eq:fractional-real}, take $B=Y^L$ with
$L>1+(1+\kappa_b)/b$. For every admissible $h$, rounding the
coefficients at scale $B$ and estimating the Riemann sum as in
the proof of \eqref{eq:dw-real} gives, for $Y<|\gamma|\le2Y$,
\[
 \sup_h |I_{h,w}(\gamma)|^b
 \ll U_B(\gamma/B^D)^b+(Y/B)^b .
\]
The same $U_B$ with height bound $C+1$ works for all $h$. Integrating
and using \eqref{eq:fractional-minor} with $\nu/L$ bounds the left
side of \eqref{eq:fractional-real} by
\[
 \ll B^D\int_{\mfr(Q)} U_B(\alpha)^b\dd\alpha+Y^{1+b-Lb}
 \ll Y^{-\kappa_b+\nu}.
\]

Finally, if $b\lambda>2$, the approximation by integral quadratic
phases used after \eqref{eq:dw-large} extends
\eqref{eq:balanced-weyl} to the supremum defining $U_B$ for
irrational $\alpha$, using only Lemma~\ref{lem:weyl}.
Raise the resulting bound to the power $b$ and integrate as in
\eqref{eq:minor-L1}, replacing $\lambda$ by $b\lambda$ and $c$ by
$bc$. This gives
\[
 \int_{\mfr(Q)} U_B(\alpha)^b\dd\alpha
 \ll B^{-D}(\log(2B))^{bc}
       \bigl(B^{-D(b\lambda-2)/2}+Q^{2-b\lambda}\bigr).
\]
Since $Q\le B$, this proves \eqref{eq:fractional-minor} with
$\kappa_b=b\lambda-2$. The local bounds in this case follow directly
by raising \eqref{eq:complete-bound} and \eqref{eq:osc-bound}
to the power $b$ and summing or integrating over the indicated intervals.
\end{proof}

\section{Coordinate fibres and exceptional sets}\label{sec:fibres}

\begin{lemma}[Rank under restriction]\label{lem:rank-drop}
For $G_j=F|_{x_j=0}$, viewed as a form in $n-1$ variables,
\begin{equation}\label{eq:rank-drop}
r(G_j)\ge r(F)-2.
\end{equation}
If $G_j$ is identically zero, its rank is understood to be zero.
\end{lemma}
\begin{proof}
The singular locus of $G_j$ identifies with
\[
Z_j=\{\mathbf x\in\C^n:x_j=0,\ \partial_iF(\mathbf x)=0\ (i\ne j)\}.
\]
Each irreducible component $Z$ of $Z_j$ is a cone containing the origin.
If $\partial_jF$ vanishes identically on $Z$, then $Z\subseteq\Sigma_F$.
Otherwise its zero set on $Z$ contains the origin and has dimension
at least $\dim Z-1$ by the principal ideal theorem. This zero set lies
in $\Sigma_F$. Thus $\dim Z_j\le\dim\Sigma_F+1$ and
\[
r(G_j)=n-1-\dim Z_j\ge n-2-\dim\Sigma_F=r(F)-2.
\]
\end{proof}

\begin{proposition}[Deletion of coordinate values]\label{prop:deletions}
Suppose $r(G_j)>K_D$ for $1\le j\le n$. There is $K_F>0$ such that
for every $B\ge2$,
\begin{equation}\label{eq:fibre-bound}
\sup_{\substack{1\le j\le n\\a,t\in\Z,\ |a|\le B}}
\#\{\mathbf x\in[-B,B]^n\cap\Z^n:x_j=a,\ F(\mathbf x)=t\}
\le K_F B^{n-1-D}.
\end{equation}
For sets $E_j\subseteq[-B,B]\cap\Z$, deleting every point whose
$j$th coordinate lies in $E_j$ for some $j$ removes at most
\begin{equation}\label{eq:deletions}
K_F B^{n-1-D}\sum_{j=1}^n\#E_j
\end{equation}
solutions of $F(\mathbf x)=t$ from any subset of $[-B,B]^n\cap\Z^n$.
\end{proposition}
\begin{proof}
Fix $j$ and $a\in\Z$ with $|a|\le B$. Let $\iota_{j,a}$ insert $a$ as
the $j$th coordinate of an $(n-1)$-tuple, and put $g_{B,a}=F\circ\iota_{j,a}$.
The leading form is $G_j$, and
\[
B^{-D}g_{B,a}(B\mathbf z)
=F(z_1,\ldots,z_{j-1},a/B,z_j,\ldots,z_{n-1})
\]
has height bounded in terms of $F$. Apply
\eqref{eq:uniform-count} in Theorem~\ref{thm:dw} and take
the maximum of the $n$
resulting constants. Summing \eqref{eq:fibre-bound} over the excluded
values in each coordinate gives \eqref{eq:deletions}.
\end{proof}

\begin{proof}[Proof of Theorem~\ref{thm:comparison}]
Condition \eqref{eq:main-rank} and Lemma~\ref{lem:rank-drop} imply the
hypotheses of Proposition~\ref{prop:deletions}. In every coordinate
there are exactly $E(B,y)$ excluded integers. The Euclidean ball is
contained in the cube, so \eqref{eq:deletions} gives
\eqref{eq:comparison}. The Dickman estimate \cite[Theorem~1.1]{HT}
gives $\Psi(B,y)=B+o(B)$ when $\log y/\log B\to1$, whence
$E(B,y)=o(B)$.
\end{proof}

\begin{proof}[Proof of Theorem~\ref{thm:weighted}]
For weights supported in $(-1,1)^n$, Proposition~\ref{prop:deletions}
gives
\[
|M_t^w(F,B)-N_t^w(F,y,B)|
\le nK_F\|w\|_\infty E(B,y)B^{n-1-D}.
\]
Theorem~\ref{thm:dw} with $g_B=h_B=F$ evaluates
$M_t^w(F,B)$ with error $O_{F,w,\varepsilon}(B^{n-D-\varepsilon})$
for each $0<\varepsilon<\omega_F$. Combining the two bounds gives
\eqref{eq:weighted-main}. For a general compactly supported smooth
weight, choose a fixed $R\ge1$ with $\supp w\subseteq[-R,R]^n$.
The same deletion argument in $[-RB,RB]^n$ gives an error
$O_{F,w,R}(E(RB,y)B^{n-1-D})$. If $\log y/\log B\to1$, then
$\log y/\log(RB)\to1$ and $E(RB,y)=o(B)$.

When $r(F)>2C_D+2$, one can instead apply
Corollary~\ref{cor:uniform-count} to the fibres and
Theorem~\ref{thm:uniform-polynomial} to the weighted count. This
proves the stated alternative for $0<\varepsilon<\lambda_F-2$.
\end{proof}

\begin{proposition}[A quantitative density-one estimate]\label{prop:quantitative}
Under \eqref{eq:main-rank}, uniformly for $\max\{2,B^{1/2}\}\le y\le B$ and
$t\in\Z$,
\begin{equation}\label{eq:quantitative}
M_t(F,B)-N_t(F,y,B)
\ll_F B^{n-D}\left(\log\frac{\log B}{\log y}+\frac1{\log B}\right).
\end{equation}
The exact identity
\[
 \lfloor B\rfloor-\Psi(B,y)=\sum_{y<p\le B}\lfloor B/p\rfloor
\]
also holds in this range, with the sum over primes $p$.
For $y=B/\log B$ the upper bound in \eqref{eq:quantitative} is of order
$B^{n-D}(\log\log B)/\log B$.
\end{proposition}
\begin{proof}
The identity holds because an integer up to $B$ has at most
one prime divisor exceeding $y\ge\sqrt B$. For
$u=\log B/\log y\in[1,2]$, the uniform Dickman estimate
\cite[Theorem~1.1]{HT} gives
\[
\Psi(B,y)=B\rho(u)+O(B/\log B),\qquad \rho(u)=1-\log u.
\]
Hence $E(B,y)=2B\log u+O(B/\log B)$. Inserting this bound into
\eqref{eq:comparison} gives \eqref{eq:quantitative}. When $y=B/\log B$,
we have $\log u=-\log(1-\log\log B/\log B)\sim\log\log B/\log B$.
\end{proof}

\subsection{A comparison at the unrestricted rank threshold}\label{sec:sieve}

The exceptional integers have a useful factorization when $y$ is
close to $B$. We exploit it by sieving on the original hypersurface.
This avoids a rank condition on its coordinate sections.

\begin{theorem}\label{thm:sieve}
Suppose $r(F)>K_D$. Uniformly for $B\ge2$, $2\le y\le B$ and $t\in\Z$,
\begin{equation}\label{eq:sieve}
 0\le M_t(F,B)-N_t(F,y,B)
 \ll_F B^{n-D}\frac{\log(2B/y)}{\log B}.
\end{equation}
For every fixed $w\in C_c^\infty(\R^n)$ one also has
\begin{equation}\label{eq:sieve-weighted}
 |M_t^w(F,B)-N_t^w(F,y,B)|
 \ll_{F,w} B^{n-D}\frac{\log(2B/y)}{\log B}.
\end{equation}
In particular, both differences are $o(B^{n-D})$ uniformly in $t$
whenever $\log y/\log B\to1$.
\end{theorem}

\begin{proof}
Fix $1\le j\le n$ and choose a nonnegative $W\in C_c^\infty(\R^n)$
depending only on $n$ and majorizing the indicator of $[-1,1]^n$.
Choose $\delta>0$ in terms of $F$ with
$4\delta<\min\{1,\omega_F\}$. Put
\[
 C(q)=q^{-n}\sum_{\substack{a\bmod q\\(a,q)=1}}\sup_g|A_g(q,a)|,
 \qquad
 \mathcal A_d=\sum_{\substack{\mathbf x\in\Z^n,\ F(\mathbf x)=t\\d\mid x_j}}
 W(\mathbf x/B),
\]
where $g$ runs over all integral polynomials with leading form $F$.
By \eqref{eq:dw-series}, $\sum_q q^{2\delta} C(q)<\infty$.

\emph{Divisibility in one coordinate.}
For integers $d,q\ge1$, put $l=\lcm(d,q)$ and define
\begin{align*}
 A^{(d)}(q,a)&=l^{-n}\sum_{\substack{\mathbf r\bmod l\\d\mid r_j}}
                     \e(aF(\mathbf r)/q),\\
 b_d(q)&=\sum_{\substack{a\bmod q\\(a,q)=1}}
               A^{(d)}(q,a)\e(-at/q),\qquad
 \mathfrak S_d=\sum_{q\ge1}b_d(q).
\end{align*}
Expanding the divisibility condition into the $d$ characters
$\e(h r_j/d)$, translation of $r_j$ by $q$ shows that only
$d\mid qh$ can contribute. Each surviving twist is a character
modulo $q$ and, since $(a,q)=1$, can be absorbed in an integral
linear term of $F$. There are $(d,q)$ such twists, whence
\begin{equation}\label{eq:sieve-complete}
 \sum_{\substack{a\bmod q\\(a,q)=1}}|A^{(d)}(q,a)|
 \le\frac{(d,q)}d C(q).
\end{equation}

We claim that for $d\le B^{1/4}$,
\begin{equation}\label{eq:sieve-distribution}
 B^{D-n}\mathcal A_d
 =J_{F,W}(t/B^D)\mathfrak S_d+O_{F,W}(B^{-\delta}).
\end{equation}
Take $Q=B^{1/2}$ in \eqref{eq:dw-minor}. The same estimate holds with
the quadratic twist replaced by $\e(\theta x_j)$, uniformly in
$\theta\in\R$. Indeed, the first difference of the new phase is
constant, and the proof of \eqref{eq:dw-large} takes at least one
difference. For irrational $\alpha$, approximate $\theta$ by integer
multiples of $\alpha$ modulo one and use Lemma~\ref{lem:weyl} with
an added linear term as in the proof of \eqref{eq:dw-minor}.
Averaging the $d$ twists thus gives a normalized minor-arc bound
$O_{F,W}(B^{-\delta})$.

On the arc $\alpha=a/q+\gamma/B^D$, $|\gamma|\le Q/q$, use Poisson
summation as in \eqref{eq:major-approx}, splitting into classes modulo
$l$ with $d\mid r_j$. The zero frequency gives
$B^n A^{(d)}(q,a) I_{F,W}(\gamma)$. Since
$l(1+|\gamma|)\le 2dQ\le2B^{3/4}$, the other frequencies contribute
$O_{F,W,M}(B^{n-M/4})$ for each integer $M>n$. The integrated
normalized error is $O_{F,W,M}(Q^2 B^{-M/4})$. Finally
\eqref{eq:dw-real} gives
$\int_{|\gamma|>L}|I_{F,W}(\gamma)|\dd\gamma\ll_{F,W}L^{-2\delta}$
for $L\ge1$. By \eqref{eq:sieve-complete}, completing the major arcs
costs
\[
 \ll_{F,W}\sum_{q>Q} C(q)+
 \sum_{q\le Q} C(q)(Q/q)^{-2\delta}\ll_{F,W} Q^{-2\delta}.
\]
This proves \eqref{eq:sieve-distribution} on taking $M$ large enough.

\emph{Local factors.}
For a prime $p$ and $v\ge0$, set
\[
 L_{p,v}=\sum_{k\ge0} b_{p^v}(p^k).
\]
For $h\ge v$, orthogonality grouped by exact denominator gives
\[
 \sum_{k=0}^h b_{p^v}(p^k)
 =p^{-h(n-1)}\#\{\mathbf r\bmod p^h:F(\mathbf r)\equiv t\pmod{p^h},
                                  \ p^v\mid r_j\}.
\]
In particular $L_{p,v}\ge0$. The Chinese remainder theorem gives
$b_d(q)=\prod_p b_{p^{v_p(d)}}(p^{v_p(q)})$.
Absolute convergence and $b_{p^v}(1)=p^{-v}$ now give
\[
 \mathfrak S_d=\prod_p L_{p,v_p(d)},\qquad
 |L_{p,v}-p^{-v}|
 \le\sum_{k\ge1}\min\{1,p^{k-v}\}C(p^k).
\]
Write $e_p=\sum_{k\ge1}(k+1)C(p^k)$.
Then $\sum_p e_p\log p<\infty$, and summing the last inequality
over $v\ge1$ gives
\begin{equation}\label{eq:sieve-local}
 \sum_{v\ge1}L_{p,v}\le\frac1{p-1}+e_p.
\end{equation}
Also $L_{p,v}\ll_F p^{-\delta v}$, by replacing
$\min\{1,p^{k-v}\}$ by $p^{\delta(k-v)}$.
For some $p_0\ge2$ depending only on $F$, every $p>p_0$ satisfies
$L_{p,0}\ge1/2$ and
\[
 \beta_p=\frac{L_{p,1}}{L_{p,0}}=\frac1p+O(e_p),
 \qquad 0\le\beta_p\le1/2 .
\]
These estimates hold uniformly in $t$. For any squarefree $d$ with
all prime divisors exceeding $p_0$ and $(c,d)=1$ we have
\begin{equation}\label{eq:sieve-ratio}
 \mathfrak S_{cd}=\mathfrak S_c\prod_{p\mid d}\beta_p,
\end{equation}
including when $\mathfrak S_c=0$.

\emph{An upper sieve.}
We use the elementary bounds, for $u\ge2$,
\begin{equation}\label{eq:sieve-mertens}
 \sum_{p\le u}\frac{\log p}{p}\le2\log u,\qquad
 \prod_{p\le u}(1-1/p)^{-1}\asymp\log(2u).
\end{equation}
The first follows by counting prime factors in $\lfloor u\rfloor!$
and using $\lfloor u/p\rfloor\ge u/(2p)$. The product is at least
$\sum_{m\le u}1/m$. For the upper bound take $s=1+1/\log u$.
Replacing $p^{-1}$ by $p^{-s}$ changes the logarithm of the product by
at most $2(s-1)\sum_{p\le u}(\log p)/p$. The new product is at most
$\sum_{m\ge1}m^{-s}\le1+\log u$.

Fix $0<a<\min\{1/12,\delta/5\}$ in terms of $F$, and put $z=B^a$, $H=B/y$.
We may suppose $B$ large and $H\le z$. Otherwise the desired upper
bound follows from \eqref{eq:uniform-count} in Theorem~\ref{thm:dw}.
For $1\le c\le H$, let $\mathcal P_c$ consist of primes
$p_0<p\le z$ not dividing $c$, and let $P_c$ be their product.
For $l\mid P_c$ and $s\in\Z$ put
\[
 f_l(s)=\prod_{p\mid l}\frac{\beta_p-\one_{\{p\mid s\}}}{1-\beta_p},
 \qquad g_l=\prod_{p\mid l}\frac{\beta_p}{1-\beta_p},
 \qquad D_c=\sum_{\substack{l\mid P_c\\l\le z}}g_l.
\]
The empty products equal one. Thus $D_c\ge1$ and
\[
 \one_{\{(s,P_c)=1\}}
 \le D_c^{-2}\left(\sum_{\substack{l\mid P_c\\l\le z}}f_l(s)\right)^2 .
\]
Expand the right side as $\sum_{d\mid P_c,\ d\le z^2}\lambda_d
\one_{\{d\mid s\}}$. Each factor in $f_l$ has sum of absolute
coefficients at most $3\le p$. Hence
$\sum_d|\lambda_d|\le(\sum_{l\le z}l)^2\ll z^4$.
Replacing the indicators $\one_{\{p\mid s\}}$ by independent Bernoulli
variables of means $\beta_p$, the resulting $f_l$ are pairwise
orthogonal and have second moments $g_l$. Indeed, each individual
factor has mean zero and second moment $\beta_p/(1-\beta_p)$.
Taking expectations gives $\sum_d\lambda_d\prod_{p\mid d}\beta_p
=1/D_c$. Applying the square majorant with $s=x_j/c$ on $c\mid x_j$,
then using \eqref{eq:sieve-distribution} and \eqref{eq:sieve-ratio}
with $cd\le z^3\le B^{1/4}$, yields
\begin{equation}\label{eq:sieve-one}
 B^{D-n}
 \sum_{\substack{\mathbf x\in\Z^n,\ F(\mathbf x)=t\\
                  c\mid x_j,\ (x_j/c,P_c)=1}} W(\mathbf x/B)
 \ll_{F,W}\frac{\mathfrak S_c}{D_c}+z^4B^{-\delta}.
\end{equation}

For a lower bound on $D_c$ let $P'_c$ be the product of the primes
of $\mathcal P_c$ up to $u=z^{1/8}$. With $A_c=\sum_{l\mid P'_c}g_l$
we have
\[
 \frac1{A_c}\sum_{l\mid P'_c}g_l\log l
 =\sum_{p\mid P'_c}\beta_p\log p
 \le 2\log u+O_F(1)\le\tfrac12\log z
\]
for large $B$, by \eqref{eq:sieve-mertens}. Thus $D_c\ge A_c/2$.
Since $\sum_p e_p<\infty$, comparison of the products in
\eqref{eq:sieve-mertens} gives
\[
 D_c\gg_F\prod_{p\mid P'_c}(1-\beta_p)^{-1}
 \gg_F(\log z)\prod_{\substack{p\mid c\\p>p_0}}(1-\beta_p).
\]
Put $a_p=(1-\beta_p)^{-1}$ for $p>p_0$ and $a_p=1$ otherwise.
Since $\prod_{p\nmid c}L_{p,0}\le\prod_p(1+e_p)\ll_F1$, we obtain
\begin{align*}
 \sum_{c\le H}\frac{\mathfrak S_c}{D_c}
 &\ll_F\frac1{\log z}
       \prod_{p\le H}\left(1+a_p\sum_{v\ge1} L_{p,v}\right)\\
 &\ll_F\frac{\log(2H)}{\log z}.
\end{align*}
Indeed, by \eqref{eq:sieve-local} and $a_p=1+O(p^{-1}+e_p)$, each
factor is at most $(1-1/p)^{-1}(1+O(p^{-2}+e_p))$.

Every nonzero excluded $x_j$ with $|x_j|\le B$ has
$|x_j|=cp$ with $p>y$ prime and $c\le H$. Since $y\ge B^{1-a}>z$,
it is counted in \eqref{eq:sieve-one} for that $c$. The total
normalized error there is $O_{F,W}(z^5B^{-\delta})$.
For $x_j=0$ use $\mathcal A_{2^v}$ with $2^v\le z<2^{v+1}$.
Since $\mathfrak S_{2^v}\ll_F L_{2,v}\ll_F z^{-\delta}$,
\eqref{eq:sieve-distribution} bounds its normalized contribution
by $O_{F,W}(z^{-\delta}+B^{-\delta})$. Both errors are
$O_{F,W}(1/\log B)$. Summing over $j$ gives \eqref{eq:sieve}
even for deletion from the entire cube. For a weight supported
in $[-R,R]^n$ with $R\ge1$ fixed, apply the cube bound at $RB$ and
multiply by $\|w\|_\infty$. Since
$\log(2RB/y)\ll_R\log(2B/y)$, this proves \eqref{eq:sieve-weighted}.
\end{proof}

\begin{remark}
If $\lambda_F=r(F)/C_D>2$, one can prove Theorem~\ref{thm:sieve}
without \cite{DW}. Take $4\delta<\min\{1,\lambda_F-2\}$.
The bound \eqref{eq:complete-bound} gives
$\sum_q q^{2\delta}C(q)<\infty$, and \eqref{eq:real-tail}
gives the required tail for $I_{F,W}$. The argument for a real
linear twist using irrational approximation applies to
\eqref{eq:balanced-weyl} and \eqref{eq:minor-L1}. At $Q=B^{1/2}$
the latter saves $B^{-\delta}$ after normalization. Use
Corollary~\ref{cor:uniform-count} for $H>z$. The rest of the sieve
is unchanged. The same substitution of the independent estimates
in Theorems~\ref{thm:uniform-polynomial} and
\ref{thm:unrestricted-ball} then proves \eqref{eq:dense}.
\end{remark}

\section{Local densities and sharp balls}\label{sec:local}

\begin{proposition}[The Euler product]\label{prop:euler}
Suppose that the double series \eqref{eq:series-def} for $F$
converges absolutely. Then
\begin{equation}\label{eq:euler}
\begin{aligned}
 \Sf_F(t)&=\prod_p\sigma_p(t),\\
 \sigma_p(t)&=\lim_{k\to\infty}p^{-k(n-1)}
 \#\{\mathbf r\bmod p^k:F(\mathbf r)\equiv t\pmod{p^k}\}.
\end{aligned}
\end{equation}
In particular, $\Sf_F(t)\ge0$. Under $r(F)>K_D$ it is bounded
uniformly in $t$. If $F(\mathbf x)=t$ has a solution in $\Z_p^n$ at
which $\nabla F\ne0$ over $\Q_p$, for every prime $p$, then
$\Sf_F(t)>0$.
\end{proposition}
\begin{proof}
Write
\[
b_F(q;t)=q^{-n}\sum_{\substack{a\bmod q\\(a,q)=1}}
A_F(q,a)\e(-at/q).
\]
The Chinese remainder theorem makes $b_F(q;t)$ multiplicative in $q$.
Orthogonality modulo $p^k$, followed by grouping additive characters
according to their exact denominator, gives
\[
p^{-k(n-1)}\#\{\mathbf r\bmod p^k:F(\mathbf r)\equiv t\pmod{p^k}\}
=\sum_{j=0}^k b_F(p^j;t).
\]
Absolute convergence gives \eqref{eq:euler}, nonnegative factors, and
$\sum_p|\sigma_p(t)-1|<\infty$. Uniform boundedness in the stated rank
range follows from \eqref{eq:dw-series}. Under $r(F)>2C_D$ it
also follows directly from Lemma~\ref{lem:local-bounds}.

For positivity, fix a $p$-adic solution $\mathbf x_0$ and, after
permuting coordinates, let $h=v_p(\partial_1F(\mathbf x_0))<\infty$.
Fix the other coordinates modulo $p^{2h+1}$ equal to those of
$\mathbf x_0$. With the first coordinate unchanged, the valuation
of $F-t$ is at least $2h+1$ and that of $\partial_1F$ is $h$.
Hensel's lemma in the first coordinate therefore applies to every
such choice of the remaining $p$-adic coordinates.
Consequently, for $k\ge2h+1$ the number of solutions modulo $p^k$ is
at least $p^{(k-2h-1)(n-1)}$. Hence
$\sigma_p(t)\ge p^{-(2h+1)(n-1)}>0$. An absolutely convergent product
of these positive factors is positive.
\end{proof}

\subsection{Real densities and the boundary of the ball}
Write $L(\mathbf z)=\|\mathbf z\|_2^2$. Throughout this subsection
assume $r(F)>K_D$ and put $\lambda=r(F)/C_D$ and $c=n/2^{D-1}$.

\begin{proposition}\label{prop:real-measure}
For every $\tau\in\R$ there is a positive locally finite Borel measure
$\mu_{F,\tau}$ supported on $F^{-1}(\tau)$ such that
\begin{equation}\label{eq:measure-def}
 J_{F,w}(\tau)=\int_{\R^n}w\dd\mu_{F,\tau}
 \qquad(w\in C_c^\infty(\R^n)).
\end{equation}
For every Borel set $E$ and $r>0$ one has
\begin{equation}\label{eq:measure-scale}
 \mu_{F,\tau}(rE)=r^{n-D}\mu_{F,\tau/r^D}(E).
\end{equation}
Let $0<\theta\le1$ with $\theta<\omega_F$. Uniformly for $0<h\le1/4$,
\begin{equation}\label{eq:ball-shell}
 \sup_{\tau\in\R}\mu_{F,\tau}\{\mathbf z:|L(\mathbf z)-1|\le h\}
 \ll_{F,\theta} h^\theta.
\end{equation}
The density in \eqref{eq:ball-density} exists for every $\tau$ and equals
$\mu_{F,\tau}\{L\le1\}$. It has compact support and is H\"older continuous
of order $\theta$. If $r(F)>2C_D$, one may take $\theta=1$ throughout
using only Lemma~\ref{lem:local-bounds} for the analytic estimates.
The measure $\mu_F=\mu_{F,0}$ gives zero mass to the origin and to every
sphere centered there.
\end{proposition}

\begin{proof}
By \eqref{eq:dw-real}, or \eqref{eq:osc-bound} if $r(F)>2C_D$,
$I_{F,w}$ is integrable. Fourier inversion shows that the pushforward
of $w(\mathbf z)\dd\mathbf z$ by $F$ has continuous
density $J_{F,w}$. For $w\ge0$ this density is nonnegative everywhere.
If $w$ is supported on a compact set $K$, take a nonnegative
$\phi\in C_c^\infty(\R^n)$ with $\phi\ge1$ on $K$. Then
\[
 |J_{F,w}(\tau)|\le \|w\|_\infty J_{F,\phi}(\tau).
\]
The Riesz representation theorem gives \eqref{eq:measure-def}.
A test function supported away from $F^{-1}(\tau)$ has pushforward
supported away from $\tau$. This proves the support assertion.
For $w_r(\mathbf z)=w(\mathbf z/r)$, homogeneity gives
$J_{F,w_r}(\tau)=r^{n-D}J_{F,w}(\tau/r^D)$, proving
\eqref{eq:measure-scale}. Since $n>D$, scaling gives $\mu_F(\{0\})=0$.

Fix smooth functions $0\le\chi_0\le\chi_2\le1$ such that
$\chi_0=1$ on $L\le1/2$ and vanishes for $L\ge3/4$, while
$\chi_2=1$ on $L\le2$ and vanishes for $L\ge3$.
Put $\chi_1=\chi_2-\chi_0$ and
\begin{equation}\label{eq:joint-transform}
 K(\gamma,v)=\int_{\R^n}\chi_1(\mathbf z)
 \e(\gamma F(\mathbf z)+vL(\mathbf z))\dd\mathbf z.
\end{equation}
Choose $C_F$ so large that, for $|v|>C_F|\gamma|$, the gradient of
$L+(\gamma/v)F$ is bounded away from zero on $\supp\chi_1$. Repeated
integration by parts then gives
\[
 |K(\gamma,v)|\ll_{F,M}(1+|v|)^{-M}\qquad (|v|>C_F|\gamma|)
\]
for every positive integer $M$. In the complementary region put
\[
 A(\gamma)=|I_{F,\chi_0}(\gamma)|+
 \sup_{|v|\le C_F|\gamma|}|K(\gamma,v)|.
\]
For $\gamma\ne0$ and $|v|\le C_F|\gamma|$, the polynomial
$F+(v/\gamma)L$ has bounded height and leading form $F$ since $D\ge3$.
Thus
\eqref{eq:dw-real}, with the supremum inside the integral, gives
\[
 \int_{Y<|\gamma|\le2Y} A(\gamma)\dd\gamma\ll_{F,\nu}Y^{-\omega_F+\nu}
 \qquad(Y\ge1,\ \nu>0).
\]
In particular, summing over dyadic $Y$ with $\nu<\omega_F-\theta$ gives
\begin{equation}\label{eq:annular-moment}
 \int_\R(1+|\gamma|)^\theta\log(2+|\gamma|)A(\gamma)\dd\gamma<\infty.
\end{equation}
For $\lambda>2$, \eqref{eq:osc-bound} alone yields
$A(\gamma)\ll_F (1+|\gamma|)^{-\lambda}(\log(2+|\gamma|))^c$,
so \eqref{eq:annular-moment} holds with $\theta=1$ in this case.

Choose a nonnegative $\psi\in C_c^\infty(\R)$ with $\psi\ge1$ on
$[-1,1]$. Let $b_h(u)=\psi((u-1)/h)$, with Fourier transform
$\widehat b_h(v)=\int_\R b_h(u)\e(-vu)\dd u$.
Then $|\widehat b_h(v)|\ll h(1+h|v|)^{-2}$. As $\chi_1=1$ on
$|L-1|\le h$, the mass in \eqref{eq:ball-shell} is bounded by
\begin{align*}
 J_{F,\chi_1 b_h(L)}(\tau)
 &\le \int_\R\int_\R |\widehat b_h(v)K(\gamma,v)|\dd v\dd\gamma\\
 &\ll_F h+\int_\R A(\gamma)\min\{1,h|\gamma|\}\dd\gamma
 \ll_{F,\theta} h^\theta.
\end{align*}
Here the term $O_F(h)$ comes from $|v|>C_F|\gamma|$ with $M>2$.
The remaining estimate follows from \eqref{eq:annular-moment}.
Scaling proves the assertion about spheres.

Write $I(\gamma)=\int_{L\le1}\e(\gamma F(\mathbf z))\dd\mathbf z$.
The joint transform in \eqref{eq:joint-transform} is integrable in
$v$ for fixed $\gamma$. Inverting in $v$ and integrating over $[0,1]$
gives
\[
 I(\gamma)=I_{F,\chi_0}(\gamma)+\int_\R K(\gamma,v)
 \left(\int_0^1\e(-vu)\dd u\right)\dd v.
\]
The inner integral is $O((1+|v|)^{-1})$, and
\begin{equation}\label{eq:radial-integral}
 \int_\R\frac{|K(\gamma,v)|}{1+|v|}\dd v
 \ll_{F,M} A(\gamma)\log(2+|\gamma|)+(1+|\gamma|)^{-M}
\end{equation}
by the same division at $|v|=C_F|\gamma|$. Hence
$\int_\R(1+|\gamma|)^\theta|I(\gamma)|\dd\gamma<\infty$.
Fourier inversion gives a continuous density for the pushforward
of Lebesgue measure on the ball. This density equals the tube limit
\eqref{eq:ball-density}, has compact support, and is H\"older continuous
of order $\theta$ by $|\e(u)-1|\ll |u|^\theta$.
Squeezing the tube integral between smooth cutoffs which agree with
$\one_{\{L\le1\}}$ outside $|L-1|\le h$, then using
\eqref{eq:measure-def} and \eqref{eq:ball-shell} and letting $h\downarrow0$,
identifies the density with $\mu_{F,\tau}\{L\le1\}$ for every $\tau$.
\end{proof}

\begin{remark}[Coarea on a regular cone]\label{rem:coarea}
If, in addition,
\begin{equation}\label{eq:real-regular}
F(\mathbf z)=0,\quad\mathbf z\ne0
\quad\Longrightarrow\quad \nabla F(\mathbf z)\ne0,
\end{equation}
then local coarea identifies $\mu_F$ off the origin with
$\|\nabla F\|_2^{-1}\dd\mathcal H^{n-1}$ on $F=0$, where
$\mathcal H^k$ denotes $k$-dimensional Hausdorff measure. Thus
\begin{align}
J_F(0)
&=\int_{\substack{F(\mathbf z)=0\\0<\|\mathbf z\|_2\le1}}
\frac{\dd\mathcal H^{n-1}(\mathbf z)}{\|\nabla F(\mathbf z)\|_2}\notag\\
&=\frac1{n-D}\int_{\substack{\boldsymbol\omega\in S^{n-1}\\F(\boldsymbol\omega)=0}}
\frac{\dd\mathcal H^{n-2}(\boldsymbol\omega)}{\|\nabla F(\boldsymbol\omega)\|_2}.
\label{eq:polar}
\end{align}
Here $S^{n-1}$ is the unit sphere. Euler's identity makes the regular
zero cone transverse to centered spheres, and the radial integral is
$\int_0^1r^{n-D-1}\dd r=1/(n-D)$. The angular integral is finite by
compactness and regularity. An empty angular zero set gives zero.
Proposition~\ref{prop:real-measure} holds without
\eqref{eq:real-regular}.
\end{remark}

\subsection{Passage to the sharp ball}
Keep the notation of Proposition~\ref{prop:real-measure}, including
the two cutoffs $\chi_0,\chi_1$ from its proof. For
$0<h\le1/4$, let $\varrho_h(u)=h^{-1}\varrho(u/h)$, where
$\varrho\in C_c^\infty((-1/2,1/2))$ is nonnegative of integral one.
Put
\[
 \psi_h^\pm=\one_{[-1,1\pm h/2]}*\varrho_h,\qquad
 w_h^\pm=\chi_0+\chi_1\,\psi_h^\pm(L).
\]
Then $0\le w_h^-\le\one_{\{L\le1\}}\le w_h^+\le1$ and the two
cutoffs agree outside $|L-1|\le h$. By \eqref{eq:ball-shell},
\begin{equation}\label{eq:cutoff-density}
 \sup_{\tau\in\R}|J_{F,w_h^\pm}(\tau)-J_F(\tau)|\ll_{F,\theta} h^\theta.
\end{equation}

\begin{lemma}[Passage to the ball]\label{lem:ball-transfer}
Suppose $r(F)>K_D$. Let $\mathcal A_B\subseteq\Z^n$ be any family of
sets. Assume that, for every nonnegative $w\in C_c^\infty(\R^n)$,
\begin{equation}\label{eq:general-weighted}
 \sum_{\substack{\mathbf x\in\mathcal A_B\\ F(\mathbf x)=t}}w(\mathbf x/B)
 =a\Sf_F(t)J_{F,w}(t/B^D)B^{n-D}+o_w(B^{n-D})
\end{equation}
uniformly for $t\in\Z$, where $a\ge0$ is fixed. Then, uniformly for
$t\in\Z$,
\begin{equation}\label{eq:general-ball}
 \#\{\mathbf x\in\mathcal A_B:F(\mathbf x)=t,\ \|\mathbf x\|_2\le B\}
 =a\Sf_F(t)J_F(t/B^D)B^{n-D}+o(B^{n-D}).
\end{equation}
\end{lemma}
\begin{proof}
Apply \eqref{eq:general-weighted} to $w_h^-$ and $w_h^+$ for fixed $h$.
By \eqref{eq:cutoff-density} and the uniform bound for $\Sf_F(t)$,
the normalized error in \eqref{eq:general-ball} is
$O_{F,a,\theta}(h^\theta)+o_h(1)$. Let $B\to\infty$ and then $h\downarrow0$.
\end{proof}

\begin{theorem}[Unrestricted sharp balls]\label{thm:unrestricted-ball}
Suppose $r(F)>K_D$. For every
\[
 0<\varepsilon<
 X_n(\omega_F,\min\{1,\omega_F\}),
\]
uniformly for $t\in\Z$,
\begin{equation}\label{eq:unrestricted-ball}
 M_t(F,B)=\Sf_F(t)J_F(t/B^D)B^{n-D}
 +O_{F,\varepsilon}(B^{n-D-\varepsilon}).
\end{equation}
For $\lambda=r(F)/C_D>2$ the estimates preceding
Section~\ref{sec:dw} alone suffice for
$0<\varepsilon<X_n(\lambda-2,1)$.
\end{theorem}

\begin{proof}
Put $\kappa=\omega_F$ and choose $0<\theta\le1$, $\theta<\omega_F$,
so close to $\min\{1,\omega_F\}$ that $\varepsilon<X_n(\kappa,\theta)$.
For the assertion independent of Section~\ref{sec:dw}, use instead
$\kappa=\lambda-2$ and $\theta=1$. In either case the two inequalities
in the definition of $X_n$ allow us to choose $b$ with
\begin{equation}\label{eq:ball-parameters}
 \frac{\varepsilon}{\kappa}<b<
 \min\left\{\frac{n-2\varepsilon}{n+3},
 \frac{2n-2\varepsilon-n\varepsilon/\theta}{n+3}\right\}.
\end{equation}
Set $h=B^{-\varepsilon/\theta}$ and $Q=B^b$.
We may assume $h\le1/4$. We apply the argument of
Theorem~\ref{thm:uniform-polynomial} with $g_B=F$ to either cutoff
$w_h=w_h^\pm$. We give the dependence on $h$ in the estimates for
the real integrals, the minor arcs and the Poisson summation error.

With $\widehat\psi(v)=\int_\R\psi(u)\e(-vu)\dd u$ we have, for each
positive integer $M$,
\begin{equation}\label{eq:cutoff-fourier}
 |\widehat\psi_h^\pm(v)|\ll_M (1+|v|)^{-1}(1+h|v|)^{-M},
 \qquad \|\widehat\psi_h^\pm\|_1\ll\log(2/h).
\end{equation}
This follows by taking Fourier transforms in the convolution defining
$\psi_h^\pm$. By Fourier inversion and \eqref{eq:radial-integral},
\begin{align*}
 |I_{F,w_h}(\gamma)|
 &\le |I_{F,\chi_0}(\gamma)|
 +\int_\R|\widehat\psi_h^\pm(v)K(\gamma,v)|\dd v\\
 &\ll_{F,M} A(\gamma)\log(2+|\gamma|)+(1+|\gamma|)^{-M}.
\end{align*}
Taking $M>1+\kappa$, we obtain for $Y\ge1$ and $0<\nu<\kappa$
\begin{equation}\label{eq:ball-tails}
 \sum_{q>Y}q^{-n}\sum_{\substack{a\bmod q\\(a,q)=1}}|A_F(q,a)|
 +\int_{|\gamma|>Y}|I_{F,w_h}(\gamma)|\dd\gamma
 \ll_{F,\nu} Y^{-\kappa+\nu}.
\end{equation}
For $\kappa=\omega_F$, sum \eqref{eq:dw-series} and the dyadic bound
for $A(\gamma)$ with $\nu/2$ in place of $\nu$. For $\kappa=\lambda-2$,
use \eqref{eq:series-tail} and the pointwise bound for $A(\gamma)$
from \eqref{eq:osc-bound}. The full sum and integral are bounded
independently of $h$. In completing \eqref{eq:major-integrated},
the terms $q>Q$ therefore cost $O_{F,\nu}(Q^{-\kappa+\nu})$.
For $q\le Q$, each dyadic block $V\le q<2V$ costs
\[
 \ll_{F,\nu} V^{-\kappa+\nu}(Q/V)^{-\kappa+\nu}=Q^{-\kappa+\nu}
\]
by \eqref{eq:ball-tails} applied to the omitted integrals
$|\gamma|>Q/q$, using the full bound when $V>Q/2$. Thus the total
normalized cost is $O_{F,\nu}(Q^{-\kappa+2\nu})$.

For the minor arcs, let $\chi$ be either $\chi_0$ or $\chi_1$ and put
\[
 S_{\chi,v}(\alpha)=\sum_{\mathbf x\in\Z^n}\chi(\mathbf x/B)
 \e\bigl(\alpha F(\mathbf x)+vL(\mathbf x/B)\bigr).
\]
Uniformly for $v\in\R$, we have
\[
 B^{D-n}\int_{\mfr(Q)}|S_{\chi,v}(\alpha)|\dd\alpha
 \ll_{F,\nu} B^\nu Q^{-\kappa}.
\]
For $\kappa=\omega_F$ this is \eqref{eq:dw-minor}.
For $\kappa=\lambda-2$, fix an irrational $\alpha$ and choose integers
$k_j$ with $k_j\alpha\to v/B^2$ modulo one. Apply
Lemma~\ref{lem:weyl} to $F+k_jL$ and pass to the limit in the finite
sum. The leading form remains $F$, so \eqref{eq:balanced-weyl}
holds uniformly in $v$ almost everywhere. Integration as in
\eqref{eq:minor-L1} proves the stated bound. Fourier inversion
and \eqref{eq:cutoff-fourier} now give
\[
 B^{D-n}\int_{\mfr(Q)}|S_{F,w_h}(\alpha;B)|\dd\alpha
 \ll_{F,\nu} B^\nu Q^{-\kappa}\log(2/h).
\]

It remains to estimate the nonzero frequencies in Poisson summation.
We sum over the reduced numerators before taking absolute values.
For $\chi=\chi_0$ or $\chi_1$ write
\[
 K_\chi(\gamma,v,\boldsymbol\xi)
 =\int_{\R^n}\chi(\mathbf z)
 \e\bigl(\gamma F(\mathbf z)+vL(\mathbf z)
             -\boldsymbol\xi\cdot\mathbf z\bigr)\dd\mathbf z.
\]
For $\alpha=a/q+\gamma/B^D$ on $\Mfr(Q)$, Poisson summation gives
\begin{align*}
 B^{-n}S_{\chi,v}(\alpha)
 &=\sum_{\boldsymbol\ell\in\Z^n} C(q,a,\boldsymbol\ell)
 K_\chi(\gamma,v,B\boldsymbol\ell/q),\\
 C(q,a,\boldsymbol\ell)
 &=q^{-n}\sum_{\mathbf r\bmod q}
 \e\bigl((aF(\mathbf r)+\boldsymbol\ell\cdot\mathbf r)/q\bigr).
\end{align*}
At each $q$ the variable $\gamma$ ranges over the same interval
$[-Q/q,Q/q]$ for every numerator. The factor $\e(-t\gamma/B^D)$
also has no dependence on $a$. Thus after summing over $a$ each
Fourier integral has coefficient
\[
 D_q(\boldsymbol\ell;t)=\sum_{\substack{a\bmod q\\(a,q)=1}}
 C(q,a,\boldsymbol\ell)\e(-at/q).
\]
For $q=1$ the coefficient is one. For every $q$, Parseval on
$(\Z/q\Z)^n$ gives
\begin{align}
 \sum_{\boldsymbol\ell\bmod q}|D_q(\boldsymbol\ell;t)|^2
 &=q^{-n}\sum_{\mathbf r\bmod q}
 \left|\sum_{\substack{a\bmod q\\(a,q)=1}}
 \e\bigl(a(F(\mathbf r)-t)/q\bigr)\right|^2\notag\\
 &\le q\sum_{d\mid q} d^{-n}\sum_{\substack{u\bmod d\\(u,d)=1}}
 |A_F(d,u)|\ll_F q.
 \label{eq:ball-dual-parseval}
\end{align}
Indeed, each difference $a-a'$ occurs at most $q$ times modulo $q$.
If $(a-a')/q$ reduces to $u/d$ modulo one, the normalized complete
sum is $d^{-n}A_F(d,u)$. The last inequality follows from absolute
convergence. By periodicity, Cauchy--Schwarz and
\eqref{eq:ball-dual-parseval}, for $T\ge1$,
\begin{equation}\label{eq:ball-dual-block}
 \sum_{0<\|\boldsymbol\ell\|_2\le T}|D_q(\boldsymbol\ell;t)|
 \ll_F q^{1/2}T^{n/2}(1+T/q)^{n/2},
\end{equation}
since each residue vector occurs $O_n((1+T/q)^n)$ times.

For $q\le Q$ and $|\gamma|\le Q/q$ we claim that
\begin{equation}\label{eq:ball-dual-sum}
 \sum_{\boldsymbol\ell\ne\mathbf 0}
 |D_q(\boldsymbol\ell;t)K_\chi(\gamma,v,B\boldsymbol\ell/q)|
 \ll_F q^{1/2}\left(\frac qB\right)^{n/2}
             \left(1+\frac{|v|}B\right)^{n/2}.
\end{equation}
If $\|\boldsymbol\xi\|_2>C_1(1+|\gamma|+|v|)$, integration by parts
in the direction of $\boldsymbol\xi$ gives
$K_\chi\ll_{F,M}\|\boldsymbol\xi\|_2^{-M}$ for a sufficiently large
$C_1$ depending on $F$. Taking $M>n$, their total contribution is
$O_{F,M}(q^{1/2}(q/B)^M)$ by \eqref{eq:ball-dual-parseval}.
For every remaining nonzero frequency,
\[
 \frac Bq\le\|\boldsymbol\xi\|_2\le C_1(1+|\gamma|+|v|),
 \qquad q(1+|\gamma|)\le2Q.
\]
Since $Q/B\to0$, it follows that $|v|\gg_F B/q$,
$\|\boldsymbol\xi\|_2\ll_F |v|$ and $|\gamma/v|\ll_F Q/B$.
For large $B$, the Hessian of $P=L+(\gamma/v)F$ is therefore
bounded below by the identity matrix throughout the ball $L\le4$.

In this range $|K_\chi|\ll_F |v|^{-n/2}$ uniformly in
$\boldsymbol\xi$. Indeed, on squaring the integral and setting
$\mathbf u$ equal to the difference of the two variables, the phase
in the inner integration is
\[
 v\bigl(P(\mathbf z+\mathbf u)-P(\mathbf z)\bigr)
   -\boldsymbol\xi\cdot\mathbf u.
\]
For $\mathbf u\ne0$ its derivative in the direction
$\mathbf u/\|\mathbf u\|_2$ has modulus at least
$|v|\,\|\mathbf u\|_2$ on the support of
$\chi(\mathbf z+\mathbf u)\chi(\mathbf z)$, by convexity of the ball
and the Hessian bound. All higher derivatives in $\mathbf z$ are
$O_F(|v|\,\|\mathbf u\|_2)$. Repeated integration by parts bounds
the inner integral by $O_{F,M}((1+|v|\,\|\mathbf u\|_2)^{-M})$.
Integration over $\mathbf u$ proves the assertion.
Applying \eqref{eq:ball-dual-block} with $T=C_2 q|v|/B$ for a
sufficiently large constant $C_2$, and multiplying by $|v|^{-n/2}$,
proves \eqref{eq:ball-dual-sum}.

Use the Poisson formula above with $\chi=\chi_0$, $v=0$, and
integrate the formula for $\chi=\chi_1$ against
$\widehat\psi_h^\pm(v)\dd v$. The zero frequency gives exactly the
main term in \eqref{eq:major-integrated} with $w=w_h$.
By \eqref{eq:cutoff-fourier},
\[
 \int_\R\left(1+\frac{|v|}B\right)^{n/2}|\widehat\psi_h^\pm(v)|\dd v
 \ll_n \log(2/h)+(Bh)^{-n/2}.
\]
Thus \eqref{eq:ball-dual-sum} justifies the interchange of summation
and integration. After integrating in $\gamma$, the contribution of
the nonzero frequencies, normalized by $B^{n-D}$, is
\begin{align*}
 &\ll_F\bigl(\log(2/h)+(Bh)^{-n/2}\bigr)
   \sum_{q\le Q}\frac Qq q^{1/2}\left(\frac qB\right)^{n/2}\\
 &\ll_F Q^{3/2}\left(\frac QB\right)^{n/2}
       \bigl(\log(2/h)+(Bh)^{-n/2}\bigr).
\end{align*}
The two terms are respectively
$O(B^{((n+3)b-n)/2}\log B)$ and
$O(B^{((n+3)b-2n+n\varepsilon/\theta)/2})$, both
$O_{F,\varepsilon}(B^{-\varepsilon})$ by \eqref{eq:ball-parameters}.
Since $b\kappa>\varepsilon$, the minor arcs and truncation errors
satisfy the same bound upon taking $\nu$ sufficiently small.
Orthogonality therefore gives
\[
 M_t^{w_h}(F,B)=\Sf_F(t)J_{F,w_h}(t/B^D)B^{n-D}
 +O_{F,\varepsilon}(B^{n-D-\varepsilon}).
\]
Squeezing between the two cutoffs and applying
\eqref{eq:cutoff-density} with $h^\theta=B^{-\varepsilon}$ proves
\eqref{eq:unrestricted-ball}.
\end{proof}

\begin{proof}[Proof of Corollary~\ref{cor:ball}]
Under \eqref{eq:main-rank}, Theorem~\ref{thm:comparison} permits the
replacement of $M_t(F,B)$ by $N_t(F,y,B)$ in \eqref{eq:unrestricted-ball}
at a cost of $O_F(E(B,y)B^{n-D-1})$. This is $o_F(B^{n-D})$ if
$\log y/\log B\to1$.
If $r(F)>2C_D+2$, the fibre bounds themselves follow from
Corollary~\ref{cor:uniform-count} and Lemma~\ref{lem:rank-drop}
without Theorem~\ref{thm:dw}. For $|t|\le T(B)=o(B^D)$, continuity
of $J_F$ allows $J_F(t/B^D)$ to be replaced by $J_F(0)$ with a
uniform $o_F(1)$ error.
\end{proof}

\begin{proof}[Proof of Theorem~\ref{thm:dense}]
Combine \eqref{eq:sieve} with \eqref{eq:unrestricted-ball}, and
\eqref{eq:sieve-weighted} with Theorem~\ref{thm:dw} for $g_B=F$.
In both cases the fixed power saving is absorbed by
$\log(2B/y)/\log B\ge(\log 2)/\log B$.
\end{proof}

\begin{proof}[Proof of Corollary~\ref{cor:existence}]
For fixed $t$, \eqref{eq:unrestricted-ball} gives
$M_t(F,B)=(c_{F,t}+o(1))B^{n-D}$. Inserting this and the Dickman
asymptotic in \eqref{eq:comparison} gives \eqref{eq:lower-bound}.
For $1\le u\le2$ one has $1-\rho(u)=\log u$. On writing $u=1/\eta$,
the lower bound is positive under \eqref{eq:eta-explicit}. The upper
bound follows from $N_t\le M_t\ll_F B^{n-D}$.
\end{proof}

\subsection{Positivity and integral local solubility}
Suppose $r(F)>K_D$. Let $\mathbf z_0$ be a nonzero nonsingular
real zero of $F$, scaled so that $\|\mathbf z_0\|_2<1$. Choose a
smooth function $0\le w\le1$ supported in a neighborhood of
$\mathbf z_0$ inside the unit ball on which $\nabla F$ does not
vanish, with $w(\mathbf z_0)>0$. By local coarea,
\[
 J_F(0)\ge J_{F,w}(0)>0.
\]
Combined with
Proposition~\ref{prop:euler}, this gives a sufficient local criterion
for $c_{F,t}>0$ in Corollary~\ref{cor:existence}. At a nonzero fixed
target, the $p$-adic condition concerns solutions in $\Z_p^n$, whereas
the limiting real density is at zero because $t/B^D\to0$.

\begin{example}\label{ex:integral-local}
For $n\ge4$, the projectively nonsingular form
\[
F(\mathbf x)=2(x_1^3+\cdots+x_n^3)
\]
takes only even values on $\Z_2^n$. On the other hand,
\[
 F(1/2,1/2,1/2,1/2,0,\ldots,0)=1.
\]
Thus $F=1$ has a rational solution but no integral $2$-adic solution,
even when $n$ is large enough to satisfy \eqref{eq:main-rank}.
\end{example}

\section{A conditional theorem for fixed-power friability}\label{sec:conditional}

For a friability bound $y\ge1$ and a bounded compactly supported
weight $w$ define
\[
 \mathcal E_w(\alpha;B,y)=
 \sum_{\mathbf x\in\mathcal S_\pm(y)^n} w(\mathbf x/B)\e(\alpha F(\mathbf x)).
\]
Fix $0<\eta<1$ and a nonnegative $w\in C_c^\infty(\R^n)$. Write
\begin{equation}\label{eq:friable-sum}
 S_{\eta,w}(\alpha;B)=\mathcal E_w(\alpha;B,B^\eta).
\end{equation}
For $T\ge1$, put
\begin{equation}\label{eq:fixed-arcs}
\Mfr_T(B)=\bigcup_{\substack{q\le T\\b\bmod q,\ (b,q)=1}}
\left\{\alpha\in\T:\left\|\alpha-\frac bq\right\|_{\T}\le\frac{T}{qB^D}\right\},
\qquad \mfr_T(B)=\T\setminus\Mfr_T(B).
\end{equation}
These are the arcs $\Mfr(Q),\mfr(Q)$ of Section~\ref{sec:uniform}
with $Q=T$. For fixed $T$ the major arcs are disjoint once $B$
is sufficiently large.

\begin{lemma}[Fixed-modulus distribution]\label{lem:fixed-modulus}
For every fixed $q\ge1$, residue $r\bmod q$, and $c>0$,
\begin{equation}\label{eq:AP}
\#\{1\le m\le cB:P^+(m)\le B^\eta,\ m\equiv r\pmod q\}
=\frac{c\rho(1/\eta)}qB+o_{q,c,\eta}(B).
\end{equation}
Consequently, for fixed $q,b$,
\begin{equation}\label{eq:fixed-major}
B^{-n}S_{\eta,w}(b/q+\gamma/B^D;B)
\longrightarrow\rho(1/\eta)^n q^{-n}A_F(q,b)I_{F,w}(\gamma),
\end{equation}
uniformly for $\gamma$ in any fixed compact interval.
\end{lemma}
\begin{proof}
For coprime residues, the fixed-modulus friable progression theorem is
recorded in \cite[p.~461, (6.1)]{HT}. To pass from endpoint $B$ to
$cB$, set $X=cB$ and $u_0=1/\eta$. For every fixed sufficiently small
$\epsilon>0$, eventually
\[
X^{1/(u_0+\epsilon)}\le B^\eta\le X^{1/(u_0-\epsilon)}.
\]
Apply the fixed-parameter theorem to the two bounding counts and use
continuity of $\rho$ as $\epsilon\downarrow0$. This gives
\eqref{eq:AP} without requiring an unstated uniformity in the
smoothness parameter. For a general residue put $d=(r,q)$. The fixed
integer $d$ is eventually $B^\eta$-friable, and $m=dv$ reduces the
count to a coprime residue modulo $q/d$ with endpoint $cB/d$. The
coefficient is $(c/d)\rho(1/\eta)/(q/d)$, as required. This includes
the zero residue, for which $d=q$.

Taking differences of intervals and including negative integers shows
that, in each residue class, the measures
\[
\frac1B\sum_{\substack{m\in\mathcal S_\pm(B^\eta)\\m\equiv r\ (q)}}
\delta_{m/B}
\]
converge against compactly supported continuous functions to
$(\rho(1/\eta)/q)\dd z$. Here $\delta_v$ denotes unit point mass at
$v$. Tensor products give the corresponding statement for vector
residues. On $\mathbf x\equiv\mathbf r\pmod q$, homogeneity gives
\[
\e\bigl((b/q+\gamma/B^D)F(\mathbf x)\bigr)
=\e(bF(\mathbf r)/q)\e(\gamma F(\mathbf x/B)).
\]
Summing the tensor limits yields \eqref{eq:fixed-major}. Finally,
differentiation with respect to $\gamma$ bounds the normalized sums
uniformly on compact intervals, because $F$ and $w$ are bounded on
the fixed support. Equicontinuity and a finite-net argument give the
claimed uniformity.
\end{proof}

\begin{hypothesis}[Friable minor arcs]\label{hyp:minor}
Let $F$ be a fixed homogeneous integral form of degree $D\ge3$,
let $0<\eta<1$ be fixed, and let
$w\in C_c^\infty(\R^n)$ be fixed. Suppose that
\begin{equation}\label{eq:minor-hyp}
\lim_{T\to\infty}\limsup_{B\to\infty}
B^{D-n}\int_{\mfr_T(B)}|S_{\eta,w}(\alpha;B)|\dd\alpha=0.
\end{equation}
\end{hypothesis}

The order of limits allows us to use only fixed-modulus distribution
on the major arcs. Hypothesis~\ref{hyp:minor} is an additional analytic
assumption for a general form. Section~\ref{sec:newminor}
proves it for several families and explains why a restriction on
$F$ is necessary. Whether $r(F)>K_D$ alone implies the
hypothesis remains open here.

\begin{theorem}[Conditional fixed-power transfer]\label{thm:conditional}
Suppose $r(F)>K_D$ and Hypothesis~\ref{hyp:minor} holds for
$F,\eta,w$. Then
\begin{equation}\label{eq:conditional-asymptotic}
N_t^w(F,B^\eta,B)
=\rho(1/\eta)^n\Sf_F(t)J_{F,w}(t/B^D)B^{n-D}
 +o_{F,\eta,w}(B^{n-D})
\end{equation}
uniformly for all $t\in\Z$. The support of $w$ is permitted to meet
the real singular locus.
\end{theorem}
\begin{proof}
Orthogonality expresses the left side as
$\int_0^1S_{\eta,w}(\alpha;B)\e(-t\alpha)\dd\alpha$.
On each fixed major arc use $\alpha=b/q+\gamma/B^D$ and
Lemma~\ref{lem:fixed-modulus}. Uniformly in $t$, the normalized
major-arc integral equals
\begin{equation}\label{eq:conditional-truncated}
\begin{aligned}
 &\rho(1/\eta)^n\sum_{q\le T}q^{-n}
 \sum_{\substack{b\bmod q\\(b,q)=1}} A_F(q,b)\e(-bt/q)\\
 &\qquad{}\times\int_{|\gamma|\le T/q}
 I_{F,w}(\gamma)\e(-\gamma t/B^D)\dd\gamma+o_T(1).
\end{aligned}
\end{equation}
Let
$C_q=q^{-n}\sum_{b\bmod q}^{*}|A_F(q,b)|$. By
Theorem~\ref{thm:dw}, $\sum_q C_q<\infty$ and
$I_{F,w}\in L^1(\R)$. The error in replacing the truncated expression
by $\rho(1/\eta)^n\Sf_F(t)J_{F,w}(t/B^D)$ is bounded, uniformly in
$t$, by a constant times
\[
\sum_{q>T}C_q\|I_{F,w}\|_1
+\sum_{q\le T}C_q\int_{|\gamma|>T/q}|I_{F,w}(\gamma)|\dd\gamma.
\]
To see that this tends to zero, first truncate the convergent
sum in $q$ and then let $T$ grow in the finitely many remaining
integrals.
Hypothesis~\ref{hyp:minor} controls the complementary arcs. Let
$B\to\infty$ first, then $T\to\infty$. Every target-dependent factor
used in these estimates has absolute value one, so the conclusion is
uniform in all integer targets.
\end{proof}

\begin{corollary}[Conditional ball formula]\label{cor:conditional-ball}
Suppose $r(F)>K_D$, and assume Hypothesis~\ref{hyp:minor} for every
nonnegative $w\in C_c^\infty(\R^n)$. Then
\begin{equation}\label{eq:conditional-ball}
N_t(F,B^\eta,B)=\rho(1/\eta)^n\Sf_F(t)J_F(t/B^D)B^{n-D}
+o_{F,\eta}(B^{n-D})
\end{equation}
uniformly for all $t\in\Z$. For $|t|\le T(B)=o(B^D)$ one may
replace $J_F(t/B^D)$ by $J_F(0)$.
\end{corollary}
\begin{proof}
Apply Lemma~\ref{lem:ball-transfer} to
$\mathcal A_B=\mathcal S_\pm(B^\eta)^n$ and
$a=\rho(1/\eta)^n$. Use continuity at zero for the last assertion.
\end{proof}

\begin{remark}
Lemma~\ref{lem:auto} below shows that if the absolute minor-arc
hypothesis holds for every nonnegative smooth weight, no separate
rank assumption is needed in Corollary~\ref{cor:conditional-ball}.
The formulae above have additive errors on the scale $B^{n-D}$.
A uniform positive lower bound for the main coefficient suffices to
deduce a relative asymptotic. If the coefficient tends to zero through
positive values, a relative asymptotic requires an error that is
$o(1)$ times the main term.
If both local factors already converge absolutely, as they do under
$r(F)>K_D$, then for a fixed target one can instead assume the
signed minor-arc estimate with integrand
$S_{\eta,w}(\alpha;B)\e(-t\alpha)$ and the absolute value outside the
integral. That weaker assumption does not by itself imply the uniform
statement in Theorem~\ref{thm:conditional}.
\end{remark}

\section{Diagonal forms and moment estimates}\label{sec:diagonal}

Let $D\ge3$ and
\begin{equation}\label{eq:diagonal-form}
 F(\mathbf x)=a_1x_1^D+\cdots+a_nx_n^D,
 \qquad a_j\in\Z\setminus\{0\}.
\end{equation}
Recall the exponents $\sstar(D)$ and $m_D$ of Section~\ref{sec:intro}.
Our first application is the following fixed-power formula.

\begin{theorem}[Diagonal fixed powers]\label{thm:diagonal}
Suppose that $F$ is given by \eqref{eq:diagonal-form} and that
\begin{equation}\label{eq:diagonal-threshold}
 n>\sstar(D).
\end{equation}
There exists $0<\eta_*\le1$ depending only on $D,n$ such that,
for each fixed $0<\eta_1\le\eta_*$,
\begin{equation}\label{eq:diagonal-main}
 N_t(F,B^\eta,B)=\rho(1/\eta)^n\Sf_F(t)J_F(t/B^D)B^{n-D}
 +o_{F,\eta_1}(B^{n-D})
\end{equation}
uniformly for $\eta_1\le\eta\le\eta_*$ and $t\in\Z$.
If $n>m_D$, we may take $\eta_*=1$.
The density $J_F$ is Lipschitz. In particular, for
$|t|\le T(B)=o(B^D)$ one may replace $J_F(t/B^D)$ by $J_F(0)$.
\end{theorem}

For a fixed target, positivity of the coefficient at zero follows
from the existence of a nonzero real zero and a nonsingular integral
$p$-adic solution of $F=t$ at every prime. Indeed, the real cone of
\eqref{eq:diagonal-form} is regular off the origin, and
Proposition~\ref{prop:euler} applies by the absolute convergence
proved below. Theorem~\ref{thm:diagonal} will follow from the more
general argument in Section~\ref{sec:polylog-proof}.

\subsection{Moment inputs}
For $X\ge2$ and $1\le Z\le X$, put
\[
 f_D(\theta;X,Z)
 =\sum_{\substack{1\le u\le X\\P^+(u)\le Z}}\e(\theta u^D).
\]
The important distinction for our purposes is whether the moment
bound requires a small power restriction on $Z$.

We first derive an unrestricted moment estimate by the interpolation
of Wooley \cite[Sections~3--4]{Warc} and Bourgain
\cite[Section~6]{Bvm}. The loss of $X^\epsilon$ in the following
lemma is harmless in Section~\ref{sec:polylog-proof}. This allows
us to retain the endpoint before rounding to an even integer.

\begin{lemma}\label{lem:endpoint}
For every $D\ge3$ and $\epsilon>0$ we have
\begin{equation}\label{eq:unrestricted-endpoint}
 \int_0^1|f_D(\theta;X,X)|^{R_D}\dd\theta
 \ll_{D,\epsilon} X^{R_D-D+\epsilon}.
\end{equation}
Consequently, for $1\le Z\le X$,
\[
 \int_0^1|f_D(\theta;X,Z)|^{m_D}\dd\theta
 \ll_{D,\epsilon} X^{m_D-D+\epsilon}.
\]
\end{lemma}
\begin{proof}
Write $g(\theta)=f_D(\theta;X,X)$ and $Q=D(D+1)$.
For this proof let $\mathcal M$ be the union in $\T$ of the arcs
\[
 \left\|\theta-\frac aq\right\|_{\T}
 \le\frac{X^{1-D}}{2Dq},\qquad
 1\le q\le\frac X{2D},\qquad (a,q)=1,
\]
and put $\mathcal N=\T\setminus\mathcal M$. For $v=Q/2$ let
$J_{v,D}(Y)$ count the solutions of
\[
 \sum_{i=1}^v x_i^k=\sum_{i=1}^v y_i^k\quad(1\le k\le D)
\]
in positive integers at most $Y$. By \cite[Theorem~2.1, with the corrigendum]{Warc}
and Vinogradov's mean value theorem \cite[Corollary~1.3]{Wnested},
\begin{align*}
 \int_{\mathcal N}|g(\theta)|^Q\dd\theta
 &\ll_D X^{D(D-1)/2-1}(\log X)^{Q+1}J_{v,D}(2X)\\
 &\ll_{D,\epsilon}X^{Q-D-1+\epsilon}.
\end{align*}
Here we used $J_{v,D}(2X)\ll_{D,\epsilon}X^{v+\epsilon/2}$.

For $1\le j<D$ put $u_j=\min\{2^j,j(j+1)\}$. Hua's lemma and
Bourgain's estimate \cite[Theorems~9 and~10]{Bvm} give
\[
 \int_0^1|g(\theta)|^{u_j}\dd\theta
 \ll_{D,\epsilon} X^{u_j-j+\epsilon}.
\]
Choose $j$ attaining the minimum defining $R_D$ and set
$\lambda=1/(D+1-j)$. Then
\[
 (1-\lambda)Q+\lambda u_j=R_D,\qquad
 (1-\lambda)(D+1)+\lambda j=D.
\]
H\"older's inequality with these weights gives
$\int_{\mathcal N}|g(\theta)|^{R_D}\dd\theta
 \ll_{D,\epsilon}X^{R_D-D+\epsilon}$.

On the arc with centre $a/q$, write $\theta=a/q+\beta$ modulo one.
Put $X_0=\lfloor X\rfloor$. The arc condition gives
$|\beta|\le X_0^{1-D}/(2Dq)$. With the parameter $X_0^D$ in
\cite[Theorem~4.1, (4.14)]{Vaughan}, we may therefore use the
short-arc error and the integral version of the main term.
By \cite[Theorem~4.2]{Vaughan}, Lemma~\ref{lem:diagonal-local}
and $X_0\asymp X$, we obtain
\[
 |g(\theta)|
 \ll_{D,\delta} X q^{-1/D}(1+X^D|\beta|)^{-1/D}
                  +q^{1/2+\delta}
 \ll_{D,\delta} X^{1+\delta}
       \bigl(q(1+X^D|\beta|)\bigr)^{-1/D}
\]
for every $\delta>0$, since $q(1+X^D|\beta|)\le X/D$.
We have $R_D>Q/2\ge2D$. Taking $\delta=\epsilon/R_D$ and
summing over at most $q$ arcs for each $q$ yields
\[
 \int_{\mathcal M}|g(\theta)|^{R_D}\dd\theta
 \ll_{D,\epsilon}X^{R_D-D+\epsilon}
 \sum_{q\ge1}q^{1-R_D/D}
 \int_{\R}(1+|u|)^{-R_D/D}\dd u.
\]
Both factors converge. This proves \eqref{eq:unrestricted-endpoint}.
Since $m_D\ge R_D$, the trivial bound $|g|\le X$ gives the
corresponding estimate at $m_D$. As $m_D$ is even, orthogonality
identifies this last moment with a count of equal sums of $m_D/2$
powers. Restricting the variables to $\mathcal S(Z)$ can only
decrease that count.
\end{proof}

\begin{lemma}\label{lem:input-moments}
For every $\epsilon>0$ there exists $\eta_m=\eta_m(D,\epsilon)>0$
such that
\begin{equation}\label{eq:smooth-moment-input}
 \int_0^1|f_D(\theta;X,Z)|^s\dd\theta
 \ll_{D,\epsilon}X^{s-D+\epsilon}
\end{equation}
for $s=\sstar(D)$ and $1\le Z\le X^{\eta_m}$.
The estimate also holds for $s=m_D$ and all $1\le Z\le X$.
\end{lemma}
\begin{proof}
In degree three use \cite[Lemma~6.3]{DS} with $s=7.5907$.
In degree four use \cite[Theorem~1.2]{BW4} with $s=11.95597$.
For degrees five and six let $S_j^{(D)}(X,Z)$ count solutions of
\[
 \sum_{i=1}^j u_i^D=\sum_{i=1}^j v_i^D,
 \qquad u_i,v_i\in\mathcal S(Z)\cap[1,X].
\]
For $R=X^{\eta_m}$ with $\eta_m$ sufficiently small, the estimates
of Vaughan and Wooley \cite[Section~2 and Appendix, p.~236]{VW95} give
\[
 S_9^{(5)}(X,R)\ll X^{13},\qquad
 S_{12}^{(6)}(X,R)\ll_\epsilon X^{18+\epsilon}.
\]
The two choices of $\eta_m$ may be different. Orthogonality gives
\[
 \int_0^1|f_D(\theta;X,Z)|^{2j}\dd\theta
 =S_j^{(D)}(X,Z)\le S_j^{(D)}(X,R)\qquad (Z\le R).
\]
This proves the estimates for $s=18$ and $24$, respectively.

For $D\ge5$ the smooth moment threshold in
\cite[Table~2]{RY} is
\begin{equation}\label{eq:smooth-threshold}
 \tsmo(D)=
 \begin{cases}
  19,&D=5,\\
  8D-23,&6\le D\le19,\\
  \lceil D(\log D+4.20032)\rceil,&D\ge20.
 \end{cases}
\end{equation}
For $D\ge7$ we retain the real moment order in the argument of
Br\"udern and Wooley \cite{BWlarge}. In their notation, let
$\Delta_v$ denote an admissible exponent for a moment of order $v$,
meaning that the right side of \eqref{eq:smooth-moment-input}
may be replaced by $X^{v-D+\Delta_v+\epsilon}$ at $s=v$ in the
small-power range. Choose a family of admissible exponents
including the bounds used below, taking the better bound whenever
two are available at the same order. One may use the trivial
exponent $\Delta_u=D$ at all unused orders. Write
\[
 \tau(D)=\max_{w\in\N}\frac{D-2\Delta_{2w}}{4w^2},
 \qquad G_0(D)=\inf_{v\ge2}\left(v+\frac{\Delta_v}{\tau(D)}\right).
\]
Here $\tau(D)>0$. We claim that $G_0(D)<\sstar(D)$.
For $7\le D\le20$ take $w=D-1$ and use the entries
$\Delta_{2w},\Delta_v$ in \cite[Table~3, p.~187]{RY} for
$D\le13$ and in \cite[Table~2]{BWlarge} for $D\ge14$.
In the former table the column labelled $v$ gives half the moment
order used here. Our moment orders $v$ in increasing order of $D$ are
\[
 32,38,44,50,56,62,70,76,82,90,96,104,110,118.
\]
Substitution of the tabulated exponents gives
\[
 G_0(D)\le v+\frac{4(D-1)^2\Delta_v}{D-2\Delta_{2D-2}}
 <8D-23.09.
\]
The smallest gap from $8D-23$ occurs for $D=9$, where the
middle expression is less than $48.909$. For $D\ge21$, the
estimate in \cite[(7.8) and the proof of Theorem~1.1]{BWlarge}
gives $G_0(D)\le D(\log D+4.2003199)<\sstar(D)$.

Put $s=\sstar(D)$. There is thus a $v\ge2$ with
$v+\Delta_v/\tau(D)<s$. Since $\Delta_v\ge0$, we have $v<s$.
Consequently \cite[(5.1) and (5.3)]{BWlarge} give a minor arc
exponent $\Delta_s^*\le\Delta_v-(s-v)\tau(D)<0$.
As $s\ge2D+3$, we can apply \cite[Theorem~6.1]{BWlarge}
with $P=X$, $R=Z$ and $Q=1$. By the convention following
\cite[Lemma~2.1]{BWlarge}, this bounds the moment off
$\|\theta\|_{\T}\le X^{-D}$ by $O_D(X^{s-D})$ uniformly for
$2\le Z\le X^{\eta_m}$ with $\eta_m$ sufficiently small.
On the omitted arc the bound $|f_D|\le X$ suffices. For
$1\le Z<2$ the sum has only one term.

The assertion for $m_D$ follows from Lemma~\ref{lem:endpoint}.
\end{proof}

For comparison, when $D\ge5$ the matrix of \eqref{eq:diagonal-form} has $n$
disjoint nonsingular one-column submatrices, so the variable
condition of \cite[Theorem~1.5]{RY} becomes $n\ge\tsmo(D)+1$.
In degrees five through nineteen the moment orders used here allow
one fewer variable. In degree twenty the sufficient number drops
from $145$ to $137$. The strict inequality
in \eqref{eq:diagonal-threshold} leaves room to absorb the
$X^\epsilon$ loss in degree six.

By Drappeau and Shao \cite[Theorem~2.2]{DS} there are constants
$K=K(D)>0$ and $c=c(D)>0$ such that
\begin{equation}\label{eq:smooth-pointwise-input}
 |f_D(\theta;X,Z)|\ll_D \Psi(X,Z)(q^{-1}+qX^{-D})^c
\end{equation}
when $(\log X)^K\le Z\le X$ and $\theta$ has a reduced rational
approximation $a/q$ with $|\theta-a/q|\le q^{-2}$.
Frequencies may be read modulo one.

\subsection{Local convergence for diagonal forms}
For $\mathbf c=(c_1,\ldots,c_n)$ with each $c_j>0$, put
\begin{equation}\label{eq:rect-real}
 \begin{aligned}
 I_{\mathbf c}(\gamma)&=\prod_{j=1}^n
 \int_0^{c_j}\e(\gamma a_j u^D)\dd u,\\
 J_{\mathbf c}(\tau)&=\int_\R I_{\mathbf c}(\gamma)
 \e(-\gamma\tau)\dd\gamma.
 \end{aligned}
\end{equation}
The dependence on the coefficients $a_j$ is implicit.

\begin{lemma}\label{lem:diagonal-local}
If $n>2D$, then $\Sf_F(t)$ converges absolutely, uniformly in $t$,
and $J_{\mathbf c}(\tau)$ converges absolutely, uniformly in $\tau$.
\end{lemma}
\begin{proof}
Write $S_D(q,b)=\sum_{r\bmod q}\e(br^D/q)$. By
\cite[Theorem~4.2]{Vaughan},
\[
 |S_D(q,b)|\ll_D q^{1-1/D}\qquad ((b,q)=1).
\]
For $(b,q)=1$ and $g_j=(q,a_j)$ we have
\[
 S_D(q,ba_j)=g_jS_D(q/g_j,ba_j/g_j).
\]
Consequently $|S_D(q,ba_j)|\ll_D q^{1-1/D}g_j^{1/D}
\ll_{D,a_j}q^{1-1/D}$. Factoring $A_F(q,b)$ gives
\begin{equation}\label{eq:diagonal-complete}
 q^{-n}\sum_{\substack{b\bmod q\\(b,q)=1}}|A_F(q,b)|
 \ll_F q^{1-n/D},
\end{equation}
which is summable for $n>2D$. For the real integral, scaling and
integration by parts away from zero give
\[
 \int_0^{c_j}\e(\gamma a_j u^D)\dd u
 \ll_{D,a_j,c_j}(1+|\gamma|)^{-1/D}.
\]
Thus $I_{\mathbf c}(\gamma)\ll_{F,\mathbf c}(1+|\gamma|)^{-n/D}$,
which is integrable for $n>D$.
\end{proof}

\subsection{An estimate off fixed major arcs}
\begin{lemma}\label{lem:diagonal-minor}
Fix a nonzero integer $a_1$ and $c_1>0$. Write $X=c_1B$ and
suppose $(\log X)^{K(D)}\le Z\le X$. For each sufficiently large
fixed $T$ and all sufficiently large $B$ in terms of $T$,
\begin{equation}\label{eq:diagonal-minor}
 \sup_{\alpha\in\mfr_T(B)}|f_D(a_1\alpha;X,Z)|
 \ll_D \Psi(X,Z)T^{-c(D)/2}.
\end{equation}
\end{lemma}
\begin{proof}
Put $\theta=a_1\alpha$ and $Q=\lfloor X^DT^{-1/2}\rfloor$.
Dirichlet's approximation theorem gives coprime $a,q$ with
\[
 1\le q\le Q,\qquad |q\theta-a|\le Q^{-1}\le 2T^{1/2}X^{-D}.
\]
If $q\le T^{1/2}$, reduce $a/(a_1q)$ to $b/d$ with $d>0$.
Then
\[
 d\le |a_1|T^{1/2},\qquad
 |d\alpha-b|=\frac{d}{|a_1|q}|q\theta-a|
 \le 2c_1^{-D}T^{1/2}B^{-D}.
\]
For $T$ sufficiently large in terms of $a_1,c_1,D$, these
inequalities put $\alpha$ in $\Mfr_T(B)$. Thus on $\mfr_T(B)$
we have $q>T^{1/2}$, $qX^{-D}\le T^{-1/2}$ and
$|\theta-a/q|\le(qQ)^{-1}\le q^{-2}$.
The result follows from \eqref{eq:smooth-pointwise-input}.
\end{proof}

\subsection{A linear bound for the number of variables}\label{sec:linear}

The preceding thresholds use published moment estimates. Wooley's
preprint \cite{Wlinear} gives a further choice for $D\ge8$.
We state the implication separately because it uses the estimates
of Appendix~A of that preprint, including its numerical bounds
for $D\le5000$. The main theorems use none of these computations.
Define
the even integer $L_D$ for $8\le D\le20$ by the table
\[
\setlength{\arraycolsep}{3.2pt}
\begin{array}{c|rrrrrrrrrrrrr}
D&8&9&10&11&12&13&14&15&16&17&18&19&20\\ \hline
L_D&40&46&52&58&64&70&76&82&88&96&102&108&114
\end{array}
\]
and for $D\ge21$ put
\[
 L_D=2\left\lceil\frac{6.22D-0.54\sqrt D}{2}\right\rceil.
\]

\begin{corollary}\label{cor:linear}
Assume the moment estimates from Appendix~A of \cite{Wlinear}
specified below. For $D\ge8$, Theorems~\ref{thm:diagonal} and~\ref{thm:polylog}
remain valid with $\sstar(D)$ replaced throughout by $L_D$. In
particular, $n>L_D$ suffices, with the small fixed-power cutoff
chosen using this moment and with $s_0=L_D$ in
\eqref{eq:polylog-A0}. The separate range $n>m_D$ is unchanged.
\end{corollary}
\begin{proof}
For $8\le D\le20$, $L_D$ is the least even integer strictly greater
than $\mathcal Y^{\mathrm{VW}}(D)$ in \cite[Table~9]{Wlinear}.
By \cite[Proposition~A.38, the paragraph following the proof of
Theorem~A.4, and Theorem~2.5(i)]{Wlinear}, for a
sufficiently small fixed $\eta_0=\eta_0(D)>0$,
\[
 \int_0^1 |f_D(\theta;X,X^{\eta_0})|^{L_D}\dd\theta
 \ll_D X^{L_D-D}.
\]
For $D\ge21$ the same estimate follows from
\cite[Theorems~A.4 and~1.4]{Wlinear}, since the constant
$C_0^\star$ in \cite[(A.1)]{Wlinear} is less than $6.22$.
By orthogonality this even moment counts solutions of
$\sum_{j\le L_D/2}u_j^D=\sum_{j\le L_D/2}v_j^D$ with all variables
in $\mathcal S(X^{\eta_0})\cap[1,X]$. Decreasing the friability bound to
any $1\le Z\le X^{\eta_0}$ can only decrease the count. Hence
$|f_D|\le X$ gives \eqref{eq:smooth-moment-input} for all $s\ge L_D$
uniformly in this range of $Z$. Since $L_D>2D+2$, the proofs in
Sections~\ref{sec:diagonal} and~\ref{sec:polylog-proof} apply with
this choice.
\end{proof}

\section{Saddle-point densities and polylogarithmic transfer}\label{sec:polylog-transfer}

\subsection{Fixed-modulus limits at logarithmic powers}

Fix $A>1$, put $y=(\log B)^A$, and write
\[
\sigma=1-1/A\in(0,1),\qquad H_B=\Psi(B,y).
\]
For $x>1$ and $y\ge2$, let $\alpha(x,y)$ be the unique positive
solution of
\[
\sum_{p\le y}\frac{\log p}{p^{\alpha(x,y)}-1}=\log x.
\]
By \cite[Theorem~2(i)]{HT86} and \cite[Section~1.2]{DS},
\begin{equation}\label{eq:polylog-size}
\alpha(B,y)\longrightarrow\sigma,\qquad H_B=B^{\sigma+o(1)}.
\end{equation}

The residue probabilities below are the fixed-modulus limits of the
prime-power weights of Drappeau and Shao
\cite[Section~8 and Appendix~A]{DS}, extended multiplicatively to
arbitrary moduli. Let $\varphi$ denote Euler's totient function,
with $\varphi(1)=1$.
For $q\ge1$ and $r\bmod q$, define the probability mass
\begin{equation}\label{eq:polylog-mu}
\mu_{q,\sigma}(r)
=\frac{d^{-\sigma}}{\varphi(q/d)}
  \prod_{p\mid q/d}(1-p^{-\sigma}),\qquad d=(r,q).
\end{equation}
The empty product is one, so $\mu_{1,\sigma}(0)=1$ and
$\mu_{q,\sigma}(0)=q^{-\sigma}$. For $v=\min\{v_p(r),k\}$ we have
\[
\mu_{p^k,\sigma}(r)=
\begin{cases}
\displaystyle\frac{(1-p^{-\sigma})p^{(1-\sigma)v}}{\varphi(p^k)},&v<k,\\[4pt]
p^{-k\sigma},&v=k.
\end{cases}
\]
The total mass at valuation $j<k$ is $(1-p^{-\sigma})p^{-j\sigma}$.
Together with the mass $p^{-k\sigma}$ at zero these masses sum to one.
Thus the probability of divisibility by $p^j$ is $p^{-j\sigma}$ for
$0\le j\le k$. Since residues of the same valuation have equal mass,
the distributions are compatible under reduction of prime powers.
Formula~\eqref{eq:polylog-mu} gives multiplicativity under the Chinese
remainder theorem, hence compatibility for arbitrary moduli.
At $\sigma=1$ the distribution is uniform. For $\sigma<1$ and
$1\le j\le k$ we have $p^{-j\sigma}>p^{-j}$.

\begin{lemma}\label{lem:polylog-fixedq}
For every fixed $c>0$,
\begin{equation}\label{eq:polylog-scale}
\frac{\Psi(cB,(\log B)^A)}{\Psi(B,(\log B)^A)}\longrightarrow c^\sigma.
\end{equation}
For every fixed modulus $q$ and residue $r\bmod q$,
\begin{equation}\label{eq:polylog-AP}
\#\{1\le m\le cB:P^+(m)\le y,\ m\equiv r\pmod q\}
=\bigl(c^\sigma\mu_{q,\sigma}(r)+o(1)\bigr)H_B.
\end{equation}
Equivalently, against every continuous compactly supported test
function on $\R$, we have
\begin{equation}\label{eq:polylog-weak}
\frac1{H_B}\sum_{\substack{m\in\mathcal S_\pm(y)\\m\equiv r\ (q)}}
\delta_{m/B}
\quad\longrightarrow\quad
\mu_{q,\sigma}(r)\,\sigma|z|^{\sigma-1}\dd z.
\end{equation}
\end{lemma}
\begin{proof}
Theorem~2(i) of Hildebrand and Tenenbaum \cite{HT86} gives
$\alpha(cB,y)\to\sigma$ for every fixed $c>0$. Their
Theorem~3 states, uniformly for $x\ge y\ge2$ and $1\le c\le y$,
\[
\Psi(cx,y)=c^{\alpha(x,y)}\Psi(x,y)
\left(1+O\left(\frac1u+\frac{\log y}{y}\right)\right),
\qquad u=\frac{\log x}{\log y}.
\]
Since $u\to\infty$ and $y\to\infty$, this proves
\eqref{eq:polylog-scale} for $c\ge1$. For $0<c<1$, apply the same
theorem at $x=cB$ with multiplier $1/c$ and invert the ratio.

For a fixed modulus $Q\ge2$, Harper's theorem
\cite[Theorem~1]{HarperAP} gives equidistribution among reduced
residues as $B\to\infty$. Indeed, for any fixed $0<\delta<4\sqrt e$,
we eventually have $y\le cB$ and $2\le Q\le y^{4\sqrt e-\delta}$,
while $\log(cB)/\log Q\to\infty$. For $Q=1$ there is a single class.
Write $\mu_{\mathrm{Mob}}$ for the M\"obius function and put
\[
\Psi_Q(X,y)=\#\{1\le m\le X:P^+(m)\le y,\ (m,Q)=1\}.
\]
For sufficiently large $B$, every divisor of
$\operatorname{rad}(Q)=\prod_{p\mid Q}p$ is $y$-friable.
Inclusion--exclusion and \eqref{eq:polylog-scale} yield
\[
\frac{\Psi_Q(cB,y)}{H_B}
=\sum_{h\mid\operatorname{rad}(Q)}\mu_{\mathrm{Mob}}(h)
 \frac{\Psi(cB/h,y)}{H_B}
\longrightarrow c^\sigma\prod_{p\mid Q}(1-p^{-\sigma}).
\]
For a general residue put $d=(r,q)$ and $Q=q/d$.
The substitution $m=dv$ gives the reduced residue $r/d$ modulo $Q$
with endpoint $cB/d$. Since $d$ is eventually $y$-friable, Harper's
theorem and the preceding limit, applied with $c/d$ in place of $c$,
give \eqref{eq:polylog-AP}. Taking differences of interval counts
and using $\mu_{q,\sigma}(-r)=\mu_{q,\sigma}(r)$ gives the limits on
both half-lines. The mass of $[-\varepsilon,\varepsilon]$ tends to
$2\mu_{q,\sigma}(r)\varepsilon^\sigma$. Approximation by step functions
now proves \eqref{eq:polylog-weak}.
\end{proof}

For a homogeneous form $F$ in $n$ variables and a weight
$w\in C_c^\infty(\R^n)$, define
\begin{align}
A_{F,\sigma}(q,b)&=
\sum_{\mathbf r\bmod q}\Bigl(\prod_{j=1}^n\mu_{q,\sigma}(r_j)\Bigr)
\e(bF(\mathbf r)/q),\label{eq:polylog-A}\\
\Sf_{F,\sigma}(t)&=
\sum_{q\ge1}\sum_{\substack{b\bmod q\\(b,q)=1}}
A_{F,\sigma}(q,b)\e(-bt/q),\label{eq:polylog-series}\\
I_{F,w,\sigma}(\gamma)&=
\sigma^n\int_{\R^n}w(\mathbf z)
 \Bigl(\prod_{j=1}^n|z_j|^{\sigma-1}\Bigr)\e(\gamma F(\mathbf z))\dd\mathbf z,
\label{eq:polylog-real}\\
J_{F,w,\sigma}(\tau)&=\int_{\R}
I_{F,w,\sigma}(\gamma)\e(-\gamma\tau)\dd\gamma.\label{eq:polylog-J}
\end{align}
We use \eqref{eq:polylog-series} and \eqref{eq:polylog-J} when
they converge absolutely. The probabilities in \eqref{eq:polylog-A}
already normalize the complete sum, so \eqref{eq:polylog-series}
contains no additional factor $q^{-n}$. In particular
$A_{F,1}(q,b)=q^{-n}A_F(q,b)$ and $I_{F,w,1}=I_{F,w}$.
For $A>1$ write
\[
 S^{\log}_{A,w}(\alpha;B)=\mathcal E_w(\alpha;B,(\log B)^A).
\]
Tensoring Lemma~\ref{lem:polylog-fixedq} gives
\begin{equation}\label{eq:polylog-fixed-major}
H_B^{-n}S^{\log}_{A,w}(b/q+\gamma/B^D;B)
\longrightarrow A_{F,\sigma}(q,b)I_{F,w,\sigma}(\gamma)
\end{equation}
for fixed $q,b$, uniformly on compact $\gamma$-intervals.
The uniformity follows from bounded normalized masses on the support
of $w$ and the finite-net argument used in
Lemma~\ref{lem:fixed-modulus}.

\begin{hypothesis}[Polylogarithmic minor arcs]\label{hyp:polylog-minor}
For the specified $F,A,w$, with the arcs in \eqref{eq:fixed-arcs},
\begin{equation}\label{eq:polylog-minor-hyp}
\lim_{T\to\infty}\limsup_{B\to\infty}
\frac{B^D}{H_B^n}
\int_{\mfr_T(B)}|S^{\log}_{A,w}(\alpha;B)|\dd\alpha=0.
\end{equation}
\end{hypothesis}

\begin{theorem}[Conditional polylogarithmic transfer]\label{thm:polylog-transfer}
Fix $A>1$, a homogeneous integral form $F$, and
$w\in C_c^\infty(\R^n)$. Suppose
\begin{equation}\label{eq:polylog-local-hyp}
\sum_{q\ge1}\sum_{\substack{b\bmod q\\(b,q)=1}}
|A_{F,\sigma}(q,b)|<\infty,
\qquad I_{F,w,\sigma}\in L^1(\R),
\end{equation}
and assume Hypothesis~\ref{hyp:polylog-minor}. Then
\begin{equation}\label{eq:polylog-transfer}
N_t^w(F,y,B)=\Sf_{F,\sigma}(t)J_{F,w,\sigma}(t/B^D)
\frac{H_B^n}{B^D}+o_{F,A,w}\left(\frac{H_B^n}{B^D}\right)
\end{equation}
uniformly for all $t\in\Z$.
\end{theorem}
\begin{proof}
Orthogonality and \eqref{eq:polylog-fixed-major} identify the
normalized contribution of the fixed major arcs as
\[
\sum_{q\le T}\sum_{\substack{b\bmod q\\(b,q)=1}}
A_{F,\sigma}(q,b)\e(-bt/q)
\int_{|\gamma|\le T/q}I_{F,w,\sigma}(\gamma)
\e(-\gamma t/B^D)\dd\gamma+o_T(1).
\]
Put
\[
C_\sigma(q)=\sum_{\substack{b\bmod q\\(b,q)=1}}|A_{F,\sigma}(q,b)|.
\]
The two truncation errors are bounded by
\[
\sum_{q>T}C_\sigma(q)\|I_{F,w,\sigma}\|_1
+\sum_{q\le T}C_\sigma(q)
\int_{|\gamma|>T/q}|I_{F,w,\sigma}(\gamma)|\dd\gamma.
\]
Both terms tend to zero by \eqref{eq:polylog-local-hyp} and
dominated convergence. The normalized minor-arc contribution tends
to zero in the order of limits in \eqref{eq:polylog-minor-hyp}.
Since all target phases have modulus one, the estimates are uniform
in $t$.
\end{proof}

For general forms we do not deduce Hypothesis~\ref{hyp:polylog-minor}
from the Birch rank condition. The normalization in
\eqref{eq:polylog-minor-hyp} is essential, since $H_B/B\to0$.
For nonzero nonnegative weights we explain below how
the hypothesis itself implies local convergence.

\subsection{Weighted diagonal local factors}
From here on we also use the residue probabilities and real weights
at $\sigma=1$. In this case they give the uniform distribution on
residue classes and Lebesgue measure, respectively.

\begin{lemma}\label{lem:polylog-diagonal-local}
Let $D\ge3$, $0<\sigma\le1$, and
$F(\mathbf x)=\sum_{j=1}^n a_jx_j^D$ with fixed nonzero integers
$a_j$. If
\begin{equation}\label{eq:polylog-local-condition}
n\sigma>D+1,
\end{equation}
then
\[
\sum_{q\ge1}\sum_{\substack{b\bmod q\\(b,q)=1}}
|A_{F,\sigma}(q,b)|<\infty.
\]
For every $0<\sigma\le1$ and $w\in C_c^\infty(\R^n)$, even
without \eqref{eq:polylog-local-condition}, we have
\begin{equation}\label{eq:polylog-real-bound}
I_{F,w,\sigma}(\gamma)\ll_{F,w,\sigma}
(1+|\gamma|)^{-n\sigma/D}.
\end{equation}
Under \eqref{eq:polylog-local-condition} both the singular series
and the real integral are absolutely
convergent and uniformly bounded in their target arguments.
\end{lemma}
\begin{proof}
Set
\[
U_\sigma(p^k,c)=\sum_{r\bmod p^k}
\mu_{p^k,\sigma}(r)\e(cr^D/p^k),\qquad U_\sigma(1,c)=1.
\]
For $(b,p)=1$ we have
\[
A_{F,\sigma}(p^k,b)=\prod_{j=1}^n U_\sigma(p^k,ba_j).
\]
Suppose first that $p\nmid D\prod_{j=1}^n a_j$. Throughout this
calculation at a good prime take $p\nmid c$, as holds for each
$c=ba_j$. For $k\ge2$, partition the units modulo $p^k$ according to
their residue modulo $p$. On each class the translation
$r\mapsto r+p^{k-1}$ preserves the weight and multiplies the phase by
the constant $\e(cDr^{D-1}/p)\ne1$. The unit contribution therefore
vanishes. The multiples $r=pu$ have total mass $p^{-\sigma}$.
Conditionally on $p\mid r$, the distribution of $u$ modulo $p^{k-1}$
is $\mu_{p^{k-1},\sigma}$ by \eqref{eq:polylog-mu}. Reduction of the
modulus gives
\[
U_\sigma(p^k,c)=
\begin{cases}
p^{-\sigma},&2\le k\le D,\\
p^{-\sigma}U_\sigma(p^{k-D},c),&k>D.
\end{cases}
\]

At depth one let $\chi_0$ be the principal multiplicative character
modulo $p$. For $v\in\mathbf F_p^\times$ the number of roots of
$u^D=v$ in $\mathbf F_p^\times$ is $\sum_{\chi^D=\chi_0}\chi(v)$.
In the unweighted complete sum the principal character contributes
$-1$, cancelling the term at zero. The other Gauss sums have modulus
$p^{1/2}$ by \cite[Chapter~4]{Vaughan}. Hence
\[
\left|\sum_{u\bmod p}\e(cu^D/p)\right|\le (D-1)p^{1/2}.
\]
Inserting the weights gives
\[
U_\sigma(p,c)=p^{-\sigma}
 +\frac{1-p^{-\sigma}}{p-1}\sum_{u\in\mathbf F_p^\times}\e(cu^D/p)
 \ll_D p^{-\sigma}+p^{-1/2}.
\]
Thus, writing $k=\ell D+r$, with $\ell\ge0$ and $1\le r\le D$,
\[
|A_{F,\sigma}(p^k,b)|\ll_{D,n}
\begin{cases}
p^{-\ell n\sigma}(p^{-n\sigma}+p^{-n/2}),&r=1,\\
p^{-(\ell+1)n\sigma},&2\le r\le D.
\end{cases}
\]
Summing first over $b$ and then over blocks of $D$ exponents, we obtain
\begin{equation}\label{eq:polylog-prime-sum}
\begin{aligned}
\sum_{k\ge1}C_\sigma(p^k)
&\ll_{D,n}\sum_{\ell\ge0}p^{\ell(D-n\sigma)}
 \bigl(p^{1-n\sigma}+p^{1-n/2}+p^{D-n\sigma}\bigr)\\
&\ll_{D,n,\sigma}p^{D-n\sigma}+p^{1-n/2}.
\end{aligned}
\end{equation}
Condition \eqref{eq:polylog-local-condition}
also implies $n>4$, since $D\ge3$ and $\sigma\le1$. Both exponents
on the right of \eqref{eq:polylog-prime-sum} are therefore less
than $-1$.

At a bad prime put
$h=v_p(D)$. For a unit coefficient $c$, the sum on unit residues
vanishes whenever $k\ge2h+2$. On a fixed nonzero residue modulo
$p$, translation by $p^{k-h-1}$ multiplies the phase by
\[
\e\bigl(c(D/p^h)r^{D-1}/p\bigr)\ne1,
\]
while the higher binomial terms are divisible by $p^k$, since
$2(k-h-1)\ge k$. The translation preserves the residue class and
its constant weight. For $k\ge\max\{D+1,2h+2\}$ the preceding
recurrence therefore remains valid. As the finitely many initial
sums have absolute value at most one, it follows that
\[
U_\sigma(p^k,c)\ll_{p,D,\sigma}p^{-k\sigma/D}
\qquad((c,p)=1).
\]
If $c=p^v c_0$ with $p\nmid c_0$, reduction gives
$U_\sigma(p^k,c)=U_\sigma(p^{k-v},c_0)$ for $k>v$ and
$U_\sigma(p^k,c)=1$ for $k\le v$. Since $v_p(ba_j)=v_p(a_j)$,
each fixed bad prime satisfies
\[
C_\sigma(p^k)\ll_{p,F,\sigma}p^{k(1-n\sigma/D)}.
\]
This is summable because $n\sigma>D$. The Chinese remainder theorem
makes $C_\sigma$ multiplicative, so \eqref{eq:polylog-prime-sum} gives
\[
\sum_{q\ge1}C_\sigma(q)
=\prod_p\left(1+\sum_{k\ge1}C_\sigma(p^k)\right)<\infty.
\]

For the real estimate fix $a\ne0$ and $R>0$. Uniformly for $0\le c\le R$,
\[
\left|\sigma\int_0^c z^{\sigma-1}\e(\gamma a z^D)\dd z\right|
\ll_{a,D,\sigma,R}(1+|\gamma|)^{-\sigma/D}.
\]
For $|\gamma|\ge1$, substitute $u=|a\gamma|z^D$ and use the uniform
boundedness of the partial integrals of $u^{\sigma/D-1}\e(\pm u)$,
which follows by integration by parts on $[1,\infty)$.
Choose $R$ with $\supp w\subset(-R,R)^n$. On each orthant write
$W(\mathbf u)=w(\epsilon_1u_1,\ldots,\epsilon_nu_n)$, where
$\epsilon_j\in\{-1,1\}$ and $0\le u_j\le R$. Then
\[
W(\mathbf u)=(-1)^n\int_{\prod_j[u_j,R]}
(\partial_1\cdots\partial_n W)(\mathbf c)\dd\mathbf c.
\]
Fubini's theorem reduces the estimate to products of the preceding
one-dimensional bounds with $a=\epsilon_j^D a_j$. This proves
\eqref{eq:polylog-real-bound}, which is integrable whenever
$n\sigma>D$.
\end{proof}

\begin{remark}[Sharpness of the absolute convergence condition]
At every good prime the recurrence gives
\[
A_{F,\sigma}(p^D,b)=p^{-n\sigma}\quad((b,p)=1),\qquad
C_\sigma(p^D)=(1-p^{-1})p^{D-n\sigma}.
\]
Since $\sum_p p^{-1}$ diverges, the double series of absolute values
diverges for $n\sigma\le D+1$, including equality. At $t=0$ the terms
with $q=p^D$ are positive. For $p\nmid t$, however,
\[
\sum_{\substack{b\bmod p^D\\(b,p)=1}}\e(-bt/p^D)=0,
\]
as one sees by subtracting the sum over multiples of $p$ from the
full sum. Thus the necessity argument concerns absolute values taken
before summing over $b$.
\end{remark}

\subsection{The weighted real measure and positivity}

\begin{lemma}\label{lem:polylog-ball-real}
Let $0<\sigma\le1$ and let $F$ be diagonal with nonzero coefficients
and $n\sigma>D$.
On the part of the cone $F(\mathbf z)=0$ with $z_1\cdots z_n\ne0$ put
\[
\dd\nu_{F,\sigma}(\mathbf z)
=\frac{\sigma^n\prod_j|z_j|^{\sigma-1}}
{\|\nabla F(\mathbf z)\|_2}\dd\mathcal H^{n-1}(\mathbf z).
\]
Extending this measure by zero to the coordinate hyperplanes gives a
locally finite measure. It assigns zero mass to the origin, every
hyperplane $z_i=c$, and every centered sphere. Define
\begin{equation}\label{eq:polylog-ball-density}
J_{F,\sigma}(0)
=\int_{\substack{F(\mathbf z)=0,\ 0<\|\mathbf z\|_2\le1\\
z_1\cdots z_n\ne0}}
\frac{\sigma^n\prod_j|z_j|^{\sigma-1}}
{\|\nabla F(\mathbf z)\|_2}\dd\mathcal H^{n-1}(\mathbf z).
\end{equation}
This integral is finite. For a positive rectangle
$R_{\mathbf c}=\prod_j(0,c_j]$, put
\begin{equation}\label{eq:polylog-rect-real}
\begin{aligned}
I_{\mathbf c,\sigma}(\gamma)
&=\prod_j\int_0^{c_j}\sigma u^{\sigma-1}
\e(\gamma a_j u^D)\dd u,\\
J_{\mathbf c,\sigma}(\tau)&=\int_\R
I_{\mathbf c,\sigma}(\gamma)\e(-\gamma\tau)\dd\gamma.
\end{aligned}
\end{equation}
Then $J_{\mathbf c,\sigma}(0)=\nu_{F,\sigma}(R_{\mathbf c})$ and
$J_{F,w,\sigma}(0)=\int w\dd\nu_{F,\sigma}$ for every
$w\in C_c^\infty(\R^n)$.
\end{lemma}
\begin{proof}
The diagonal cone is regular away from the origin. On a compact
annulus cover it by finitely many charts, each obtained by solving
for a coordinate $z_i$ bounded away from zero. In the free coordinates
the coarea density on such a chart is
\[
\frac{\sigma^n|z_i|^{\sigma-1}}{|\partial_iF(\mathbf z)|}
\prod_{j\ne i}|z_j|^{\sigma-1}
\ll \prod_{j\ne i}|z_j|^{\sigma-1},
\]
which is locally integrable since $\sigma>0$. Each nonzero point of
the cone has at least two nonzero coordinates. For any given hyperplane
$z_j=c$ we can therefore choose $i\ne j$, so this hyperplane is null
in the free coordinates. Euler's identity gives transversality to
centered spheres of positive radius. They too are null.

For $r>0$ and Borel sets $E$, homogeneity gives
\begin{equation}\label{eq:polylog-measure-scale}
\nu_{F,\sigma}(rE)=r^{n\sigma-D}\nu_{F,\sigma}(E).
\end{equation}
Summing over dyadic annuli shows that the mass of a ball of radius
$r$ centered at the origin is $O(r^{n\sigma-D})$. Integrating the
radial factor $r^{n\sigma-D-1}$ gives
\[
J_{F,\sigma}(0)=\frac{\sigma^n}{n\sigma-D}
\int_{\substack{\boldsymbol\omega\in S^{n-1},\ F(\boldsymbol\omega)=0\\
\omega_1\cdots\omega_n\ne0}}
\frac{\prod_j|\omega_j|^{\sigma-1}}
{\|\nabla F(\boldsymbol\omega)\|_2}
\dd\mathcal H^{n-2}(\boldsymbol\omega).
\]

To identify the rectangular Fourier integral, first restrict every
coordinate to $[\varepsilon,c_j]$. The weight is then smooth on the
box, the zero cone is regular, and the boundary hyperplanes are
transverse at the zero level. In submersion coordinates, dominated
convergence and nullity of the boundary show that the pushforward
density is continuous at zero. Coarea and Fourier inversion therefore
identify its value with the coarea integral on this box.
Each one-dimensional Fourier factor is a
difference of two anchored factors. The bound
$O((1+|\gamma|)^{-\sigma/D})$ in the proof of
Lemma~\ref{lem:polylog-diagonal-local} is uniform in the lower
endpoint. Since $n\sigma>D$, dominated convergence on the Fourier
side and monotone convergence on the coarea side let
$\varepsilon\downarrow0$. This proves the rectangular identity.
For smooth weights, the mixed-derivative representation by anchored
rectangles used in that lemma and Fubini give the same identity.
\end{proof}

\begin{proposition}[Weighted Euler factors]\label{prop:polylog-positivity}
Let $0<\sigma\le1$ and let $F$ be diagonal with nonzero coefficients
and $n\sigma>D+1$.
The weighted singular series has the Euler product
\begin{align}
\Sf_{F,\sigma}(t)&=\prod_p\beta_{p,F,\sigma}(t),\label{eq:polylog-euler}\\
\beta_{p,F,\sigma}(t)&=
\lim_{k\to\infty}p^k
\sum_{\substack{\mathbf r\bmod p^k\\F(\mathbf r)\equiv t\ (p^k)}}
\prod_{j=1}^n\mu_{p^k,\sigma}(r_j).\notag
\end{align}
These factors are nonnegative. If $F=t$ has a nonsingular integral
$p$-adic solution at every prime, the product is positive. A nonzero
real zero of $F$ makes $J_{F,\sigma}(0)>0$.
\end{proposition}
\begin{proof}
As in \cite[Appendix~A]{DS}, compatibility of the residue probabilities
and finite Fourier inversion identify the expression at depth $k$ with
\[
1+\sum_{\ell=1}^k\sum_{\substack{b\bmod p^\ell\\(b,p)=1}}
A_{F,\sigma}(p^\ell,b)\e(-bt/p^\ell).
\]
Indeed, grouping the additive characters by their exact denominator
$p^\ell$ reduces the measure modulo $p^\ell$. Absolute convergence
and the Chinese remainder theorem now give \eqref{eq:polylog-euler}.
For every residue $r$,
\[
\mu_{p^k,\sigma}(r)\ge
\frac{1-p^{-\sigma}}{1-p^{-1}}p^{-k}.
\]
The Hensel argument of Proposition~\ref{prop:euler} thus gives a
positive weighted factor at every prime having a nonsingular integral
solution. Since
\[
\sum_p|\beta_{p,F,\sigma}(t)-1|
\le\sum_p\sum_{\ell\ge1}C_\sigma(p^\ell)<\infty,
\]
the product is positive when all the factors are positive.
Scale a nonzero real zero into the open unit ball and solve for a
nonzero coordinate there. Perturbing the free coordinates gives a
patch with all coordinates nonzero and positive weighted coarea
measure.
\end{proof}

\subsection{Diagonal ball densities at every level}

Let $F$ be as in \eqref{eq:diagonal-form}, with $D\ge3$. Put
$R(\mathbf z)=\|\mathbf z\|_2^2$ and
$\mathcal B=\{\mathbf z:R(\mathbf z)\le1\}$. For $0<\sigma\le1$ let
\[
 \dd\omega_\sigma(\mathbf z)
 =\sigma^n\Bigl(\prod_{j=1}^n|z_j|^{\sigma-1}\Bigr)\dd\mathbf z.
\]
For a bounded Borel set $E$ write $J_{\sigma,E}$ for the continuous
density of the image of $\one_E\dd\omega_\sigma$ under $F$, whenever
such a density exists. In particular, inclusion of sets implies
pointwise ordering of their continuous densities. We shall control
the error in approximating $\mathcal B$ by rectangles uniformly in
the level, including levels tangent to the sphere.

\begin{lemma}\label{lem:diagonal-density}
Suppose $0<\sigma\le1$ and $n\sigma>D$. The density
$J_{\sigma,\mathcal B}$ exists and is given for every $\tau\in\R$ by
\begin{equation}\label{eq:diagonal-tube}
 J_{F,\sigma}(\tau)=J_{\sigma,\mathcal B}(\tau)
 =\lim_{\delta\downarrow0}\frac{1}{2\delta}
 \int_{\substack{\mathbf z\in\mathcal B\\|F(\mathbf z)-\tau|\le\delta}}
 \dd\omega_\sigma(\mathbf z).
\end{equation}
At zero this agrees with \eqref{eq:polylog-ball-density}, and
$J_{F,1}(\tau)=J_F(\tau)$ in \eqref{eq:ball-density}.

Fix $D/n<\sigma_0\le1$ and put $\kappa=n\sigma_0/D$. Uniformly
for $\sigma_0\le\sigma\le1$ and $0<h\le1/2$,
\[
 \sup_{\tau\in\R}|J_{F,\sigma}(\tau+h)-J_{F,\sigma}(\tau)|
 \ll_{F,\sigma_0}
 \begin{cases}
 h^{\kappa-1}\log(2/h),&1<\kappa<2,\\
 h\log^2(2/h),&\kappa=2,\\
 h,&\kappa>2.
 \end{cases}
\]
In particular, $J_{F,\sigma}$ is Lipschitz when $n\sigma>2D$.
The map $\sigma\mapsto J_{F,\sigma}$ is continuous in the supremum
norm on $[\sigma_0,1]$. For the shell
$E_h=\{\mathbf z:|R(\mathbf z)-1|\le h\}$ we have
\begin{equation}\label{eq:diagonal-shell}
 \sup_{\sigma_0\le\sigma\le1}\|J_{\sigma,E_h}\|_\infty
 \ll_{F,\sigma_0}
 \begin{cases}
 h^{\kappa-1},&1<\kappa<2,\\
 h\log(2/h),&\kappa=2,\\
 h,&\kappa>2.
 \end{cases}
\end{equation}
\end{lemma}
\begin{proof}
On the cube $C=[-2,2]^n$ consider the joint Fourier transform
\[
 H_\sigma(\gamma,\beta)
 =\int_C\e\bigl(\gamma F(\mathbf z)+\beta R(\mathbf z)\bigr)
 \dd\omega_\sigma(\mathbf z).
\]
We claim that
\begin{equation}\label{eq:diagonal-joint}
 |H_\sigma(\gamma,\beta)|\ll_{F,\sigma_0}
 (1+|\gamma|+|\beta|)^{-\kappa}.
\end{equation}
Indeed, put $\Lambda=|\gamma|+|\beta|$ and suppose $\Lambda\ge1$.
In the $j$th factor the phase is $P_j(u)=a_j\gamma u^D+\beta u^2$.
If $|\beta|\ge D(D-1)2^{D-2}|a_j\gamma|$, then
$|P_j''(u)|\ge|\beta|\gg_D\Lambda$ on $[-2,2]$. Otherwise
$|P_j^{(D)}(u)|=D!|a_j\gamma|\gg_D\Lambda$.
The derivative test of van der Corput therefore gives
\[
 \left|\int_L\e(P_j(u))\dd u\right|\ll_D\Lambda^{-1/D}
\]
for every subinterval $L$ of $[-2,2]$. Set $r=\Lambda^{-1/D}$.
The mass of $[-r,r]$ for the weight $\sigma|u|^{\sigma-1}$ is
$2r^\sigma$. On either remaining interval integration by parts
against this monotone weight gives $O_D(r^{\sigma-1}\Lambda^{-1/D})$.
Each factor is thus $O_D(\Lambda^{-\sigma/D})$. Multiplying and
using the trivial bound for $\Lambda<1$ proves \eqref{eq:diagonal-joint}.

For an interval $I\subset[0,2]$ of length $\ell>0$, put
$E(I)=\{\mathbf z:R(\mathbf z)\in I\}\subset C$ and
$\widehat{\one_I}(\beta)=\int_I\e(-\beta v)\dd v$.
Then
\begin{equation}\label{eq:diagonal-radial}
 G_{\sigma,I}(\gamma)
 :=\int_{E(I)}\e(\gamma F(\mathbf z))\dd\omega_\sigma(\mathbf z)
 =\int_\R\widehat{\one_I}(\beta)H_\sigma(\gamma,\beta)\dd\beta.
\end{equation}
To see this, first convolve $\one_I$ with a nonnegative smooth
approximate identity and apply Fourier inversion. The endpoint
spheres have $\omega_\sigma$-measure zero. On the Fourier side
the additional multiplier is bounded by one and tends to one,
so \eqref{eq:diagonal-joint} justifies passage to the limit.

Using $|\widehat{\one_I}(\beta)|\ll\min\{\ell,|\beta|^{-1}\}$ and
integrating first in $\gamma$, we obtain
\[
 \int_\R |G_{\sigma,I}(\gamma)|\dd\gamma
 \ll_{F,\sigma_0}
 \int_0^\infty \min\{\ell,\beta^{-1}\}(1+\beta)^{1-\kappa}\dd\beta.
\]
This integral is finite since $\kappa>1$. Fourier inversion gives
a continuous density $J_{\sigma,E(I)}$ bounded by the left-hand
side. Taking $I=[1-h,1+h]$ and splitting the last integral at
$1$ and $(2h)^{-1}$ proves \eqref{eq:diagonal-shell}.
Taking $I=[0,1]$ gives \eqref{eq:diagonal-tube} by continuity.

For $I=[0,1]$, splitting \eqref{eq:diagonal-radial} at
$|\beta|=1+|\gamma|$ gives
\[
 |G_{\sigma,I}(\gamma)|\ll_{F,\sigma_0}
 (1+|\gamma|)^{-\kappa}\log(2+|\gamma|).
\]
The modulus of continuity follows by multiplying this majorant
by $O(\min\{1,h|\gamma|\})$ and integrating on either side of
$|\gamma|=1/h$. For fixed $\gamma$, $G_{\sigma,I}(\gamma)$ is
continuous in $\sigma$ by dominated convergence in the spatial
integral, since $\prod_j |z_j|^{\sigma_0-1}$ is integrable on the
ball. The last majorant therefore gives continuity in
$L^1(\R)$, hence continuity of $J_{F,\sigma}$ in the
supremum norm.

Finally, smooth cutoffs enclosing $\one_{\mathcal B}$ from below
and above can be chosen between zero and one and equal to it off
$E_h$. The difference of their pushforward densities is bounded
pointwise by $J_{\sigma,E_h}$, by positivity and continuity.
At zero Lemma~\ref{lem:polylog-ball-real} identifies their densities
with their integrals against $\nu_{F,\sigma}$. Since the unit sphere
is null for this measure, letting $h\downarrow0$ gives
\eqref{eq:polylog-ball-density}. The argument of that lemma applies
also at $\sigma=1$, when \eqref{eq:diagonal-tube} is precisely
\eqref{eq:ball-density}.
\end{proof}

\begin{lemma}[Passage from rectangles to the signed ball]\label{lem:rect-ball}
Let $F$ be diagonal with nonzero coefficients, $0<\sigma\le1$ and
$n\sigma>D$. Suppose $\Sf_{F,\sigma}(t)$ converges absolutely and
is uniformly bounded in $t$. Along a sequence with $B\to\infty$
and $y=y(B)\ge2$, put $H_B=\Psi(B,y)$. For
$\boldsymbol\epsilon\in\{-1,1\}^n$ and $0<c_j\le1$, write
\[
 Q=\{\mathbf z:0<\epsilon_j z_j\le c_j\ (1\le j\le n)\}.
\]
Suppose that for every such fixed $Q$ we have
\[
 \frac{B^D}{H_B^n}
 \#\{\mathbf x\in\mathcal S_\pm(y)^n:
 \mathbf x/B\in Q,\ F(\mathbf x)=t\}
 =\Sf_{F,\sigma}(t)J_{\sigma,Q}(t/B^D)+o_Q(1)
\]
uniformly for $t\in\Z$, with the same fixed $\sigma$ throughout.
Then
\begin{equation}\label{eq:diagonal-transfer}
 N_t(F,y,B)=\frac{H_B^n}{B^D}
 \bigl(\Sf_{F,\sigma}(t)J_{F,\sigma}(t/B^D)+o(1)\bigr)
\end{equation}
uniformly for $t\in\Z$ along the sequence.
\end{lemma}
\begin{proof}
The density $J_{\sigma,Q}$ is given by
\eqref{eq:polylog-rect-real} with coefficients $a_j\epsilon_j^D$.
Indeed, the one-dimensional estimates in the proof of
Lemma~\ref{lem:polylog-diagonal-local} give an integrable product
since $n\sigma>D$. By differences in the endpoints and finite
additivity, the rectangular formula extends to disjoint unions of
cells of any fixed grid in the open orthants of $[-1,1]^n$.

For a positive integer $m$, use the cells
$i_j/m<|z_j|\le(i_j+1)/m$ with $0\le i_j<m$ in each orthant. Let $U_m$ be the union of cells
contained in $\mathcal B$ and $V_m$ the union of cells meeting
$\mathcal B$. The missing coordinate hyperplanes have zero
$\omega_\sigma$-measure and contain no vectors being counted.
Since $R$ varies by at most $2n/m$ on each cell, we have
$V_m\setminus U_m\subseteq E_{2n/m}$. Consequently, for $m\ge4n$,
\[
 0\le J_{\sigma,U_m}\le J_{F,\sigma}\le J_{\sigma,V_m},
 \qquad J_{\sigma,V_m}-J_{\sigma,U_m}\le J_{\sigma,E_{2n/m}}.
\]
Squeezing the count between the two grid counts, the normalized
error in \eqref{eq:diagonal-transfer} is at most
\[
 \sup_{t\in\Z}|\Sf_{F,\sigma}(t)|\,
 \|J_{\sigma,E_{2n/m}}\|_\infty+o_m(1)
\]
uniformly in $t$. First let $B\to\infty$ with $m$ fixed and then
let $m\to\infty$ in \eqref{eq:diagonal-shell}.
\end{proof}

\begin{corollary}[Conditional diagonal range near the logarithmic boundary]
\label{cor:polylog-conditional-ball}
Let $D\ge3$ and let $F$ be diagonal with nonzero coefficients.
Suppose $n>D+1$ and $A>n/(n-D-1)$. Put $y=(\log B)^A$ and
$\sigma=1-1/A$. If Hypothesis~\ref{hyp:polylog-minor} holds for
every nonnegative smooth compactly supported weight, then
\eqref{eq:diagonal-transfer} holds uniformly for all $t\in\Z$.
\end{corollary}
\begin{proof}
The assumptions give $n\sigma>D+1$. By
Lemma~\ref{lem:polylog-diagonal-local} the local hypotheses of
Theorem~\ref{thm:polylog-transfer} hold. For $0<h\le1/2$ choose
smooth compactly supported functions
$0\le w_h^-\le\one_{\mathcal B}\le w_h^+\le1$
coinciding with $\one_{\mathcal B}$ outside $E_h$.
Their continuous densities satisfy
\[
 0\le J_{F,w_h^-,\sigma}\le J_{F,\sigma}\le J_{F,w_h^+,\sigma},
 \qquad
 J_{F,w_h^+,\sigma}-J_{F,w_h^-,\sigma}\le J_{\sigma,E_h}.
\]
Apply Theorem~\ref{thm:polylog-transfer} to both weights. Since
$\Sf_{F,\sigma}(t)$ is uniformly bounded, the normalized error for
the ball is $O_{F,\sigma}(\|J_{\sigma,E_h}\|_\infty)+o_h(1)$
uniformly in $t$. Letting $B\to\infty$ and then $h\downarrow0$,
we conclude by Lemma~\ref{lem:diagonal-density}.
\end{proof}

The accumulating families in Section~\ref{sec:log-boundary} show that
Hypothesis~\ref{hyp:polylog-minor} fails for some forms and weights
in part of this range.

For general forms, Lemma~\ref{lem:auto} below shows how local
convergence follows from absolute minor-arc estimates.

\subsection{Varying the friability threshold}

\begin{lemma}\label{lem:variable-local}
Fix $A>1$. Along a sequence $B\to\infty$, suppose that
\[
 (\log B)^A\le y\le B,\qquad
 \sigma_B=1-\frac{\log\log B}{\log y}\longrightarrow
 \sigma\in[1-1/A,1].
\]
Put $H_B=\Psi(B,y)$. For fixed $h>0$ write $X=hB$ and
$Z=\min\{X,y\}$. Then
\begin{equation}\label{eq:variable-local}
 \alpha(X,Z)=\sigma_B+o(1),\qquad
 \Psi(X,Z)=X^{\sigma+o(1)},\qquad
 \frac{\Psi(X,Z)}{H_B}\longrightarrow h^\sigma.
\end{equation}
For every fixed modulus $q$ and residue $r\bmod q$,
\[
 \frac{1}{H_B}
 \#\{1\le m\le X:P^+(m)\le y,\ m\equiv r\pmod q\}
 \longrightarrow h^\sigma\mu_{q,\sigma}(r).
\]
In particular, \eqref{eq:polylog-weak} holds with this $y$ and
limiting exponent $\sigma$.

If $F$ is diagonal with nonzero coefficients and $n\sigma>D+1$, then
\begin{equation}\label{eq:variable-factors}
 \sup_{t\in\Z}|\Sf_{F,\sigma_B}(t)-\Sf_{F,\sigma}(t)|
 +\sup_{\tau\in\R}|J_{F,\sigma_B}(\tau)-J_{F,\sigma}(\tau)|
 \longrightarrow0.
\end{equation}
\end{lemma}

\begin{proof}
Since $\log Z=\log y+O_h(1)$ and $Z/\log X\to\infty$,
\cite[Theorem~2(i)]{HT86} gives
\[
 \alpha(X,Z)=\frac{\log(1+Z/\log X)}{\log Z}+o(1)
 =\sigma_B+o(1).
\]
If $\sigma<1$, then $\log Z/\log\log X\to 1/(1-\sigma)$.
Bounding $Z$ between powers of $\log X$ with fixed exponents
arbitrarily close to this limit and applying \eqref{eq:polylog-size}
gives $\Psi(X,Z)=X^{\sigma+o(1)}$. For $\sigma=1$ use any fixed
exponent greater than one for the lower bound and $\Psi(X,Z)\le X$
for the upper bound.

To prove the ratio limit, pass to a subsequence on which
$u=\log B/\log y$ tends to $u_0\in[1,\infty]$.
If $u_0=\infty$, then $Z=y$ eventually. Apply
\cite[Theorem~3]{HT86} at $B$ with multiplier $h$ when $h\ge1$,
and at $X$ with multiplier $1/h$ when $h<1$, inverting in the latter
case. The error is $o(1)$ and both saddle points tend to $\sigma$.
If $u_0<\infty$, then $\sigma=1$ and
$\log X/\log Z\to u_0$. By monotonicity and the Dickman limit
at $u_0\pm\varepsilon$, we have
$\Psi(X,Z)/X\to\rho(u_0)$, using the trivial upper bound when
$u_0=1$. Likewise $H_B/B\to\rho(u_0)>0$. The ratio thus tends to
$h^\sigma$ on every such subsequence, which proves
\eqref{eq:variable-local}.

For each fixed $Q\ge2$, \cite[Theorem~1]{HarperAP} applies at
$(X,Z)$ since $Z\to\infty$ and $\log X/\log Q\to\infty$.
As $\Psi(X,Z)=\Psi(X,y)$, the inclusion--exclusion argument of
Lemma~\ref{lem:polylog-fixedq} now applies with
\eqref{eq:variable-local} at the finitely many required endpoints.
This proves the residue limit and hence \eqref{eq:polylog-weak}.

For the last assertion choose $(D+1)/n<s_-<\sigma$ and put
$K=[s_-,1]$. The proof of Lemma~\ref{lem:polylog-diagonal-local}
and the subsequent sharpness argument also apply at $s=1$.
Writing $C_s(q)$ as in the proof of Theorem~\ref{thm:polylog-transfer},
the bounds for individual prime powers preceding
\eqref{eq:polylog-prime-sum} give, at every good prime,
\[
 \sum_{k\ge1}\sup_{s\in K} C_s(p^k)
 \ll_{D,n,s_-}p^{D-ns_-}+p^{1-n/2}.
\]
At each bad prime the same proof gives
$\sup_{s\in K}C_s(p^k)\ll_{p,F}p^{k(1-ns_-/D)}$.
Multiplicativity therefore yields
\[
 \sum_{q\ge1}\sup_{s\in K}C_s(q)
 \le\prod_p\left(1+\sum_{k\ge1}\sup_{s\in K}C_s(p^k)\right)<\infty.
\]
Each complete sum is continuous in $s$ by \eqref{eq:polylog-mu}.
Truncating the series now gives uniform convergence in $t$.
The corresponding uniform convergence in $\tau$ follows from
Lemma~\ref{lem:diagonal-density}.
\end{proof}

\subsection{A qualitative passage to the ball for general forms}

We now give a criterion which requires no rank assumption. We keep
the notation $\mathcal B$, $R(\mathbf z)$ and $\omega_s$ from
Lemma~\ref{lem:diagonal-density}, but allow any nonzero homogeneous
integral form $F$ of degree $D\ge3$. Put
\[
 C_s(q)=\sum_{\substack{b\bmod q\\(b,q)=1}}|A_{F,s}(q,b)|.
\]

\begin{lemma}\label{lem:auto}
Let $K$ be a nonempty compact subset of $(0,1]$. Suppose that
\begin{equation}\label{eq:auto-local}
 \sum_{q\ge1}\sup_{s\in K} C_s(q)<\infty,\qquad
 \int_\R\sup_{s\in K}|I_{F,w,s}(\gamma)|\dd\gamma<\infty
 \quad(w\in C_c^\infty(\R^n),\ w\ge0).
\end{equation}
Then the image of $\one_{\mathcal B}\dd\omega_s$ under $F$ has a
continuous density $J_{F,s}(\tau)$ given by the tube limit
\eqref{eq:diagonal-tube}. This density is jointly continuous on
$K\times\R$. The functions $\Sf_{F,s}$, $J_{F,s}$ and, for every
fixed smooth compactly supported $w$, $J_{F,w,s}$ depend continuously
on $s\in K$ in the supremum norm in their respective level variables.
There are smooth compactly supported functions
$0\le w_j^-\le\one_{\mathcal B}\le w_j^+\le1$ such that
\begin{equation}\label{eq:auto-squeeze}
 \lim_{j\to\infty}\sup_{\substack{s\in K\\\tau\in\R}}
 |J_{F,w_j^\pm,s}(\tau)-J_{F,s}(\tau)|=0.
\end{equation}

For fixed $0<\eta<1$, Hypothesis~\ref{hyp:minor} for every
nonnegative smooth compactly supported weight implies
\eqref{eq:auto-local} with $K=\{1\}$ and gives
\eqref{eq:conditional-asymptotic} and \eqref{eq:conditional-ball}
without a rank condition. For fixed $A>1$, the corresponding
assumption in Hypothesis~\ref{hyp:polylog-minor} implies
\eqref{eq:auto-local} with $K=\{1-1/A\}$ and gives
\eqref{eq:polylog-transfer} and \eqref{eq:diagonal-transfer} for
$y=(\log B)^A$ and $\sigma=1-1/A$. All these asymptotic formulae
are uniform for $t\in\Z$.
\end{lemma}

\begin{proof}
Truncation of the absolutely convergent series and continuity of
each $A_{F,s}(q,b)$ give the asserted continuity of $\Sf_{F,s}$.
We first record a geometric consequence of the arithmetic assumption
in \eqref{eq:auto-local}. For each fixed $s\in K$, orthogonality and
compatibility of the residue probabilities give
\[
 5^a\sum_{\substack{\mathbf r\bmod 5^a\\F(\mathbf r)\equiv0\ (5^a)}}
 \prod_{i=1}^n\mu_{5^a,s}(r_i)
 \le 1+\sum_{j\ge1}C_s(5^j)<\infty
 \qquad(a\ge1),
\]
as in the proof of \eqref{eq:polylog-euler}. Each residue mass is
at least $5^{-a}(1-5^{-s})/(1-5^{-1})$. Hence
\begin{equation}\label{eq:auto-five}
 5^{-a(n-1)}
 \#\{\mathbf r\bmod 5^a:F(\mathbf r)\equiv0\pmod{5^a}\}
 \ll_{F,s}1 .
\end{equation}
This excludes $n=1$, since at $a=Dj$ every multiple of $5^j$
solves the congruence. It also excludes forms constant on the unit
sphere. Indeed, by homogeneity such a form must be $cR^m$ for
some $c\in\Z\setminus\{0\}$ and $D=2m\ge4$. The zero
$(1,2,0,\ldots,0)$ of $R$ modulo $5$ has a unit partial derivative.
It lifts to at least $5^{(j-1)(n-1)}$ zeros modulo $5^j$.
All their lifts modulo $5^{mj}$ solve the congruence for $F$,
making the left side of \eqref{eq:auto-five} at least
$5^{(m-1)j-(n-1)}$, a contradiction.

For each smooth weight $w$, the second condition of
\eqref{eq:auto-local} gives a jointly continuous pushforward density
$J_{F,w,s}(\tau)$ by Fourier inversion and dominated convergence.
Indeed, on the support of $w$ the density of $\omega_s$ is bounded
almost everywhere by a constant times
$\prod_i|z_i|^{\min K-1}$. Signed smooth weights can be written as differences of nonnegative
ones. In particular, as $s'\to s$ in $K$, dominated convergence
in \eqref{eq:auto-local} yields
\[
 \|J_{F,w,s'}-J_{F,w,s}\|_\infty
 \le \|I_{F,w,s'}-I_{F,w,s}\|_{L^1(\R)}\longrightarrow0 .
\]
For fixed $s,\tau$, positivity and
the argument of Proposition~\ref{prop:real-measure} give a locally
finite measure $\nu_{s,\tau}$ supported on $F^{-1}(\tau)$ with
\[
 J_{F,w,s}(\tau)=\int w\dd\nu_{s,\tau},\qquad
 \nu_{s,\tau}(rE)=r^{ns-D}\nu_{s,\tau/r^D}(E)
 \quad(r>0)
\]
for Borel sets $E$, the latter identity following by dilation.

We claim that the unit sphere is $\nu_{s,\tau}$-null for every
$s,\tau$. At $\tau=0$, positive mass on that sphere would, by
dilation, give a common positive lower bound for the masses of
all spheres of radii in $[1,2]$, contradicting local finiteness.
For $\tau\ne0$, Euler's identity yields at each point of $F=\tau$
an index $i$ with $z_i\partial_i F\ne0$. In a sufficiently small
chart solving for $z_i$, the density in the free coordinates is
\[
 \frac{s^n |z_i|^{s-1}}{|\partial_i F(\mathbf z)|}
 \prod_{l\ne i}|z_l|^{s-1}.
\]
Indeed, the change of variables replacing $z_i$ by $F(\mathbf z)$
gives this expression for almost every nearby level. For a smooth
test function supported in the chart the integral is continuous in
the level by domination by a constant times the integrable product
over $l\ne i$. This identifies the measure at the specified level.
In particular it is absolutely continuous with respect to
$\mathcal H^{n-1}$ on the level set. Since $n\ge2$ and the
restriction of $F$ to the unit sphere is nonconstant, its level
sets there have $\mathcal H^{n-1}$-measure zero. Indeed, in
stereographic coordinates, clearing denominators in $F-\tau$
gives a nonzero polynomial in $n-1$ variables. This proves the claim.

Take a smooth nonincreasing function $\phi$ on $\R$ equal to one
on $(-\infty,0]$ and zero on $[1,\infty)$. For $j\ge2$ put
\[
 w_j^+(\mathbf z)=\phi(j(R(\mathbf z)-1)),\qquad
 w_j^-(\mathbf z)=\phi(1+j(R(\mathbf z)-1)).
\]
Then $J_{F,w_j^+,s}(\tau)-J_{F,w_j^-,s}(\tau)$ decreases pointwise
to zero by the claim. These continuous functions vanish outside
$K\times[-M,M]$ for $M=\max_{R(\mathbf z)\le2}|F(\mathbf z)|$.
Dini's theorem gives uniform convergence. Thus
$\nu_{s,\tau}(\mathcal B)$ is the common uniform limit of the two
densities. It is jointly continuous and depends continuously on
$s$ in the supremum norm. Squeezing the pushforward of
$\one_{\mathcal B}\dd\omega_s$ between the two smooth pushforwards
identifies its density with this limit, proving
\eqref{eq:diagonal-tube} and \eqref{eq:auto-squeeze}.

For the conditional assertions take $y=B^\eta$, $s=1$, or
$y=(\log B)^A$, $s=1-1/A$, respectively. Write $H_B=\Psi(B,y)$
and let $S$ denote the corresponding sum in \eqref{eq:friable-sum}
or in Hypothesis~\ref{hyp:polylog-minor}. For a nonzero smooth
weight $w\ge0$ the fixed-arc limits \eqref{eq:fixed-major} and
\eqref{eq:polylog-fixed-major} give in either case
\[
 \lim_{B\to\infty}\frac{B^D}{H_B^n}
 \int_{\Mfr_T(B)}|S(\alpha;B)|\dd\alpha
 =\sum_{q\le T}C_s(q)\int_{|\gamma|\le T/q}
 |I_{F,w,s}(\gamma)|\dd\gamma.
\]
Here $H_B/B\to\rho(1/\eta)>0$ in the first case. The minor-arc
hypothesis for one sufficiently large fixed cutoff gives a finite
normalized upper limit for the integral over the full circle.
It bounds the right side for every $T$. Since $C_s(1)=1$ and
$I_{F,w,s}(0)>0$, monotone convergence gives summability of
$C_s(q)$ and integrability of $I_{F,w,s}$. As $w$ was arbitrary,
\eqref{eq:auto-local} follows for $K=\{s\}$. This argument already suffices
for the weighted formula for the given $w$, by the fixed-arc
proofs of Theorems~\ref{thm:conditional} and
\ref{thm:polylog-transfer}. Applying those formulae to $w_j^\pm$
and then letting $j\to\infty$ in \eqref{eq:auto-squeeze} gives the
two ball formulae, since the singular series is uniformly bounded.
\end{proof}

\section{The diagonal asymptotic for varying friability}\label{sec:polylog-proof}

Let $D\ge3$, put $s_0=\sstar(D)$ and let $K(D)$ and $c(D)$ be
as in \eqref{eq:smooth-pointwise-input}. Choose a constant
$0<c_L=c_L(D)\le 1/4$ admissible in \cite[Proposition~6.1]{DS}.
For $n>s_0$ we may take
\begin{equation}\label{eq:polylog-A0}
 A_0(D,n)=\max\left\{1,\ K(D),\
 \frac{1}{c_L\min\{1,s_0/2-D\}},\
 \frac{2s_0}{c_L(n-s_0)},\ \frac{n}{n-D-1}\right\}.
\end{equation}
The minimum in the third entry accounts for the cubic case.
Our choices of $s_0$ give $3n\ge8D$ when $n>s_0$. Thus
$A>A_0(D,n)$ implies $n(1-1/A)>2D$.

\subsection{Normalized moments and products on the minor arcs}

We first work along a sequence as in Lemma~\ref{lem:variable-local},
with $A>\max\{1,K(D)\}$,
\[
 (\log B)^A\le y\le B,\qquad H_B=\Psi(B,y),\qquad
 \sigma_B=1-\frac{\log\log B}{\log y}\longrightarrow\sigma.
\]
For $h>0$ and $a\in\Z\setminus\{0\}$ write
\[
 U_h(\theta)=\sum_{\substack{1\le m\le hB\\ P^+(m)\le y}}
 \e(\theta m^D),\qquad T_{a,h}(\alpha)=U_h(a\alpha).
\]
We set $U_0=T_{a,0}=0$.

\begin{lemma}\label{lem:product-moment}
Let $r$ be $s_0$ or $m_D$ and assume
\[
 1-\sigma<c_L\min\{1,r/2-D\}.
\]
Fix $p$ and $\varepsilon$ such that
\begin{equation}\label{eq:moment-gap}
 p>r+\frac{2r(1-\sigma)}{c_L},\qquad
 0<\varepsilon<\frac{c_L}{2}(p-r)-r(1-\sigma).
\end{equation}
When using the moment of order $s_0$, suppose in addition that
$y\le B^{\eta_0}$ for some
$0<\eta_0<\min\{1,\eta_m(D,\varepsilon)/2\}$.
For the moment of order $m_D$ we allow $y\le B$.

For every fixed $L\ge1$ we have
\begin{equation}\label{eq:normalized-polylog-moment}
 \sup_{0\le h\le L}\int_0^1 |U_h(\theta)|^p\dd\theta
 \ll H_B^p B^{-D}.
\end{equation}
Let $\ell\ge p$ be an integer, and for $1\le j\le\ell$ fix
$a_j\in\Z\setminus\{0\}$ and $h_j>0$. Write $T_j=T_{a_j,h_j}$.
For every sufficiently large fixed $T$ we have
\begin{equation}\label{eq:polylog-diagonal-minor}
 \limsup_{B\to\infty}\frac{B^D}{H_B^\ell}
 \int_{\mfr_T(B)}\prod_{j=1}^{\ell}|T_j(\alpha)|\dd\alpha
 \ll T^{-c(D)(\ell-p)/2}.
\end{equation}
The implied constant may depend on the coefficients and endpoints,
but is independent of $T$.
\end{lemma}

\begin{proof}
Put $X=LB$, $H=\Psi(X,y)$ and $H_h=\Psi(hB,y)$. By
Lemma~\ref{lem:variable-local},
\[
 H/H_B\to L^\sigma,\qquad H=X^{\sigma+o(1)},\qquad
 \alpha(X,y)\to\sigma.
\]
We use the decomposition of Drappeau and Shao
\cite[Section~6.2]{DS}. To obtain uniformity in $h$ we apply
\cite[Proposition~6.1]{DS} at the common endpoint $X$ with
coefficients $\one_{m\le hB}$. We may assume $H_h>0$.
The normalized sum is $U_h/\sqrt{H_h}$. With $s=p/2$ the
saddle-point condition holds for large $B$, since $p>r$ and
$1-\sigma<c_L\min\{1,r/2-D\}$. The large values in that
proposition satisfy $|U_h|\ge X^{-c_L/2}\sqrt{H_hH}$.
Since $H_h\le H$, it follows that
\begin{equation}\label{eq:DS-large-values}
 \int_{\substack{0\le\theta\le1\\|U_h(\theta)|\ge X^{-c_L/2}H}}
 |U_h(\theta)|^p\dd\theta
 \ll_{D,p} (H_hH)^{p/2}X^{-D}\le H^p X^{-D}.
\end{equation}

If $hB\ge B^{1/2}$, we apply \eqref{eq:smooth-moment-input}
at $hB$ with $Z=\min\{hB,y\}$. For the exponent $s_0$ we have
$Z\le B^{\eta_0}\le(hB)^{\eta_m(D,\varepsilon)}$.
For $m_D$ the estimate holds throughout $1\le Z\le hB$.
When $hB<B^{1/2}$ the trivial bound $|U_h|\le B^{1/2}$ suffices
since $r>2D$. Thus in both cases
\[
 \int_0^1|U_h(\theta)|^r\dd\theta
 \ll_{D,\varepsilon}X^{r-D+\varepsilon}.
\]
Consequently
\begin{align*}
 \int_{\substack{0\le\theta\le1\\|U_h(\theta)|<X^{-c_L/2}H}}
 |U_h(\theta)|^p\dd\theta
 &\ll (X^{-c_L/2}H)^{p-r}X^{r-D+\varepsilon}\\
 &=H^pX^{-D}X^{-c_L(p-r)/2+\varepsilon}(X/H)^r\\
 &=H^pX^{-D}X^{-c_L(p-r)/2+\varepsilon+r(1-\sigma)+o(1)}.
\end{align*}
By \eqref{eq:moment-gap} the last exponent has a negative limit.
This proves \eqref{eq:normalized-polylog-moment}.

For each fixed $j$, Lemma~\ref{lem:diagonal-minor} and
Lemma~\ref{lem:variable-local} give
\begin{equation}\label{eq:polylog-pointwise}
 \sup_{\alpha\in\mfr_T(B)} |T_j(\alpha)|
 \ll H_B T^{-c(D)/2}
\end{equation}
for $T$ sufficiently large and then $B$ sufficiently large.
Indeed, $A>K(D)$ ensures that
$\min\{h_jB,y\}\ge(\log(h_jB))^{K(D)}$ eventually.
Also $\int_0^1|T_j|^p=\int_0^1|U_{h_j}|^p$ by periodicity.
Following \cite[Section~8.2]{DS}, we retain a fractional power
for the supremum estimate. We distribute it equally among the
$\ell$ factors, allowing unequal coefficients and endpoints.
H\"older's inequality gives
\[
 \int_{\mfr_T(B)}\prod_{j=1}^{\ell}|T_j|\dd\alpha
 \le \prod_{j=1}^{\ell}
 \left(\sup_{\mfr_T(B)}|T_j|\right)^{1-p/\ell}
 \left(\int_0^1 |T_j|^p\dd\alpha\right)^{1/\ell},
\]
omitting the supremum factors if $\ell=p$. Combining
\eqref{eq:normalized-polylog-moment} and
\eqref{eq:polylog-pointwise} proves \eqref{eq:polylog-diagonal-minor}.
\end{proof}

\begin{corollary}\label{cor:weighted-minor-products}
Under the assumptions of Lemma~\ref{lem:product-moment}, take
$F$ as in \eqref{eq:diagonal-form} and use the notation
$\mathcal E_w$ of Section~\ref{sec:conditional}.
Let $w$ be a fixed smooth compactly supported weight or the
indicator of a fixed bounded half-open rectangle in a single
orthant, with intervals taken in the absolute values of the
coordinates. If $b\in\{1,2\}$ and $bn>p$, then
\begin{equation}\label{eq:polylog-second-moment}
 \lim_{T\to\infty}\limsup_{B\to\infty}
 \frac{B^D}{H_B^{bn}}\int_{\mfr_T(B)}
 |\mathcal E_w(\alpha;B,y)|^b\dd\alpha=0.
\end{equation}
\end{corollary}
\begin{proof}
For an anchored rectangle in an orthant the product in
\eqref{eq:polylog-diagonal-minor} consists of $b$ copies of
each of the $n$ factors, with the corresponding signs in the
coefficients. Taking differences in the endpoints and using the triangle
inequality in $L^b$ gives the assertion for intervals of the form
$u_j<|z_j|\le v_j$. Changing an endpoint convention alters the
corresponding one-dimensional sum by at most two unit phases.
These have $L^p$ norm $O(1)=o(H_B B^{-D/p})$ and supremum
$O(1)=o(H_B)$, since $p>2D$ and $\sigma>3/4$. Hence the same
H\"older estimate applies to either choice of endpoints.

For a smooth $w$ choose $L\ge1$ with
$\supp w\subset(-L,L)^n$. On each orthant, with sign vector
$\boldsymbol\epsilon$, set
$w_{\boldsymbol\epsilon}(\mathbf u)=w(\epsilon_1u_1,\ldots,\epsilon_nu_n)$.
For $0<u_j\le L$ we have
\[
 w_{\boldsymbol\epsilon}(\mathbf u)=(-1)^n
 \int_{\prod_j[u_j,L]}
 (\partial_1\cdots\partial_n w_{\boldsymbol\epsilon})(\mathbf h)
 \dd\mathbf h.
\]
Thus Minkowski's inequality bounds the normalized $L^b$ norm
on the minor arcs by an integral of the corresponding normalized
norms for anchored rectangles against the absolute mixed derivative,
summed over orthants. These norms are bounded uniformly in
$\mathbf h\in[0,L]^n$ by \eqref{eq:normalized-polylog-moment}
and H\"older's inequality on the full circle, using
$|T_{a,h}|\le\Psi(LB,y)\ll H_B$ for the excess powers.
We may therefore pass the upper limit in $B$ inside as an upper
bound by Fatou's lemma applied to the difference from a constant
majorant. Dominated convergence as $T\to\infty$ proves
\eqref{eq:polylog-second-moment}.
\end{proof}

\subsection{Rectangles and the signed ball}

\begin{proof}[Proof of Theorem~\ref{thm:polylog}]
Fix $A>A_0(D,n)$. Choose $p$ to be the midpoint of the interval
\begin{equation}\label{eq:optimized-moment-choice}
 s_0+\frac{2s_0}{c_L A}<p<n,
\end{equation}
which is nonempty by \eqref{eq:polylog-A0}. Fix
\[
 0<\varepsilon<\frac{c_L}{2}(p-s_0)-\frac{s_0}{A},
 \qquad
 0<\eta_0<\min\{1,\eta_m(D,\varepsilon)/2\}.
\]
These choices depend only on $D,n,A$.

Consider any sequence of admissible pairs $(B,y)$ with $B\to\infty$.
Passing to a subsequence, we may assume that
$\sigma_B\to\sigma\in[1-1/A,1]$ and that either $y\le B^{\eta_0}$
throughout or $y>B^{\eta_0}$ throughout. In the first case the
choices above give the hypotheses of Lemma~\ref{lem:product-moment}
with $r=s_0$. The second case occurs only in the extended range
$n>m_D$. Here $\sigma=1$, so we use the lemma with $r=m_D$,
$p=(m_D+n)/2$ and any fixed $0<\varepsilon<c_L(p-m_D)/2$.
In both cases $p<n$.

For a sign vector $\boldsymbol\epsilon$ and $0<h_j\le1$ write
$Q=\{\mathbf z:0<\epsilon_jz_j\le h_j\ (1\le j\le n)\}$.
Then
\[
 \mathcal E_{\one_Q}(\alpha;B,y)
 =\prod_{j=1}^n T_{a_j\epsilon_j^D,h_j}(\alpha).
\]
For fixed coprime $q,b$ with $q\ge1$, the residue limits in
Lemma~\ref{lem:variable-local} and
$\mu_{q,\sigma}(-r)=\mu_{q,\sigma}(r)$ imply
\begin{equation}\label{eq:polylog-rect-major}
 H_B^{-n}\mathcal E_{\one_Q}(b/q+\gamma/B^D;B,y)
 \longrightarrow A_{F,\sigma}(q,b)
 \int_Q\e(\gamma F(\mathbf z))\dd\omega_\sigma(\mathbf z).
\end{equation}
The endpoints are null for the limiting measures, and convergence
is uniform on compact $\gamma$-intervals since the derivatives in
$\gamma$ on the left are uniformly bounded. Denote the integral on
the right by $I_{\sigma,Q}(\gamma)$. By the one-dimensional
bounds in Lemma~\ref{lem:polylog-diagonal-local} it is
$O_{F,Q,\sigma}((1+|\gamma|)^{-n\sigma/D})$. Its Fourier inverse
is $J_{\sigma,Q}$.

By orthogonality and \eqref{eq:polylog-rect-major}, the contribution
of $\Mfr_T(B)$ to the count in $Q$, multiplied by $B^D/H_B^n$, is
\[
 \sum_{q\le T}\sum_{\substack{b\bmod q\\(b,q)=1}}
 A_{F,\sigma}(q,b)\e(-bt/q)
 \int_{|\gamma|\le T/q} I_{\sigma,Q}(\gamma)
 \e(-\gamma t/B^D)\dd\gamma+o_T(1).
\]
Since $n\sigma>D+1$, the double series is absolutely convergent
by Lemma~\ref{lem:polylog-diagonal-local}. The truncation errors
therefore tend to zero as $T\to\infty$, uniformly in $B$ and $t$,
by the argument of Theorem~\ref{thm:polylog-transfer}. On the
complement we use \eqref{eq:polylog-second-moment} with $b=1$.
Letting $B\to\infty$ first and then $T\to\infty$ gives
\begin{equation}\label{eq:polylog-rectangle}
 \begin{aligned}
 &\frac{B^D}{H_B^n}\#\{\mathbf x\in\mathcal S_\pm(y)^n:
     \mathbf x/B\in Q,\ F(\mathbf x)=t\}\\
 &\qquad=\Sf_{F,\sigma}(t)J_{\sigma,Q}(t/B^D)+o_Q(1)
 \end{aligned}
\end{equation}
uniformly for $t\in\Z$, since the target phases have modulus one.

Apply Lemma~\ref{lem:rect-ball} and then
\eqref{eq:variable-factors} to replace $\sigma$ by $\sigma_B$
in both local factors. We obtain \eqref{eq:polylog-main} uniformly
in $t$ along the chosen subsequence. If the assertion failed to
hold uniformly in $y$ and $t$, a sequence on which the absolute
normalized error stayed bounded away from zero would have a
subsequence of the type just considered. This proves the claimed
uniformity. The positivity assertion at level zero follows from
Proposition~\ref{prop:polylog-positivity}.
\end{proof}

\begin{proof}[Proof of Theorem~\ref{thm:diagonal}]
Fix one $A>A_0(D,n)$ depending only on $D,n$, and use the
corresponding $\eta_0$ from the preceding proof. Take
$\eta_*=\eta_0$ if $n\le m_D$, and $\eta_*=1$ if $n>m_D$.
Fix $0<\eta_1\le\eta_*$ and put $y=B^\eta$ with
$\eta_1\le\eta\le\eta_*$. Uniformly on this interval we have
\[
 \sigma_B=1-\frac{\log\log B}{\eta\log B}\to1,\qquad
 H_B/B=\rho(1/\eta)+o(1).
\]
The second assertion follows from the fixed-parameter Dickman limit
by monotonicity in $\eta$ and continuity of $\rho$, using a finite
partition of $[\eta_1,\eta_*]$. By
Lemma~\ref{lem:variable-local} we may replace $\sigma_B$ by $1$
in \eqref{eq:polylog-main} with error $o(1)$ inside the parentheses,
uniformly in $\eta$ and $t$. The identities
$\Sf_{F,1}=\Sf_F$ and $J_{F,1}=J_F$ give \eqref{eq:diagonal-main}.
Since $n>2D$, Lemma~\ref{lem:diagonal-density} yields
$J_F(t/B^D)=J_F(0)+O_F(|t|/B^D)$, proving the last assertion.
\end{proof}

\subsection{A mean-square formula for almost all levels}

For an individual target the preceding argument uses an $L^1$
estimate for a product of $n$ sums. When averaging over the target
we can instead use a product of $2n$ sums.

\begin{theorem}\label{thm:almost}
Let $F$ be as in \eqref{eq:diagonal-form} and assume
\[
 2n>\sstar(D),\qquad n>D+1,\qquad
 A>\max\left\{A_0(D,2n),\frac{n}{n-D-1}\right\}.
\]
There is an $\eta_0=\eta_0(D,2n,A)>0$ such that, uniformly for
$(\log B)^A\le y\le B^{\eta_0}$,
\begin{equation}\label{eq:mean-square}
 \frac1{B^D}\sum_{t\in\Z}
 \left|\frac{B^D N_t(F,y,B)}{H_B^n}
 -\Sf_{F,\sigma_B}(t)J_{F,\sigma_B}(t/B^D)\right|^2
 =o_{F,A}(1).
\end{equation}
If $2n>m_D$, we may take $\eta_0=1$.
Thus \eqref{eq:polylog-main} holds outside a set of $o(B^D)$
integers $t$, which may depend on $B$ and $y$.
\end{theorem}

For quintics, $n=10$ suffices in the first range and $n=13$
suffices up to $y=B$. The exceptional set may contain any
prescribed target, including zero.

\begin{proof}
Put $M=\sum_{j=1}^n|a_j|$ and $\mathcal I_B=\Z\cap[-MB^D,MB^D]$.
Both terms inside the absolute value vanish off $\mathcal I_B$,
by the support and continuity of the real density. Write
\[
 \|R\|_{2,B}=\left(B^{-D}\sum_{t\in\mathcal I_B}|R(t)|^2\right)^{1/2}.
\]
In particular, $\|R\|_{2,B}\ll_F\sup_{t\in\mathcal I_B}|R(t)|$.

Use the parameter choices and the subsequence argument in the
proof of Theorem~\ref{thm:polylog} with $2n$ in place of $n$.
Along the resulting subsequence we have $\sigma_B\to\sigma$ and
may apply Lemma~\ref{lem:product-moment} with $p<2n$.
The extra condition $A>n/(n-D-1)$ gives $n\sigma>D+1$, so that
the series for the original $n$ variables converges absolutely.

For a region $E$ in the cube $[-1,1]^n$ with continuous density
$J_{\sigma,E}$, write
\[
 R_E(t)=\frac{B^D}{H_B^n}
 \#\{\mathbf x\in\mathcal S_\pm(y)^n:\mathbf x/B\in E,\ F(\mathbf x)=t\}
 -\Sf_{F,\sigma}(t)J_{\sigma,E}(t/B^D).
\]
First let $E=Q$ be an anchored rectangle in a single orthant.
For the contribution of the minor arcs put
\[
 R_{Q,T}(t)=\frac{B^D}{H_B^n}\int_{\mfr_T(B)}
 \mathcal E_{\one_Q}(\alpha;B,y)\e(-t\alpha)\dd\alpha.
\]
The major-arc calculation following \eqref{eq:polylog-rect-major}
uses only the local limits and absolute convergence. Hence
\[
 \lim_{T\to\infty}\limsup_{B\to\infty}
 \sup_{t\in\mathcal I_B}|R_Q(t)-R_{Q,T}(t)|=0.
\]
On the other hand, Bessel's inequality yields
\[
 \|R_{Q,T}\|_{2,B}^2\le
 \frac{B^D}{H_B^{2n}}\int_{\mfr_T(B)}
 |\mathcal E_{\one_Q}(\alpha;B,y)|^2\dd\alpha.
\]
By \eqref{eq:polylog-second-moment} with $b=2$ the right side
tends to zero in the same successive limits. The triangle
inequality gives $\|R_Q\|_{2,B}=o(1)$. Taking differences of
endpoints and finite sums gives the same estimate on each fixed
union of grid cells.

Use the inner and outer unions $U_m,V_m$ from the proof of
Lemma~\ref{lem:rect-ball}. For $m\ge4n$ the pointwise squeeze gives
\[
 |R_{\mathcal B}(t)|
 \le |R_{U_m}(t)|+|R_{V_m}(t)|
 +|\Sf_{F,\sigma}(t)|\,\|J_{\sigma,E_{2n/m}}\|_\infty.
\]
Take $\|\cdot\|_{2,B}$ and let $B\to\infty$ for fixed $m$.
Then let $m\to\infty$ in \eqref{eq:diagonal-shell}. This proves
$\|R_{\mathcal B}\|_{2,B}=o(1)$. By \eqref{eq:variable-factors}
we can replace $\sigma$ by $\sigma_B$ in both factors. The same
subsequence argument as before gives uniformity in $y$.

Finally, let $d_B$ be the supremum over the stated range of $y$
of the left side of \eqref{eq:mean-square}. At most
$B^D d_B^{1/2}$ integers have absolute normalized error exceeding
$d_B^{1/4}+1/\log B$. This proves the last assertion.
\end{proof}

\subsection{Grouping the singular series at nonzero levels}

For $t\ne0$ we can exploit cancellation in the numerator sum at
each modulus. Put
\[
 b_{F,s}(q;t)=\sum_{\substack{a\bmod q\\(a,q)=1}}
 A_{F,s}(q,a)\e(-at/q),\qquad
 \widetilde{\Sf}_{F,s}(t)=\sum_{q\ge1} b_{F,s}(q;t).
\]
This series agrees with \eqref{eq:polylog-series} whenever the
double series converges absolutely.

\begin{theorem}\label{thm:grouped}
Let $F$ be as in \eqref{eq:diagonal-form} with $n>D\ge3$.
For each $D/n<s\le1$ and $t\in\Z\setminus\{0\}$, the series
defining $\widetilde{\Sf}_{F,s}(t)$ converges absolutely after
grouping by $q$ and equals the product in \eqref{eq:polylog-euler}
with $\sigma=s$.

Suppose $2n>\sstar(D)$ and $A>A_0(D,2n)$. There exists
$\eta_0=\eta_0(D,2n,A)>0$ such that, uniformly for
$(\log B)^A\le y\le B^{\eta_0}$,
\begin{equation}\label{eq:grouped-mean}
 \frac1{B^D}\sum_{t\in\Z\setminus\{0\}}
 \left|\frac{B^D N_t(F,y,B)}{H_B^n}
 -\widetilde{\Sf}_{F,\sigma_B}(t)J_{F,\sigma_B}(t/B^D)\right|^2
 =o_{F,A}(1).
\end{equation}
If $2n>m_D$, we may take $\eta_0=1$.
\end{theorem}

In particular, four variables suffice for cubics in the first range.
In this case $4s\le4=D+1$ even at $s=1$. At zero the terms
$b_{F,s}(p^3;0)=(1-p^{-1})p^{3-4s}$ at good primes prevent
absolute convergence even after grouping.

\begin{proof}
Fix $D/n<s_-<1$, put $K=[s_-,1]$ and choose
\[
 0<\lambda<\min\{1/2,ns_-/D-1\}.
\]
Throughout the proof of the local estimates, implied constants
may depend on $F,s_-$ and $\lambda$. Let $p\nmid D\prod_j a_j$ and write
$\tau_p(\chi)=\sum_{v\in\mathbf F_p^\times}\chi(v)\e(v/p)$
for the Gauss sum of a character modulo $p$.
For $p\nmid a$ the character expansion in the proof of
Lemma~\ref{lem:polylog-diagonal-local} gives
\[
 U_s(p,aa_j)=p^{-s}+\frac{1-p^{-s}}{p-1}
 \left(-1+\sum_{\substack{\chi^D=\chi_0\\\chi\ne\chi_0}}
 \overline{\chi}(aa_j)\tau_p(\chi)\right).
\]
Since $|\tau_p(\chi)|=\sqrt p$ for nonprincipal $\chi$, the product
$A_{F,s}(p,a)$ is a sum of at most $D^n$ character terms in $a$,
each with coefficient $O(p^{-n\min\{s,1/2\}})$. If $p\nmid t$,
summing each character against $\e(-at/p)$ costs at most $\sqrt p$,
including the principal character, whose sum is $-1$. Thus
\[
 |b_{F,s}(p;t)|\ll p^{1/2-n\min\{s,1/2\}}\le p^{-3/2}
 \qquad(s\in K),
\]
since $n\ge4$ and $ns_->D$. For $k\ge2$ the recurrence of
Lemma~\ref{lem:polylog-diagonal-local} shows that
$A_{F,s}(p^k,a)$ depends only on $a\bmod p$. Summing over the lifts
of each unit modulo $p$ gives $b_{F,s}(p^k;t)=0$ unless $p^{k-1}\mid t$.

For $p\mid t$ use $|b_{F,s}(p^k;t)|\le C_s(p^k)$.
Inserting $p^{k\lambda}$ in the calculation of
\eqref{eq:polylog-prime-sum} gives
\begin{align*}
 \sum_{k\ge1}p^{k\lambda}\sup_{s\in K}C_s(p^k)
 &\ll \sum_{\ell\ge0}p^{\ell(D(1+\lambda)-ns_-)}
 \bigl(p^{D(1+\lambda)-ns_-}+p^{1+\lambda-n/2}\bigr)\\
 &\ll p^{-\delta},
 \quad \delta=\min\{ns_--D(1+\lambda),n/2-1-\lambda\}>0.
\end{align*}
At each bad prime the corresponding sum is finite by the bound
$C_s(p^k)\ll_{p,F}p^{k(1-ns_-/D)}$. The Chinese remainder theorem
makes $b_{F,s}(q;t)$ multiplicative in $q$. Since
$\sum_p p^{-3/2+\lambda}<\infty$, we obtain, for some constant $C>0$,
\begin{equation}\label{eq:grouped-weight}
 \sum_{q\ge1}q^\lambda\sup_{s\in K}|b_{F,s}(q;t)|
 \ll g(t),\qquad g(t)=\prod_{p\mid t}(1+Cp^{-\delta})
 \quad(t\ne0).
\end{equation}
This proves the convergence assertion. Finite Fourier inversion as in
Proposition~\ref{prop:polylog-positivity} identifies
$\sum_{k\ge0}b_{F,s}(p^k;t)$ with $\beta_{p,F,s}(t)$, giving the
claimed Euler product. Expanding $g(t)^2$ over squarefree divisors
and counting multiples gives
\[
 \sum_{1\le |t|\le X}g(t)^2
 \le 2X\prod_p\left(1+\frac{2Cp^{-\delta}+C^2p^{-2\delta}}{p}\right)
 \ll X.
\]

Now take $s_-=1-1/A$. The observation after
\eqref{eq:polylog-A0} with $2n$ in place of $n$ gives $ns_->D$.
Use the norm $\|\cdot\|_{2,B}$ from the proof of
Theorem~\ref{thm:almost} with $t=0$ omitted. Thus $\|g\|_{2,B}\ll1$.
Along any sequence of admissible pairs choose a subsequence as
in that proof, with $\sigma_B\to\sigma\in K$ and the moment
exponent $p<2n$. For an anchored rectangle $Q$, the normalized
major-arc contribution is
\[
 \sum_{q\le T} b_{F,\sigma}(q;t)
 \int_{|\gamma|\le T/q} I_{\sigma,Q}(\gamma)
 \e(-\gamma t/B^D)\dd\gamma +o_{Q,T}(1)
\]
uniformly in $t$, by \eqref{eq:polylog-rect-major}.
Since $n\sigma/D>1+\lambda$, the integral of
$(1+|\gamma|)^\lambda|I_{\sigma,Q}(\gamma)|$ is finite.
Extending the integrals and the sum over $q$ therefore gives
$\widetilde{\Sf}_{F,\sigma}(t)J_{\sigma,Q}(t/B^D)$ with a
truncation error bounded by a constant depending on $Q$ times
\[
 T^{-\lambda}\sum_{q\ge1}q^\lambda|b_{F,\sigma}(q;t)|
 \ll T^{-\lambda}g(t).
\]
The error in the norm is $O_Q(T^{-\lambda})+o_{Q,T}(1)$.
Bessel's inequality and \eqref{eq:polylog-second-moment} with $b=2$
bound the minor arcs exactly as in Theorem~\ref{thm:almost}.
Letting $B\to\infty$ and then $T\to\infty$ proves the mean-square
formula on $Q$ with exponent $\sigma$.

The grid argument of that theorem applies since the shell error
in the norm is at most
$\|\widetilde{\Sf}_{F,\sigma}\|_{2,B}\|J_{\sigma,E_{2n/m}}\|_\infty$,
which tends to zero uniformly in $B$ by \eqref{eq:grouped-weight}
and \eqref{eq:diagonal-shell}. Finally, the tail $q>L$ of the grouped
series has norm $O(L^{-\lambda})$ uniformly on $K$. Each finite
sum is continuous in $s$ uniformly in $t$ by periodicity. Hence
$\|\widetilde{\Sf}_{F,\sigma_B}-\widetilde{\Sf}_{F,\sigma}\|_{2,B}=o(1)$.
Lemma~\ref{lem:diagonal-density} gives the corresponding convergence
of the real densities in the supremum norm. This proves
\eqref{eq:grouped-mean} along the subsequence and therefore uniformly
in $y$.
\end{proof}

\subsection{Forms with a diagonal summand}

The argument also applies to forms with mixed monomials in a
separate group of variables. In particular, no smoothness condition
on the hypersurface defined by the remaining summand is necessary.

\begin{theorem}\label{thm:split}
Suppose that, after permuting the coordinates,
\begin{equation}\label{eq:split}
 F(\mathbf x,\mathbf z)=P(\mathbf x)+G(\mathbf z),\qquad
 P(\mathbf x)=\sum_{j=1}^k a_jx_j^D,\qquad n=k+d,
\end{equation}
where $a_j\in\Z\setminus\{0\}$ and $G$ is an arbitrary integral
form of degree $D$ in $d\ge1$ variables, possibly zero.
The following conclusions hold with local factors for the full
form $F$ given by \eqref{eq:polylog-series} and
\eqref{eq:diagonal-tube}.
\begin{enumerate}
\item If $k>\sstar(D)$, the asymptotics \eqref{eq:polylog-main} and
\eqref{eq:diagonal-main} hold uniformly in $t$ with the ranges of
$A,y,\eta$ in Theorems~\ref{thm:polylog} and~\ref{thm:diagonal}
computed using $k$ in place of $n$. In particular, $k>m_D$ allows
$y$ up to $B$.
\item If $2k>\sstar(D)$ and $k>D+1$, then \eqref{eq:mean-square}
holds with the ranges of $A,y$ in Theorem~\ref{thm:almost}
computed using $k$ in place of $n$.
\end{enumerate}
In both assertions the exponent in the normalization is the total
number $n$ of variables.
\end{theorem}

\begin{proof}
For either assertion use the subsequences and parameters of the
corresponding diagonal theorem for $P$. In particular,
$\sigma_B\to\sigma$ with $k\sigma>D+1$. First,
\[
 A_{F,s}(q,b)=A_{P,s}(q,b)A_{G,s}(q,b),\qquad |A_{G,s}(q,b)|\le1
 \quad(0<s\le1).
\]
If $G=0$ its complete factor equals one.
Thus the summable majorant for $P$ in the proof of
Lemma~\ref{lem:variable-local} also applies to $F$ in a closed
interval $[s_-,1]$ with $(D+1)/k<s_-<\sigma$. This proves absolute
convergence and uniform convergence of the series as $s\to\sigma$.

Next, the joint transform in \eqref{eq:diagonal-joint} factors over
the two groups of variables. The $G$-factor has absolute value at
most $(2\cdot 2^s)^d\le4^d$, by integrating the weight on $[-2,2]^d$.
The $P$-factor satisfies \eqref{eq:diagonal-joint} with
$\kappa=ks_-/D>1$. The proof by radial Fourier inversion in
Lemma~\ref{lem:diagonal-density} therefore gives the continuous
ball density, its uniform continuity in $s$ in the supremum norm,
and \eqref{eq:diagonal-shell} with this $\kappa$. On a signed
rectangle in the cube $[-1,1]^n$ the integral for $G$ is bounded by
$2^d$ and the one for $P$ decays as
$O((1+|\gamma|)^{-k\sigma/D})$. Thus all rectangular densities
used in the proof exist and are continuous.

Finally, on a signed rectangle $Q=Q_1\times Q_2$ the exponential
sum factors as
\[
 \mathcal E_{\one_Q}(\alpha;B,y)=
 \left(\sum_{\substack{\mathbf x\in\mathcal S_\pm(y)^k\\
                   \mathbf x/B\in Q_1}}\e(\alpha P(\mathbf x))\right)
 \left(\sum_{\substack{\mathbf z\in\mathcal S_\pm(y)^d\\
                   \mathbf z/B\in Q_2}}\e(\alpha G(\mathbf z))\right).
\]
The second factor is bounded by $(2H_B)^d$. Hence the normalized
minor-arc integral in \eqref{eq:polylog-second-moment} for $F$
is at most $2^{bd}$ times the corresponding one for $P$, with
$b=1$ in the first assertion and $b=2$ in the second. The
major-arc limit \eqref{eq:polylog-rect-major} holds for the full
form by tensoring \eqref{eq:polylog-weak}, since the phase is
continuous and the rectangle has null boundary for the limiting
measure. These estimates give the rectangular formula in the first
case and its mean-square version in the second. The grid argument
of Lemma~\ref{lem:rect-ball} or the last squeeze in the proof
of Theorem~\ref{thm:almost} now applies in dimension $n$. In the
mean-square argument take
\[
 M=\sum_{j=1}^k|a_j|+\sup_{\mathbf z\in[-1,1]^d}|G(\mathbf z)|
\]
in the definition of $\mathcal I_B$ to cover the whole range of
levels in the cube.
Convergence of both local factors and the same subsequence
argument give the uniform conclusions. The fixed-power formula
follows from the Dickman limit exactly as before.
\end{proof}

Consider the quintic
\[
 F(\mathbf x,u,v)=\sum_{j=1}^{19}a_jx_j^5+u^3v^2
 \qquad (a_1\cdots a_{19}\ne0).
\]
The projective hypersurface has singular points on the two
coordinate axes of the last pair. The first assertion applies for
every $t$ and every $(\log B)^A\le y\le B^{\eta_0}$ with $A$
sufficiently large. An arbitrary linear change of variables cannot
be used to obtain \eqref{eq:split}, since it need not preserve
friability of the individual coordinates.

\subsection{A uniform relative asymptotic on progressions}

The preceding estimates have additive errors. A single system of
nonsingular local solutions suffices to obtain a relative asymptotic
on a whole progression of levels.

\begin{corollary}\label{cor:progression}
Assume the hypotheses of Theorem~\ref{thm:polylog} or of the first
part of Theorem~\ref{thm:split}, taking in either case the range
$(\log B)^A\le y\le B^{\eta_0}$ specified for
\eqref{eq:polylog-main}, including $\eta_0=1$ when allowed.
Suppose that $t_0\in\Z$ is such
that $F=t_0$ has a nonsingular solution in $\Z_p^n$ for every $p$.
Let $I$ be a compact real interval such that for each $\tau\in I$
there is a point in the open unit ball at which $F=\tau$ and
$\nabla F\ne0$. There exists an integer $M\ge1$ such that
\begin{equation}\label{eq:relative}
 N_t(F,y,B)\sim\frac{H_B^n}{B^D}
 \Sf_{F,\sigma_B}(t)J_{F,\sigma_B}(t/B^D)
 \asymp_{F,A,t_0,I}\frac{H_B^n}{B^D}
\end{equation}
uniformly over the stated range of $y$ and
\[
 t\equiv t_0\pmod M,\qquad t/B^D\in I.
\]
In particular, if $F$ has a nonsingular real zero, one may take
$I=[-c,c]$ for some $c>0$. Under the hypotheses of Theorem~\ref{thm:almost}
or the second part of Theorem~\ref{thm:split}, with the same
local assumptions, \eqref{eq:relative} holds with at most $o(B^D)$
exceptions among levels satisfying the same congruence and
interval conditions, in the range of $A,y$ of the corresponding
mean-square assertion. The exceptional set may depend on $B,y$.
\end{corollary}

\begin{proof}
Write $k=n$ in the diagonal case, and let $k$ be as in
\eqref{eq:split} otherwise. Put $K=[1-1/A,1]$, so
$k\min K>D+1$. For each prime $p$ put
\[
 D_p=\sum_{j\ge1}\sup_{s\in K}
 \sum_{\substack{b\bmod p^j\\(b,p)=1}}|A_{F,s}(p^j,b)|.
\]
The majorants in the proof of Lemma~\ref{lem:variable-local} and
the factorization in Theorem~\ref{thm:split} give $\sum_pD_p<\infty$.
The Fourier argument for \eqref{eq:polylog-euler} uses only absolute
convergence and compatibility of the residue probabilities, so it
applies in both cases. Thus $|\beta_{p,F,s}(t)-1|\le D_p$ for all
$s\in K$ and all $t$. Outside the finite set $\mathcal P$ of primes
with $D_p>1/2$ the product is bounded below by
$\prod_{p\notin\mathcal P}(1-D_p)>0$.

For each $p\in\mathcal P$, choose one of the given solutions
and a partial derivative there of finite valuation $h_p$. Take
\[
 M=\prod_{p\in\mathcal P}p^{2h_p+1}.
\]
If $t\equiv t_0\pmod M$, the same point solves the congruence
modulo $p^{2h_p+1}$. The proof of Proposition~\ref{prop:euler} and
the lower bound for the residue masses in
Proposition~\ref{prop:polylog-positivity} give
\[
 \beta_{p,F,s}(t)\ge
 \left(\frac{1-p^{-s}}{1-p^{-1}}\right)^n
 p^{-(2h_p+1)(n-1)}.
\]
This has a positive minimum over $K$. The singular series is
therefore bounded above and bounded away from zero uniformly on
the progression.

On the unit ball the real weight is at least $(\min K)^n$
almost everywhere. The tube limits give
$J_{F,s}(\tau)\ge(\min K)^n J_F(\tau)$. A regular point in the
open ball gives $J_F(\tau)>0$ by the implicit function theorem
applied with a nonnegative cutoff supported near that point.
Continuity and compactness give $\min_{\tau\in I}J_F(\tau)>0$.
The upper bound follows from the uniform density estimates.
A regular zero can be scaled into the open ball, and the implicit
function theorem then supplies an interval about zero.
Dividing the additive estimate by the main term proves
\eqref{eq:relative}, with the exceptional set of
Theorem~\ref{thm:almost} in the mean-square case.
\end{proof}

\begin{corollary}\label{cor:dense-progression}
Let $F$ be any form satisfying $r(F)>K_D$, and let $t_0$
and $I$ satisfy the local conditions of Corollary~\ref{cor:progression}.
There are an integer $M\ge1$ and a number $0<\eta'<1$ such that
\[
 N_t(F,y,B)\asymp_{F,t_0,I} B^{n-D}
 \quad (B^{\eta'}\le y\le B,\quad t\equiv t_0\pmod M,\quad t/B^D\in I).
\]
If $\log y/\log B\to1$, then on the same progression and interval
\[
 N_t(F,y,B)\sim\Sf_F(t)J_F(t/B^D)B^{n-D}
\]
uniformly in $t$.
\end{corollary}
\begin{proof}
At $s=1$ the Euler product argument above needs only absolute
convergence of the double series, provided here by
Theorem~\ref{thm:dw}. By Proposition~\ref{prop:real-measure} and
the real regularity assumption, we obtain a modulus $M$ and a
constant $c>0$ with $\Sf_F(t)J_F(t/B^D)\ge c$ throughout the
indicated set. Both factors are uniformly bounded above.
By Theorem~\ref{thm:dense}, the normalized error for
$B^{\eta'}\le y\le B$ is at most
$C_F(1-\eta'+\log 2/\log B)$ for some $C_F>0$. Choose $\eta'<1$
sufficiently close to one that $C_F(1-\eta')<c/2$. This proves
the two-sided bound. If $\log y/\log B\to1$, the same theorem
gives the relative asymptotic.
\end{proof}

\begin{corollary}[All locally soluble levels]\label{cor:soluble}
Let $I$ satisfy the real condition of Corollary~\ref{cor:progression}.
Assume one of the following sets of hypotheses.
\begin{enumerate}
\item The hypotheses of Theorem~\ref{thm:polylog} or
the first part of Theorem~\ref{thm:split}.
\item The hypotheses of Theorem~\ref{thm:almost} or
the second part of Theorem~\ref{thm:split}.
\item The rank condition $r(F)>K_D$.
\end{enumerate}
In the first two cases use the ranges of $A,y$ in
Corollary~\ref{cor:progression} and put $K=[1-1/A,1]$.
In the third case put
$K=\{1\}$. With $D_p$ defined for this $K$ as in the proof of
Corollary~\ref{cor:progression}, let $\mathcal P=\{p:D_p>1/2\}$.
Suppose that $F=0$ has a nonsingular solution in $\Z_p^n$ for each
$p\in\mathcal P$.

There is an integer $M\ge1$, supported on $\mathcal P$, such that
$F=t$ is soluble in $\Z_p^n$ for every prime $p$ if and only if
\[
 F(\mathbf x)\equiv t\pmod M
\]
is soluble. For all such $t$ with $t/B^D\in I$, the relative
asymptotic \eqref{eq:relative} holds uniformly in the first case
and with at most $o(B^D)$ exceptions in the second, in the
respective ranges of $y$. The exceptional set may depend on $B,y$.
In the third case both conclusions of
Corollary~\ref{cor:dense-progression} hold for all these $t$.
In these bounds the dependence on $t_0$ is omitted.
\end{corollary}
\begin{proof}
As in the two preceding proofs, $\sum_p D_p<\infty$, and the product
over $p\notin\mathcal P$ is bounded away from zero uniformly in $t$
and $s\in K$. In particular, at each such prime every level is
soluble in $\Z_p^n$. Indeed, positivity at $s=1$ gives solutions
modulo every power of $p$ by \eqref{eq:euler}, and compactness
gives a $p$-adic solution.

For $p\in\mathcal P$ choose a nonzero partial derivative at the
given zero and denote its valuation by $h_p$. Put
\[
 e_p=2h_p+v_p(D),\qquad \ell_p=2e_p+1,\qquad
 M=\prod_{p\in\mathcal P}p^{\ell_p}.
\]
Suppose the congruence modulo $M$ is soluble. If
$v_p(t)\ge2h_p+1$, apply Hensel's lemma at the chosen zero.
Otherwise, at any solution $\mathbf x$ modulo $p^{\ell_p}$,
Euler's identity gives
\[
 v_p\Bigl(\sum_i x_i\partial_i F(\mathbf x)\Bigr)
 =v_p(D)+v_p(t)\le e_p.
\]
Thus some partial derivative has valuation at most $e_p$, and
Hensel's lemma again applies. The converse follows by reduction
and the Chinese remainder theorem.

In either case the counting argument of Proposition~\ref{prop:euler}
gives, uniformly for $s\in K$,
\[
 \beta_{p,F,s}(t)\ge
 \left(\frac{1-p^{-s}}{1-p^{-1}}\right)^n
 p^{-\ell_p(n-1)}
 \qquad(p\in\mathcal P).
\]
Here $\beta_{p,F,1}(t)=\sigma_p(t)$. The lower bound is positive
uniformly on $K$. The two preceding proofs now apply with the
same bounds for every represented residue class modulo $M$.
\end{proof}

\section{Forms with mixed terms}\label{sec:mixed}

We now allow monomials involving variables from both parts of a
partition. Write $\mathbf u=(\mathbf x,\mathbf z)$, with blocks of
sizes $l$ and $n-l$, where $1\le l<n$. We use only permutations
of the original coordinates. Define the form in $2n$ variables
\begin{equation}\label{eq:box-form}
\begin{aligned}
 G(\mathbf x,\mathbf x',\mathbf z,\mathbf z')
 ={}& F(\mathbf x,\mathbf z)-F(\mathbf x',\mathbf z)\\
    &-F(\mathbf x,\mathbf z')+F(\mathbf x',\mathbf z').
\end{aligned}
\end{equation}
The rank of $G$ depends only on the mixed terms for this partition.
In particular, the rank hypothesis below is unchanged by adding arbitrary
forms of degree $D$ in either block separately.

\begin{theorem}\label{thm:mixed}
Suppose that some partition satisfies
\begin{equation}\label{eq:mixed-rank}
 R_*=r(G)>4K_D,\qquad K_D=2^{D+1}-4.
\end{equation}
There is $A_1=A_1(D,n,R_*)$ such that, for every fixed $A>A_1$,
uniformly for $(\log B)^A\le y\le B$ and $t\in\Z$,
\begin{equation}\label{eq:mixed-main}
 N_t(F,y,B)=\frac{H_B^n}{B^D}
 \bigl(\Sf_{F,\sigma_B}(t)J_{F,\sigma_B}(t/B^D)+o_{F,A}(1)\bigr).
\end{equation}
The local factors are those of the full form $F$. The same formula
holds for $N_t^w$ and $J_{F,w,\sigma_B}$ for every fixed
$w\in C_c^\infty(\R^n)$, allowing dependence on $w$ in the error.
Consequently \eqref{eq:diagonal-main} holds uniformly for
$\eta_1\le\eta\le1$ for every fixed $\eta_1>0$.
The assertions also follow independently of \cite{DW} under
$R_*>8C_D$, with a possibly different $A_1$.
\end{theorem}

For comparison, $R_*\le4r(F)$. Indeed, the inverse images of
$\Sigma_F$ under the four coordinate projections in
\eqref{eq:box-form} are cones of codimension $r(F)$ through the
origin. Their intersection has codimension at most $4r(F)$ by
the dimension theorem and lies in $\Sigma_G$. Thus the hypothesis
controls $r(F)$, although the converse fails.

For example, let $l=n/2$ and take
\[
 F(\mathbf x,\mathbf z)=P(\mathbf x)+Q(\mathbf z)+
 \sum_{i=1}^l c_i x_i^{D-1}z_i,\qquad c_i\in\Z\setminus\{0\},
\]
with arbitrary integral forms $P,Q$ of degree $D$, including zero.
The summands of $G$ are
$c_i(x_i^{D-1}-(x_i')^{D-1})(z_i-z_i')$ in disjoint quadruples.
The critical set of each is the union of $x_i=x_i'=0$ and the
set given by $z_i=z_i'$ and $x_i^{D-1}=(x_i')^{D-1}$.
Both have codimension two. Hence $R_*=2l=n$, and $l>2K_D$
suffices by this test. For cubics this gives $25$ pairs.
After interchanging the blocks, Theorem~\ref{thm:linear-block}
reduces this to $13$ pairs in the same range of $y$.
Theorem~\ref{thm:h5-paired} needs only seven pairs at fixed powers.
A diagonal form has
$G=0$ for every such partition, so it needs the separate treatment
of Sections~\ref{sec:diagonal}--\ref{sec:polylog-proof}.

\subsection{Two applications of Cauchy--Schwarz}

Let $X,Z$ be finite measure spaces with measures $\lambda,\nu$.
For $|K(x,z)|=1$ define
\[
 \mathcal D(K)=
 \int K(x,z)\overline{K(x',z)K(x,z')}K(x',z')
 \dd\lambda(x)\dd\lambda(x')\dd\nu(z)\dd\nu(z').
\]
The integral is nonnegative, being the integral over $x,x'$ of
the squared modulus of the inner correlation in $z$. We have
\begin{equation}\label{eq:box-cs}
 \left|\int f(x)g(z)K(x,z)\dd\lambda(x)\dd\nu(z)\right|
 \le \|f\|_{L^2(\lambda)}\|g\|_{L^2(\nu)}\mathcal D(K)^{1/4}.
\end{equation}
Indeed, apply Cauchy--Schwarz first in $z$ to remove $g$, expand
the square of the inner integral, and apply Cauchy--Schwarz in
$(x,x')$ to remove $f(x)\overline{f(x')}$.

Fix $L\ge1$ with $\supp w\subset(-L,L)^n$ and take a nonnegative
smooth compactly supported function $\chi$ on $\R$ equal to one on
$[-L-1,L+1]$. Put $W(\mathbf v)=\prod_{j=1}^{2n}\chi(v_j)$ and
\[
 C(q,a)=q^{-2n}|A_G(q,a)|,\qquad V(\gamma)=|I_{G,W}(\gamma)|.
\]
We put $\kappa=(R_*/4-K_D)/C_D$, or $\kappa=R_*/(4C_D)-2$
in the independent argument. By Corollary~\ref{cor:fractional}
with $b=1/4$, for every $0<\lambda<\kappa$,
\begin{equation}\label{eq:mixed-moments}
 \sum_{q\ge1}q^\lambda\sum_{\substack{a\bmod q\\(a,q)=1}}
 C(q,a)^{1/4}<\infty,\qquad
 \int_\R(1+|\gamma|)^\lambda V(\gamma)^{1/4}\dd\gamma<\infty.
\end{equation}
These follow by summing the dyadic bounds with $\nu<\kappa-\lambda$.

For the local factors put $K_0=[1-1/A,1]$ with $A>2$. By
\eqref{eq:polylog-mu}, $q\mu_{q,s}(r)\le q^{1-s}$, and its mean
over residues is one. Its $L^2$ norm for uniform probability measure
is at most $q^{(1-s)/2}$. Applying \eqref{eq:box-cs} to the two
blocks of residues gives
\begin{equation}\label{eq:mixed-local}
 |A_{F,s}(q,a)|\le q^{n/(2A)} C(q,a)^{1/4},\qquad
 |I_{F,w,s}(\gamma)|\ll_{A,w} V(\gamma)^{1/4}
 \quad(s\in K_0).
\end{equation}
For the second bound use $\chi(v)\dd v$ in every coordinate and
restrict the functions multiplying the kernel to $[-L,L]$ in
each variable. The factors $s|v|^{s-1}$ are uniformly in $L^2$
there. With
$\widehat w(\boldsymbol\xi)=\int w(\mathbf u)
\e(-\boldsymbol\xi\cdot\mathbf u)\dd\mathbf u$, Fourier inversion
separates $w$ into products of linear phases. They do not change
the $L^2$ norms, and $\|\widehat w\|_1<\infty$. In both applications
the product of the four kernel values has phase given by $G$.
This proves \eqref{eq:mixed-local}, and hence \eqref{eq:auto-local}
provided $n/(2A)<\kappa$.

\subsection{A bound for smoothed residue distributions}

Let $p>2$ be sufficiently close to two that
\begin{equation}\label{eq:mix-parameters}
 \lambda_0=5n(1/2-1/p)<\kappa.
\end{equation}
Let $c_1>0$ be admissible for the linear case of
\cite[Theorem~2.3]{DS}. We take $A_1$ large enough that
\begin{equation}\label{eq:mix-A}
 A_1>2,\qquad 1/A_1<c_1\min\{1,p-2\},\qquad
 n/(2A_1)<\kappa/6 .
\end{equation}
These choices depend only on $D,n,R_*$. For $A>A_1$ define
\[
 \mathcal U=\mathcal S_\pm(y)\cap[-LB,LB],\qquad
 f(\theta)=H_B^{-1}\sum_{m\in\mathcal U}\e(m\theta).
\]
Uniformly over the full range in Theorem~\ref{thm:mixed},
\begin{equation}\label{eq:linear-restriction}
 |\mathcal U|\ll_L H_B,\qquad
 \int_\T |f(\theta)|^p\dd\theta\ll_{p,L} B^{-1}.
\end{equation}
Indeed, apply \cite[Theorem~2.3]{DS} with degree one at $LB$
to the positive half and use reflection for the negative half.
Lemma~\ref{lem:variable-local} gives
$\alpha(LB,y)\ge1-1/A-o(1)$ and $\Psi(LB,y)\ll_L H_B$.
Both hold uniformly by passing from any sequence to a subsequence
on which $\sigma_B$ converges.

Take a nonnegative $\phi\in C_c^\infty((-1,1))$ of integral one
and set $\phi_\delta(u)=\delta^{-1}\phi(u/\delta)$. On
$\Z/q\Z\times\R$ use uniform probability measure on the first
factor and Lebesgue measure on the second. Put
\[
 d_{q,\delta}(r,u)
 =\frac q{H_B}\sum_{\substack{m\in\mathcal U\\ m\equiv r\ (q)}}
 \phi_\delta(u-m/B).
\]
For $0<\delta\le1$ and $q\le B\delta$ we claim
\begin{equation}\label{eq:mix-smoothed}
 \|d_{q,\delta}\|_2\ll_{p,L,\phi}(q/\delta)^{1/2-1/p}.
\end{equation}
Use negative signs in both Fourier variables. The transform of
$d_{q,\delta}$ at $(a,\xi)$ is
$\widehat\phi(\delta\xi) f(-a/q-\xi/B)$, and $f$ is even since
$\mathcal U=-\mathcal U$. By Plancherel, the square of this norm equals
\[
 \sum_{a\bmod q}\int_\R
 |\widehat\phi(\delta\xi)|^2 |f(a/q+\xi/B)|^2\dd\xi .
\]
With respect to the measure
$|\widehat\phi(\delta\xi)|^2\dd\xi$ summed over $a$, the total mass
is $O(q/\delta)$. The integral of $|f(a/q+\xi/B)|^p$ for the same
measure is
\[
 B\int_\T |f(\theta)|^p
 \sum_{j\in\Z}|\widehat\phi(\delta B(\theta-j/q))|^2\dd\theta
 \ll 1.
\]
Indeed the sum is uniformly bounded by rapid decay and
$\delta B/q\ge1$, and \eqref{eq:linear-restriction} applies.
H\"older's inequality now gives \eqref{eq:mix-smoothed}.

\subsection{Minor arcs and completion of the proof}

\begin{proof}[Proof of Theorem~\ref{thm:mixed}]
Write $S(\alpha)=\mathcal E_w(\alpha;B,y)$ as in
Section~\ref{sec:conditional}. We prove
\begin{equation}\label{eq:mixed-minor}
 \lim_{T\to\infty}\limsup_{B\to\infty}
 \sup_{(\log B)^A\le y\le B}
 B^D\int_{\mfr_T(B)}|H_B^{-n}S(\alpha)|\dd\alpha=0.
\end{equation}
Take $Q=B^{1/6}$. On $\mfr(Q)$ of Section~\ref{sec:uniform},
use the discrete measure giving mass $\chi(m/B)/B$ to $m\in\Z$
in every coordinate. The density $(B/H_B)\one_{\mathcal U}(m)$
has $L^2$ norm $O_L((B/H_B)^{1/2})$ by
\eqref{eq:linear-restriction}. Apply \eqref{eq:box-cs} with
kernel $\e(\alpha F)$ after separating $w$ by Fourier inversion.
This gives
\[
 H_B^{-n}|S(\alpha)|\ll_{L,w}
 (B/H_B)^{n/2}\bigl(B^{-2n}|S_{G,W}(\alpha;B)|\bigr)^{1/4}.
\]
Use \eqref{eq:fractional-minor} with $b=1/4$ and the bound
$B/H_B\le B^{1/A+o(1)}$ from \eqref{eq:polylog-size} and
monotonicity. We get
\[
 B^D\int_{\mfr(Q)}|H_B^{-n}S(\alpha)|\dd\alpha
 \ll B^{n/(2A)+\nu-\kappa/6+o(1)}=o(1)
\]
on choosing $\nu>0$ small enough in view of \eqref{eq:mix-A}.

Now let $\alpha=a/q+\gamma/B^D$ belong to $\Mfr(Q)$ but
not to $\Mfr_T(B)$. The arcs are disjoint for large $B$. Put
\[
 P=q(1+|\gamma|),\qquad \delta=P^{-4}.
\]
We have $T<P\le2Q$ and $q/\delta\le P^5\le B$ for large $B$.
Averaging each real coordinate $m/B$ against
$\phi_\delta(u-m/B)\dd u$, while keeping its residue fixed, gives
\begin{align*}
 H_B^{-n}S(\alpha)
 &=q^{-n}\sum_{\mathbf r\bmod q}\int_{\R^n}
 w(\mathbf u)\e\bigl(aF(\mathbf r)/q+\gamma F(\mathbf u)\bigr)
 \prod_{j=1}^n d_{q,\delta}(r_j,u_j)\dd\mathbf u
 +O_{F,w}(P^{-3}).
\end{align*}
Indeed the derivatives of the real integrand before insertion of
the densities are $O_{F,w}(1+|\gamma|)$ on the enlarged box.
Thus the change is $O_{F,w}(\delta(1+|\gamma|))$ times the
bounded normalized mass. Here we used homogeneity for the
identity $F(\mathbf m)/B^D=F(\mathbf m/B)$.

Apply \eqref{eq:box-cs} on the product of the uniform residue
space and the real space with measure $\chi(u)\dd u$ in each
coordinate. The kernel is now the product of the residue phase
and the real phase. Its fourfold integral factors, and has
absolute value $C(q,a)V(\gamma)$. Fourier inversion of $w$ and
\eqref{eq:mix-smoothed} therefore give
\begin{equation}\label{eq:mix-intermediate}
 H_B^{-n}|S(\alpha)|\ll_{F,w,p}
 P^{\lambda_0} C(q,a)^{1/4}V(\gamma)^{1/4}+P^{-3}.
\end{equation}
After summation over $q,a$ and integration in $\gamma$, the first
term has a convergent majorant by \eqref{eq:mixed-moments} at
$\lambda=\lambda_0$. The second is summable since
$\sum_q q^{-2}<\infty$ and $\int_\R(1+|\gamma|)^{-3}\dd\gamma<\infty$.
Both tails on $P>T$ tend to zero. Since
$B^D\dd\alpha=\dd\gamma$ on each arc, this proves
\eqref{eq:mixed-minor}.

Along an arbitrary sequence of admissible pairs pass to a subsequence
with $\sigma_B\to\sigma\in K_0$. For fixed coprime $a,q$ and bounded
$\gamma$, taking products of \eqref{eq:polylog-weak} in
Lemma~\ref{lem:variable-local} gives
\[
 H_B^{-n}S(a/q+\gamma/B^D)
 \longrightarrow A_{F,\sigma}(q,a)I_{F,w,\sigma}(\gamma)
\]
uniformly on compact $\gamma$-intervals, by the boundedness of the
normalized mass and the first derivative in $\gamma$.
By \eqref{eq:mixed-local}, both local factors converge absolutely.
The truncation argument of Theorem~\ref{thm:polylog-transfer},
followed by \eqref{eq:mixed-minor}, gives the weighted asymptotic
with exponent $\sigma$, uniformly in $t$. Lemma~\ref{lem:auto}
and \eqref{eq:auto-squeeze} give the same assertion for the ball.
Continuity in that lemma allows $\sigma_B$ in place of $\sigma$
in both factors, with uniform error $o(1)$. The subsequence
criterion proves uniformity in $y$. On each fixed interval
$\eta_1\le\eta\le1$ with $y=B^\eta$ we have $\sigma_B\to1$
uniformly. Lemma~\ref{lem:auto} permits the replacement of $\sigma_B$
by $1$, and $H_B/B=\rho(1/\eta)+o(1)$ uniformly as in the proof
of Theorem~\ref{thm:diagonal}. This gives the fixed-power formula.
\end{proof}

\begin{remark}
The relative asymptotic in Corollary~\ref{cor:progression} also
holds for Theorem~\ref{thm:mixed} under the same local assumptions
and for its full range of $y$. Indeed, \eqref{eq:mixed-local}
and \eqref{eq:mixed-moments} give the summable bounds used in that
corollary, and Lemma~\ref{lem:auto} gives continuity for the
full ball. The finite congruence criterion in
Corollary~\ref{cor:soluble} applies as well if $F=0$ has a
nonsingular zero in $\Z_p^n$ at each exceptional prime $p$.
\end{remark}

\section{A trace estimate for the minor arcs}\label{sec:trace}

For a partition $\mathbf u=(\mathbf x,\mathbf z)$ of the coordinates
into two nonempty blocks write
\[
 P(\mathbf x)=F(\mathbf x,\mathbf0),\qquad
 Q(\mathbf z)=F(\mathbf0,\mathbf z),\qquad
 M(\mathbf x,\mathbf z)=F(\mathbf x,\mathbf z)-P(\mathbf x)-Q(\mathbf z).
\]
Set $r_X=r(P)$ and $r_Z=r(Q)$, with rank zero for the zero form.
If $M\ne0$, let $d_X$ and $d_Z$ be its degrees in $\mathbf x$ and
$\mathbf z$, respectively. Define
\begin{equation}\label{eq:trace-budget}
 \Lambda_D(d)=\max\{K_D,D2^d\},\qquad
 \Lambda_X=\Lambda_D(d_X),\quad \Lambda_Z=\Lambda_D(d_Z).
\end{equation}
In particular $\Lambda_X,\Lambda_Z\le D2^{D-1}$.

\begin{theorem}[Two coordinate blocks]\label{thm:trace}
Suppose that $M\ne0$, $r_Xr_Z>0$ and
\begin{equation}\label{eq:trace-test}
 \frac{\Lambda_X}{r_X}+\frac{\Lambda_Z}{r_Z}<1 .
\end{equation}
For sufficiently large fixed $A$, the asymptotic \eqref{eq:mixed-main}
holds uniformly for $(\log B)^A\le y\le B$ and all $t\in\Z$,
also with any fixed smooth compactly supported weight. In particular,
for every fixed $\eta_1>0$ it gives
\begin{equation}\label{eq:trace-fixed}
 N_t(F,B^\eta,B)=
 \rho(1/\eta)^n\Sf_F(t)J_F(t/B^D)B^{n-D}
 +o_{F,\eta_1}(B^{n-D})
\end{equation}
uniformly for $\eta_1\le\eta\le1$ and $t\in\Z$.
One may replace $\Lambda_X,\Lambda_Z$ by $2C_D$ throughout this theorem
for a proof independent of \cite{DW}.
\end{theorem}

The mixed part in this theorem can consist of a single monomial.
In Section~\ref{sec:mixed} we took a fourth moment at one frequency.
Here we integrate the kernel over an arc set before taking a high
even moment. Adjacent frequencies then occur as differences at the
vertices of a cycle. Bounds for $P$ and $Q$ control these differences.
The mixed part supplies cancellation in the one frequency left free.

\subsection{A moment with arbitrary lower terms}
For an integral form $H$ of degree $D$ in $m$ variables, a fixed
smooth compactly supported weight $\chi$, and $1\le d<D$, put
\[
 U_{H,d}(\theta)=B^{-m}\sup_{\deg h\le d}
 \left|\sum_{\mathbf v\in\Z^m}\chi(\mathbf v/B)
       \e\bigl(\theta H(\mathbf v)+h(\mathbf v)\bigr)\right|.
\]
Here $h$ ranges over real polynomials. Its coefficients may be
reduced modulo one, so the supremum is measurable.
Write $\dd\nu(\theta)=B^D\dd\theta$ on $\T$.

\begin{lemma}\label{lem:trace-moment}
For $0<b\le1$ and $b r(H)>\Lambda_D(d)$ one has
\[
 \int_{\T}U_{H,d}(\theta)^b\dd\nu(\theta)
 \ll_{H,\chi,b}(\log(2B))^{c}
\]
with $c$ depending only on $D,m$. If $b r(H)>2C_D$, the
same conclusion follows from Lemma~\ref{lem:weyl} alone.
\end{lemma}
\begin{proof}
Write $r=r(H)$, $d'=\max(2,d)$ and $T_0=B^{1/2^{d'}}$.
We prove the estimate
\begin{equation}\label{eq:trace-tail}
 \operatorname{meas}\{\theta:U_{H,d}(\theta)>C_* T^{-r}\}
 \ll B^{-D} T^{K_D}(\log(2B))^{2D+3}
 \qquad(1\le T\le T_0)
\end{equation}
with ordinary Lebesgue measure and a sufficiently large fixed $C_*$.

Use the parameters $H_i,k,P$ and the prime products $q$ in the
proof of Theorem~\ref{thm:dw}, with $H$ now the leading form.
In particular $H_i=T^{2^i}$, $k$ is the largest index
$i\le D-2$ with $H_i\le\sqrt B$, and $P=(B/H_k)^2$.
Since $H_{d'-1}\le\sqrt B$, we have $k\ge d'-1$.
If $\|\theta-a/q\|_{\T}\le B^{-D}$ with $(a,q)=1$ for one
of these products, absorb the displacement times $H$ in the smooth
weight and keep $h$ as a separate phase. After $k$ differences
this phase has degree at most one. As in the proof of
\eqref{eq:dw-large}, approximate each remaining linear coefficient
by a multiple of $1/p$ to within $1/(2p)$, where $p>P\ge B$.
The approximations enter the complete polynomial and the residual
linear phase enters the smooth weight with uniformly bounded
derivatives. The leading homogeneous part at this step has prescribed
degree $D-k\ge2$. When that homogeneous part vanishes
modulo $p$ we use the trivial bound at this step.
Thus the backward induction using
\cite[Lemmas~2.2--2.4]{DW} is unchanged and bounds
$U_{H,d}(\theta)$ by $C_*T^{-r}$, simultaneously for all $h$.
The upper limit $T_0$ ensures that this treatment of the real
coefficients at the last step is valid.

We give the covering calculation to keep a logarithmic loss.
Put $V=P\prod_{i=1}^k(B/H_i)$, so that
$B^DT^{-(2^D-2)}\le V\le B^D$ as in Theorem~\ref{thm:dw}.
The set $\mathcal Q$ of distinct products has
$\gg_D V/(\log(2B))^D$ elements by the prime number theorem
on the defining dyadic intervals and unique factorization.
Each product satisfies $2^{-k}V<q\le2V$ and
$\varphi(q)\gg_D q$. Take a fixed
nonzero $0\le\phi\in C_c^\infty((-1,1))$ and put
\[
 W(\theta)=\sum_{q\in\mathcal Q}\sum_{a\bmod q}^{*}
 \sum_{j\in\Z}\phi(B^D(\theta-a/q-j)).
\]
Its mean is $\gg B^{-D}V^2/(\log(2B))^D$. The Ramanujan sum
$c_q(\ell)=\sum_{a\bmod q}^*\e(a\ell/q)$ satisfies
$|c_q(\ell)|\le(q,\ell)$. Thus for $\ell\ne0$,
\[
 |\widehat W(\ell)|\ll B^{-D}(1+|\ell|/B^D)^{-2}V\tau(|\ell|),
\]
where $\tau$ counts positive divisors. Indeed
$\sum_{q\le 2V}(q,\ell)\le2V\tau(|\ell|)$.
By Parseval and $\sum_{a\le X}\tau(a)^2\ll X(\log(2X))^3$
the variance is $\ll B^{-D}V^2(\log(2B))^3$. The divisor estimate
follows by majorizing $\tau^2$ by the fourfold divisor function.
Dividing by the squared mean bounds the measure of $\{W=0\}$
by $O(B^D V^{-2}(\log(2B))^{2D+3})$, proving
\eqref{eq:trace-tail}.

Enlarge $C_*$ so that $U=U_{H,d}\le C_*$ everywhere. Set
$u_0=C_*T_0^{-r}$. Integration of the distribution function gives
\[
 \int_\T U^b\dd\nu\le B^D u_0^b+
 b\int_{u_0}^{C_*}u^{b-1}\nu\{\theta:U(\theta)>u\}\dd u .
\]
The first term is $O(B^{D-br/2^{d'}})$, hence bounded since
$K_D\ge4D$ and $br>\Lambda_D(d)$. In the integral apply
\eqref{eq:trace-tail} with $T=(C_*/u)^{1/r}\le T_0$.
The factor $B^D$ in $\nu$ cancels $B^{-D}$, and
$\int_0^{C_*}u^{b-1-K_D/r}\dd u$ is finite.

For the last assertion, \eqref{eq:balanced-weyl} holds uniformly
in the real lower coefficients. For irrational $\theta$ this follows
by approximating them modulo one by integer multiples of $\theta$
in Lemma~\ref{lem:weyl}. This holds almost everywhere, which suffices.
Raise the two terms in that bound to the power $b$ and integrate.
Apart from a power of $\log(2B)$ the bound is
\[
 B^{D(1-br/(2C_D))}
 +\sum_{q\ge1}q^{1-br/C_D}
   \int_\R(1+|\gamma|)^{-br/C_D}\dd\gamma\ll1.
\]
\end{proof}

\subsection{The integrated operator}
Use the major arcs $\Mfr_R(B)$ of \eqref{eq:fixed-arcs} for real
$R\ge1$, with complement $\mfr_R(B)$. For $1\le R\le B^{D/2}$
let $E\subset\mfr_R(B)$ be measurable with $\nu(E)\le c_* R^2$,
where $c_*$ is fixed. Let $\mu_X,\mu_Z$ be measures on the two
integer blocks given in each coordinate by $\chi_0(m/B)/B$,
where $\chi_0\ge0$ is a fixed smooth compactly supported cutoff.
Each measure has bounded total mass.

\begin{lemma}\label{lem:trace-shell}
Under the partition hypotheses of Theorem~\ref{thm:trace} there
are $\epsilon>0$ and $c>0$ such that, for all complex functions
$f,g$ on the respective blocks,
\begin{align}
 &\int_E\left|\int f(\mathbf x)g(\mathbf z)
        \e(\alpha F(\mathbf x,\mathbf z))\dd\mu_X\dd\mu_Z\right|
         \dd\nu(\alpha)\notag\\
 &\hspace{22mm}\ll
    (\log(2B))^c R^{-\epsilon}
    \|f\|_{L^2(\mu_X)}\|g\|_{L^2(\mu_Z)}.\label{eq:trace-shell}
\end{align}
The exponents $\epsilon,c$ are independent of $\chi_0,c_*$.
The implied constant may depend on both. The assertion includes
the alternative using $2C_D$.
\end{lemma}
\begin{proof}
Choose $b_X,b_Z>0$ with $b_Xr_X>\Lambda_X$, $b_Zr_Z>\Lambda_Z$ and
$b_0=1-b_X-b_Z>0$. The alternative uses $2C_D$ in both places.
For measurable $a$ with $|a|\le1$ form the operator
$\mathcal K:L^2(\mu_Z)\to L^2(\mu_X)$ with kernel
\[
 K(\mathbf x,\mathbf z)=\int_E a(\alpha)
       \e(\alpha F(\mathbf x,\mathbf z))\dd\nu(\alpha).
\]
Choosing $a$ to cancel the argument of the inner integral on
the left of \eqref{eq:trace-shell}, it suffices to bound the
operator norm of $\mathcal K$ uniformly in $a$.

Let $k\ge3$ be a fixed multiple of three. By the singular values,
$\|\mathcal K\|^{2k}\le\tr((\mathcal K\mathcal K^*)^k)$.
With indices cyclic modulo $k$, expansion of this trace gives
\begin{equation}\label{eq:cycle-integral}
 \|\mathcal K\|^{2k}
 \le\int_{E^{2k}}|\mathcal I(\boldsymbol\alpha)|
       \prod_{j=1}^{2k}\dd\nu(\alpha_j),
\end{equation}
where
\begin{align*}
 \mathcal I(\boldsymbol\alpha)
 &=\int \e(\Phi)\prod_{i=1}^k\dd\mu_X(\mathbf x_i)\dd\mu_Z(\mathbf z_i),\\
 \Phi&=\sum_{i=1}^k\bigl(\alpha_{2i-1}F(\mathbf x_i,\mathbf z_i)
                 -\alpha_{2i}F(\mathbf x_{i+1},\mathbf z_i)\bigr).
\end{align*}
We have used $|a|\le1$ after the expansion.

First fix all $\mathbf z_i$. The sum in the $\mathbf x_i$ factors,
and the phase in $\mathbf x_i$ has top part
$(\alpha_{2i-1}-\alpha_{2i-2})P(\mathbf x_i)$ and a remainder
of degree at most $d_X$. Fixing the $\mathbf x_i$ instead gives
the corresponding statement for $Q$. Thus, with $\alpha_0=\alpha_{2k}$,
\begin{align*}
 |\mathcal I|&\ll_k\prod_{i=1}^k U_{P,d_X}(\alpha_{2i-1}-\alpha_{2i-2}),\\
 |\mathcal I|&\ll_k\prod_{i=1}^k U_{Q,d_Z}(\alpha_{2i-1}-\alpha_{2i}).
\end{align*}
Both cutoffs in these expressions are the products of $\chi_0$.

For a third estimate, list the edges of the cycle in the order
of their frequencies $\alpha_1,\ldots,\alpha_{2k}$. Select edges
$1,4,7,\ldots,2k-2$. They are disjoint and no unselected edge
joins two of their endpoints. Fix every vertex outside these pairs.
The remaining integral factors over $2k/3$ pairs. Each pair has
phase
\[
 \pm\alpha_j F(\mathbf x,\mathbf z)+h_1(\mathbf x)+h_2(\mathbf z).
\]
Apply \eqref{eq:box-cs} to the pair, absorbing the two extra phases
in the functions of modulus one. For $G$ in \eqref{eq:box-form}
we have $G\ne0$ since $G(\mathbf x,\mathbf0,\mathbf z,\mathbf0)=M$.
By \eqref{eq:balanced-weyl} on $\mfr_R(B)$, the fourth root of
the normalized sum for $G$ is
$\ll(\log(2B))^{c_1} R^{-\delta}$ with
$\delta=r(G)/(4C_D)>0$. This gives
\[
 |\mathcal I|\ll_k(\log(2B))^{2kc_1/3}R^{-2k\delta/3}.
\]

Take the geometric mean of the three bounds with exponents
$b_X,b_Z,b_0$, respectively. In the product of the first two
bounds discard the factor involving $\alpha_1-\alpha_{2k}$ by
the trivial bound. Each other consecutive difference occurs once.
Keep $\alpha_1$ in $E$ and enlarge the domains of
$\alpha_2,\ldots,\alpha_{2k}$ to $\T$ in this nonnegative
majorant. Integrating successively from $\alpha_{2k}$ down to
$\alpha_2$ costs only a power of $\log(2B)$ by translation
invariance and Lemma~\ref{lem:trace-moment}. The remaining integral
costs $\nu(E)\ll R^2$. Consequently
\[
 \|\mathcal K\|^{2k}\ll_k
   (\log(2B))^{c_2(k)}R^{2-2kb_0\delta/3}.
\]
Choose $k>3/(b_0\delta)$ and take the $2k$-th root. This proves
\eqref{eq:trace-shell} with $\epsilon=b_0\delta/3-1/k$.
\end{proof}

\subsection{A common Fourier projection}
We give the transfer from \eqref{eq:trace-shell} to friable weights
in a form that also applies to other estimates of the same type.
Recall the notation $\mathcal U,f$ of Section~\ref{sec:mixed}
with a fixed $L\ge1$ and put
\[
 \lambda(m)=\frac B{H_B}\one_{\mathcal U}(m),\qquad
 f(\theta)=B^{-1}\sum_m\lambda(m)\e(m\theta).
\]
For $w$ supported inside $(-L,L)^n$ and any sequence $v$ on $\Z$
write
\[
 \mathcal S_v(\alpha)=B^{-n}\sum_{\mathbf m\in\Z^n}
 w(\mathbf m/B)\e(\alpha F(\mathbf m))\prod_{i=1}^n v(m_i).
\]
Thus $\mathcal S_\lambda(\alpha)=H_B^{-n}\mathcal E_w(\alpha;B,y)$.
The sparse weights can have large $L^2$ norm. We replace them
by one projection common to all the rationals in a given set of arcs.

\begin{lemma}\label{lem:projection}
Suppose that $r(F)>K_D$ and \eqref{eq:trace-shell} holds for
a partition and every fixed nonnegative smooth cutoff, with
$\epsilon,c$ independent of the cutoff. Then the
conclusions of Theorem~\ref{thm:trace} hold. If $r(F)>2C_D$,
this implication is independent of \cite{DW}.
\end{lemma}
\begin{proof}
Choose $p>2$ sufficiently close to two that
$6n(1/2-1/p)<\epsilon/2$, where $\epsilon$ is from
\eqref{eq:trace-shell}. We take $A$ sufficiently large for
\eqref{eq:linear-restriction} with this $p$. Set
\[
 \Omega_R=\bigcup_{q\le 2R}\bigcup_{a\bmod q}
 \{\theta:\|\theta-a/q\|_{\T}\le R^4/B\},\qquad
 \lambda_R(m)=B\int_{\Omega_R}f(\theta)\e(-m\theta)\dd\theta.
\]
Since $B\operatorname{meas}(\Omega_R)\ll R^6$, Parseval,
H\"older's inequality and \eqref{eq:linear-restriction} give
\begin{equation}\label{eq:projection-norm}
 B^{-1}\sum_{m\in\Z}|\lambda_R(m)|^2
 =B\int_{\Omega_R}|f(\theta)|^2\dd\theta
 \ll R^{6(1-2/p)} .
\end{equation}

On $\Mfr_{2R}(B)$ write $\alpha=a/q+\gamma/B^D$ with
$q\le2R$, $q|\gamma|\le2R$. For every $N>0$ we have
\begin{equation}\label{eq:projection-error}
 \mathcal S_\lambda(\alpha)=
 \mathcal S_{\lambda_R}(\alpha)+O_{N,F,w}(R^{-N}).
\end{equation}
Indeed the finite Fourier expansion of $\e(aF(\mathbf m)/q)$
has coefficients $c_{\mathbf b}$ with
$\sum_{\mathbf b\bmod q}|c_{\mathbf b}|\le q^{n/2}$ by Parseval.
Use the convention $\widehat W(\boldsymbol\xi)=
\int W(\mathbf u)\e(-\boldsymbol\xi\cdot\mathbf u)\dd\mathbf u$
and put $W_\gamma=w\e(\gamma F)$. For either $v=\lambda$ or
$v=\lambda_R$, Fourier inversion gives
\[
 \mathcal S_v(\alpha)=\sum_{\mathbf b\bmod q}c_{\mathbf b}
 \int_{\R^n}\widehat W_\gamma(\boldsymbol\xi)
 \prod_{i=1}^n f_v(b_i/q+\xi_i/B)\dd\boldsymbol\xi,
\]
where $f_\lambda=f$ and $f_{\lambda_R}=\one_{\Omega_R}f$.
For the projected weights, insert their defining integrals into
the finite sum. For each $\mathbf b$, Poisson summation gives
\begin{align*}
 B^{-n}\sum_{\mathbf m\in\Z^n} W_\gamma(\mathbf m/B)
 \e\bigl((\mathbf b/q-\boldsymbol\theta)\cdot\mathbf m\bigr)
 &=\sum_{\boldsymbol\ell\in\Z^n}
 \widehat W_\gamma\bigl(B(\boldsymbol\ell+\boldsymbol\theta-\mathbf b/q)\bigr).
\end{align*}
Unfolding with $\boldsymbol\xi=B(\boldsymbol\ell+
\boldsymbol\theta-\mathbf b/q)$ cancels the factor $B^n$ from
the $n$ projections. The interchange is absolutely convergent
by rapid decay and boundedness of $f$.
Both integrands agree for $\|\boldsymbol\xi\|_\infty\le R^4$.
Since $|f|\ll_L1$ and
$|\widehat W_\gamma(\boldsymbol\xi)|\ll_{j,F,w}
 R^j(1+\|\boldsymbol\xi\|_\infty)^{-j}$, the total difference is
$O_{j,F,w}(R^{9n/2-3j})$ for $j>n$. This proves
\eqref{eq:projection-error}.

Take $E=\Mfr_{2R}(B)\setminus\Mfr_R(B)$. Summing the arc
lengths gives $\nu(E)\le\sum_{q\le2R}4R\varphi(q)/q\le8R^2$. Choose $\chi_0$ equal to one on $[-L,L]$, insert the
product cutoffs, and separate $w$ by Fourier inversion.
Each added linear phase has modulus one. By \eqref{eq:trace-shell}
and \eqref{eq:projection-norm}, the integral of
$|\mathcal S_{\lambda_R}|$ over $E$ against $\nu$ is
$\ll_{F,w}(\log(2B))^c R^{-\epsilon/2}$, since the product of all
$n$ norms costs at most $O(R^{6n(1/2-1/p)})$.
For $R_0=(\log B)^{C'}$ choose $C'>2(c+1)/\epsilon$.
Sum these estimates and \eqref{eq:projection-error} with $N>3$
over $R=2^jR_0\le B^{D/2}$. At the last $R\asymp B^{D/2}$
we may take the entire remaining complement $\mfr_R(B)$,
which has $\nu$-measure $O(R^2)$ and $\Omega_R=\T$.
This proves
\begin{equation}\label{eq:trace-far}
 \int_{\mfr_{R_0}(B)}|\mathcal S_\lambda(\alpha)|\dd\nu(\alpha)=o(1).
\end{equation}

\emph{The remaining arcs.}
For clarity we give the local estimates needed when $y$ is as
small as a power of $\log B$. Put $\omega=(r(F)-K_D)/C_D$
(or $\omega=r(F)/C_D-2$ in the independent argument).
Fix $0<\lambda_*<\min(\omega/2,1/8)$ and
$0<\theta<\lambda_*/(8n)$.
Take $C>C'+1$ and increase $A$ so that $4/A<\theta$ and
$A>(8C+2)C(1)$, using the constant of \cite[Theorem~2.1]{DS}.
In the following calculation write $\mathcal P=q(1+|\gamma|)$ and
$\delta=\mathcal P^{-4}$ for $\alpha=a/q+\gamma/B^D$ with $(a,q)=1$.
We use $\mathcal P\le(\log B)^C$, which covers $\Mfr_{R_0}(B)$.
By Lemma~\ref{lem:variable-local}, uniformly for
$(\log B)^A\le y\le B$, we have $\Psi(LB,y)\ll_L H_B$ and
$\alpha(LB,y)\ge1-1/A-o(1)$, where $\alpha(LB,y)$ denotes
the saddle point.
Let $d_{q,\delta}$ and $f$ be as in
Section~\ref{sec:mixed}, with $\delta=\mathcal P^{-4}$. The Fourier
coefficients in the residue and real variables satisfy
\begin{equation}\label{eq:factor-L1}
 \sum_{b\bmod q}\int_\R
 |\widehat\phi(\delta\xi) f(b/q+\xi/B)|\dd\xi
 \ll \mathcal P^{8\theta}.
\end{equation}
For $|\xi|>\mathcal P^6$ use $|f|\ll_L1$ and
$|\widehat\phi(\delta\xi)|\ll(\delta|\xi|)^{-4}$.
The total contribution is $O_L(q\mathcal P^{16}\mathcal P^{-18})=O_L(\mathcal P^{-1})$.
For $|\xi|\le \mathcal P^6$ put $q'=q/(q,b)$, taking $q'=1$ if $b=0$.
The height $q'(1+L|\xi|)$ is at most $(\log(LB))^{8C+2}$ for
large $B$. In \cite[Theorem~2.1]{DS} use degree one, logarithmic
height exponent $8C+2$ and error parameter $\varepsilon=\theta/2$.
Apply (2.5) of the published version, numbered (2.6) on arXiv,
to the positive
half of $f$ and reflect for the negative half. The condition on
$y$ holds since $A>(8C+2)C(1)$, and
$2(1-\alpha(LB,y))+\varepsilon\le 2/A+\theta/2+o(1)<\theta$.
Thus
\[
 |f(b/q+\xi/B)|\ll (q'(1+|\xi|))^{-1+\theta}.
\]
When $b=0$ one may reflect the argument to make the
displacement nonnegative. There are at most $q'$ residues with
a given reduced denominator $q'$. Thus the sum in
\eqref{eq:factor-L1} is $O(1+\mathcal P^{6\theta}\sum_{q'\mid q}(q')^\theta)$,
which suffices by the divisor bound.

Define
\[
 C_F(q,a)=q^{-n}\sup_g|A_g(q,a)|,\qquad
 V_F(\gamma)=\sup_{\boldsymbol\xi\in\R^n}
 \left|\int_{\R^n}w(\mathbf u)
 \e(\gamma F(\mathbf u)+\boldsymbol\xi\cdot\mathbf u)\dd\mathbf u\right|,
\]
where $g$ has integral coefficients and leading form $F$. Then
\begin{equation}\label{eq:factor-local}
 \sum_{q\ge1} q^{\lambda_*}\sum_{a\bmod q}^{*} C_F(q,a)<\infty,
 \qquad
 \int_\R(1+|\gamma|)^{\lambda_*} V_F(\gamma)\dd\gamma<\infty .
\end{equation}
The star denotes reduced residues. For the first bound sum \eqref{eq:dw-series} dyadically or use
\eqref{eq:complete-bound} in the independent proof. For $|\gamma|\ge1$ and
$|\boldsymbol\xi|\ll_{F,w}|\gamma|$ the second follows from
\eqref{eq:dw-real} or \eqref{eq:osc-bound} applied to $F+\gamma^{-1}\boldsymbol\xi\cdot\mathbf u$.
For $|\boldsymbol\xi|$ larger than a sufficiently large fixed
multiple of $|\gamma|$, integration by parts gives
$O_{F,w,M}((1+|\boldsymbol\xi|)^{-M})$ for every $M>0$.
For $|\gamma|<1$ the trivial bound suffices.

As in Section~\ref{sec:mixed}, smoothing the original coordinates
at width $\delta$ costs $O(\mathcal P^{-3})$. Expand each $d_{q,\delta}$
by Fourier inversion. The residue characters add a linear
polynomial to $aF$ modulo $q$, which can be absorbed in $ag$
since $(a,q)=1$. The real characters are covered by $V_F$.
Consequently \eqref{eq:factor-L1} and $8n\theta<\lambda_*$ give
\begin{equation}\label{eq:factor-short}
 |\mathcal S_\lambda(a/q+\gamma/B^D)|
 \ll \mathcal P^{\lambda_*} C_F(q,a)V_F(\gamma)+\mathcal P^{-3}.
\end{equation}
This bound has a summable tail on $\mathcal P>T$ tending to zero as
$T\to\infty$, by \eqref{eq:factor-local}.
Together with \eqref{eq:trace-far} this proves
\eqref{eq:mixed-minor} uniformly in $y$.

For each $s\in[1-1/A,1]$ take $y=(\log B)^{1/(1-s)}$ if $s<1$
and $y=B$ if $s=1$. The fixed-arc limits of
Lemma~\ref{lem:variable-local} in \eqref{eq:factor-short} give
\[
 |A_{F,s}(q,a)I_{F,w,s}(\gamma)|
 \ll \mathcal P^{\lambda_*}C_F(q,a)V_F(\gamma)+\mathcal P^{-3}
\]
with a constant uniform in $s$. Take $\gamma=0$ and a nonzero
nonnegative weight for which $I_{F,w,s}(0)$ is bounded away from
zero. This gives the first bound in \eqref{eq:auto-local}.
Taking $q=1$ gives the second. Finally, along any sequence for
which $\sigma_B\to s$, use the fixed-arc limits, absolute
convergence and \eqref{eq:mixed-minor} as in the proof of
Theorem~\ref{thm:mixed}. The unit modulus of $\e(-t\alpha)$
makes the error uniform in $t$. Lemma~\ref{lem:auto} gives the
sharp ball and permits replacing $s$ by $\sigma_B$. Compactness
gives uniformity in $y$. For $y=B^\eta$ with $\eta_1\le\eta\le1$
use $\sigma_B\to1$ and $H_B/B=\rho(1/\eta)+o(1)$ uniformly.
\end{proof}

\begin{proof}[Proof of Theorem~\ref{thm:trace}]
Restriction to a linear subspace cannot increase the rank.
Indeed the intersection of the critical cone with the subspace is
contained in the critical locus of the restriction and has
codimension there at most the original rank, by the dimension
theorem. Thus $r(F)\ge r_X>K_D$ (respectively $r(F)>2C_D$).
Apply Lemmas~\ref{lem:trace-shell} and \ref{lem:projection}.
\end{proof}

\section{A general rank bound and a family at the conjectured rank}
\label{sec:cycles}

\begin{theorem}[General forms]\label{thm:entire}
Let $D\ge3$ and suppose that
\begin{equation}\label{eq:large-rank}
 r(F)>3K_D+4D2^{D-1}=(2D+6)2^D-12.
\end{equation}
For all sufficiently large fixed $A$, formula \eqref{eq:mixed-main}
holds uniformly for $(\log B)^A\le y\le B$ and every $t\in\Z$,
also for fixed smooth compactly supported weights.
In particular \eqref{eq:trace-fixed} holds. The same conclusions
follow independently of \cite{DW} if $r(F)>14C_D$.
\end{theorem}

We use Theorem~\ref{thm:trace} if the two restrictions have
sufficient rank. The other case requires a bound in terms of
the mixed part $M$ alone. For $k\ge2$ put
\begin{equation}\label{eq:cycle-form}
 G_k=\sum_{i=1}^k
  \bigl(F(\mathbf x_i,\mathbf z_i)-F(\mathbf x_{i+1},\mathbf z_i)\bigr),
 \qquad \mathbf x_{k+1}=\mathbf x_1 .
\end{equation}
Here the blocks have sizes $l$ and $n-l$. The pure parts telescope
out of $G_k$, so $F$ may be replaced by $M$ in this definition.
The form $G_2$ is \eqref{eq:box-form}.

\subsection{Rank of a cycle}
The next lemma uses the gradients of $M$ on a single pair of
blocks. We give details of the dimension argument, since the
two gradients on adjacent edges of a cycle are constrained.

\begin{lemma}\label{lem:cycle-geometry}
For every $k\ge2$,
\begin{equation}\label{eq:cycle-geometry}
 r(G_k)\ \ge\ \frac{2(k-1)}{3}\,r(M).
\end{equation}
\end{lemma}
\begin{proof}
Write $X=\C^l$, $Z=\C^{n-l}$, and denote their duals by
$X^\vee,Z^\vee$. Define maps on $X\times Z$ by
\[
 f(x,z)=(x,M_x(x,z))\in X\times X^\vee,\qquad
 g(x,z)=(z,M_z(x,z))\in Z\times Z^\vee,
\]
where the subscripts denote partial gradients.
On the two target spaces use the alternating forms
$\omega_X=\sum_i\mathrm dx_i\wedge\mathrm dp_i$ and
$\omega_Z=\sum_j\mathrm dz_j\wedge\mathrm dq_j$,
where $p_i,q_j$ are the dual coordinates. Equality of the
mixed partial derivatives gives
\begin{equation}\label{eq:cycle-sympl}
 f^*\omega_X+g^*\omega_Z=0.
\end{equation}

\emph{A bound for one edge.}
Let $W\subset X\times Z$ be any irreducible closed cone. Put
$A=\overline{f(W)}$, $B'=\overline{g(W)}$, taking Zariski
closures, and set
\[
 e=\dim W,\quad a=\dim A,\quad b=\dim B',\quad
 u=e-a,\qquad v=e-b.
\]
We claim
\begin{equation}\label{eq:edge-dim}
 u+v\le n-\tfrac23 r(M).
\end{equation}
At a general smooth point of $W$, both projections to $A,B'$
are submersions onto their smooth loci, by generic smoothness
over $\C$. Thus the generic ranks of the two alternating forms
on the respective image varieties coincide, by
\eqref{eq:cycle-sympl}. Denote this common rank by $h$.
On an $a$-dimensional subspace of a symplectic space of
dimension $2l$ the radical has dimension at most $2l-a$.
Consequently $2a-h\le2l$ and $2b-h\le2(n-l)$.
Write $\Delta=a+b-e-h$. We obtain
\begin{equation}\label{eq:edge-delta}
 \Delta\le n-e,\qquad \Delta=e-u-v-h\le e-u-v,
 \qquad 2\Delta\le n-u-v .
\end{equation}

Consider triples $(w,w_1,w_2)\in W^3$ such that
$f(w)=f(w_1)$ and $g(w)=g(w_2)$. At a general diagonal triple
these equations define a smooth variety of dimension $e+u+v$.
Indeed locally one can take $a$ coordinates on $A$ and $b$
on $B'$ and differentiate in $w_1$ and $w_2$ separately.
The diagonal is irreducible and its general point is smooth
in the triple variety. Thus a unique component $T$ contains the
diagonal, and $\dim T=e+u+v$. Simultaneous scaling preserves
the equalities, with weights $1,D-1$ on the two entries of each
map. Uniqueness makes $T$ a cone. On $T$ define
\[
 \Phi(w,w_1,w_2)=(f(w_2),g(w_1)),\qquad
 Y=\overline{\Phi(T)}\subset A\times B'.
\]
The pullback of $\omega_X+\omega_Z$ by $\Phi$ vanishes.
Indeed, write $\pi,\pi_1,\pi_2$ for the three projections
from $T$ to $W$. By \eqref{eq:cycle-sympl} and the defining
equalities on $T$ we have, on a dense smooth open set,
\begin{align*}
 \Phi^*(\omega_X+\omega_Z)
 &=\pi_2^*f^*\omega_X+\pi_1^*g^*\omega_Z\\
 &=-\pi_2^*g^*\omega_Z-\pi_1^*f^*\omega_X
   =-\pi^*(g^*\omega_Z+f^*\omega_X)=0.
\end{align*}
Both projections of $Y$ are dominant because $T$ contains the
diagonal. At a general point of $Y$ the form on the tangent
space of $A\times B'$ has rank $2h$, and the tangent space of
$Y$ is isotropic by generic smoothness of $T\to Y$ on a dense
open set. The radical has dimension $a+b-2h$, and an isotropic
subspace of the symplectic quotient has dimension at most $h$.
Thus
\[
 \dim Y\le a+b-h=e+\Delta .
\]

The map $(f,g)$ embeds $W$ as a closed graph $\Gamma$
since its coordinates include $x,z$. Every point of $\Gamma$
is attained by $\Phi$ on the diagonal. Each of these fibres
has dimension at least $\dim T-\dim Y\ge u+v-\Delta$, even at
a singular point of $Y$. Indeed compose $\Phi$ with a finite
Noether normalization $Y\to\C^{\dim Y}$. Each fibre of the
composite is cut out on $T$ by $\dim Y$ equations and is a
finite disjoint union of closed fibres of $\Phi$. The height
theorem gives the bound on each nonempty component. Hence
\[
 \dim\Phi^{-1}(\Gamma)\ge e+u+v-\Delta.
\]
This preimage is a closed cone. Imposing $w=0$ lowers its
dimension by at most $e$, since $e$ general homogeneous linear
equations in $w$ cut the cone $W$ down to its vertex.
At $w=0$ we have $w_1=(0,z')$ and $w_2=(x',0)$.
Since $M(x,0)=M(0,z)=0$, the condition
$(f(w_2),g(w_1))\in\Gamma$ implies
\[
 M_x(x',z')=M_x(x',0)=0,\qquad
 M_z(x',z')=M_z(0,z')=0.
\]
The pair $(x',z')$ determines the whole triple.
It follows that $n-r(M)\ge u+v-\Delta$.
Together with \eqref{eq:edge-delta} this proves \eqref{eq:edge-dim}.

\emph{Traversal of the cycle.}
Take any irreducible component $V$ of $\Sigma_{G_k}$ and label the
$2k$ edge pairs $w_j$ in cyclic order as
$(x_1,z_1),(x_2,z_1),(x_2,z_2),\ldots,(x_1,z_k)$.
Let $W_j$ be the closure of the projection of $V$ to $w_j$.
These are irreducible cones. Write $e_j,u_j,v_j$ for the dimensions
just defined for $W_j$. The equations for $\Sigma_{G_k}$ say that
consecutive edges have equal $f$ at an $X$ vertex and equal $g$
at a $Z$ vertex. Start with $w_1$ and traverse the cycle in one
direction. After $w_1$, adjoining $w_j$ costs at most $u_j$
dimensions if its $f$-value is known and at most $v_j$ if its
$g$-value is known. To see this, work at a generic point of $V$.
Its projection is generic in $W_j$, so the transcendence degree
of $w_j$ over its $f$-value is $u_j$, and conditioning on the
earlier edges can only decrease it. The same holds for $g$.
Stop at $w_{2k-1}$. The last edge $w_{2k}=(x_1,z_k)$ is
determined by $w_1$ and $w_{2k-1}$, so it costs no further
dimensions. Now start at $w_{2k}$ and proceed in reverse order
down to $w_2$, omitting the determined edge $w_1$. Each interior
edge $w_j$ with $2\le j\le2k-1$ is entered from opposite vertices
in the two traversals. Averaging and applying \eqref{eq:edge-dim}
gives
\[
 \dim V\le\frac{e_1+e_{2k}}2+\frac12\sum_{j=2}^{2k-1}(u_j+v_j)
 \le n+(k-1)\bigl(n-\tfrac23 r(M)\bigr).
\]
The ambient dimension is $kn$, proving \eqref{eq:cycle-geometry}.
\end{proof}

\subsection{A criterion in terms of the mixed part}

\begin{proposition}\label{prop:cycle-mixed}
If some partition has $r(M)>3K_D$, the conclusions of
Theorem~\ref{thm:trace} hold. The same follows independently of
\cite{DW} for $r(M)>6C_D$.
\end{proposition}
\begin{proof}
Write $J=K_D$, or $J=2C_D$ for the independent argument.
Choose a fixed integer $k>r(M)/(r(M)-3J)$. Then
$(k-1)r(M)>3kJ$, so Lemma~\ref{lem:cycle-geometry}
gives $r(G_k)>2kJ$. We have $r(G_k)\le2kr(F)$,
since the common zero set of the $2k$ individual gradients
in \eqref{eq:cycle-form} lies in $\Sigma_{G_k}$ and all these
cones contain the origin. Thus $r(F)>J$.

For a single frequency $\alpha$, the operator with kernel
$\e(\alpha F(\mathbf x,\mathbf z))$ between the spaces in
Lemma~\ref{lem:trace-shell} has norm at most
\[
 V(\alpha)^{1/(2k)},\qquad
 V(\alpha)=\int\e(\alpha G_k)
 \prod_{i=1}^k\dd\mu_X(\mathbf x_i)\dd\mu_Z(\mathbf z_i)\ge0 .
\]
Indeed this is the $2k$-th root of the trace of the $k$-th
power of the product of the operator with its adjoint. Choose $b<1/(2k)$
with $b r(G_k)>J$. Lemma~\ref{lem:trace-moment} with $d=1$
gives $\int_\T V^b\dd\nu\ll(\log(2B))^c$. On $\mfr_R(B)$,
\eqref{eq:balanced-weyl} gives
$V\ll(\log(2B))^{c'}R^{-r(G_k)/C_D}$.
Apply this bound to the power $1/(2k)-b$ and integrate the
remaining power $b$. This proves \eqref{eq:trace-shell}.
Lemma~\ref{lem:projection} now applies.
\end{proof}

\begin{proof}[Proof of Theorem~\ref{thm:entire}]
Put $J=K_D$, $L=D2^{D-1}$. For the independent proof use
$J=L=2C_D$. In either case the hypothesis is $r(F)>3J+4L$.
If $F$ has only pure powers, the number of nonzero coefficients
equals $r(F)$. Apply Theorem~\ref{thm:polylog} or
Theorem~\ref{thm:split} with the inactive variables in the
second block. Indeed $m_D\le D(D+1)<3J+4L$.
For smooth weights follow the proof of
Corollary~\ref{cor:weighted-minor-products} in the active
coordinates. Each inactive coordinate contributes $O_{L'}(H_B)$
on a fixed box of side $L'B$. Integrate the anchored rectangle
sums against the mixed derivative of the weight, using the
same uniform majorant as in that corollary. The fixed-arc limit
and absolute convergence follow as in Theorem~\ref{thm:split},
since the inactive coordinates contribute bounded masses after
normalization.

Otherwise choose two distinct coordinates in the same monomial
and order the variables with these coordinates first and last.
Grow the initial block $X$ until $r_X\ge2L$ for the first time.
Adding one coordinate increases rank by at most two by
Lemma~\ref{lem:rank-drop}. Deleting the last coordinate leaves
rank at least $r(F)-2>2L$. Thus the resulting partition satisfies
\[
 2L\le r_X\le2L+1,\qquad M\ne0.
\]
If $r(M)>3J$ use Proposition~\ref{prop:cycle-mixed}. Otherwise,
intersecting the three critical cones of $P,Q,M$ gives
$r(F)\le r_X+r_Z+r(M)$ by the dimension theorem. Hence
$r_Z\ge4L+1-r_X$. Both ranks are at least $2L$ and one
is strictly larger. This gives $L/r_X+L/r_Z<1$, so
Theorem~\ref{thm:trace} proves the result.
\end{proof}

\subsection{A family at the rank of density-one friability}

\begin{theorem}\label{thm:linear-block}
Let
\begin{equation}\label{eq:linear-block}
 F(\mathbf x,\mathbf z)=P(\mathbf x)+\mathbf x\cdot
 \mathbf A(\mathbf z)+Q(\mathbf z),
 \qquad \mathbf x\in\Z^s,\quad \mathbf z\in\Z^m ,
\end{equation}
where $P,Q$ are integral forms of degree $D$ (possibly zero) and
the entries of $\mathbf A$ are integral forms of degree $D-1$.
Put
\[
 H(\mathbf x,\mathbf z,\mathbf z')=
 \mathbf x\cdot(\mathbf A(\mathbf z)-\mathbf A(\mathbf z')).
\]
If $r(H)>2K_D$, then \eqref{eq:trace-fixed} holds. Moreover, for
all sufficiently large fixed $A$, formula \eqref{eq:mixed-main}
holds uniformly for $(\log B)^A\le y\le B$ and $t\in\Z$.
Both assertions also hold with a fixed smooth compactly supported
weight. In particular these conclusions hold if $m=s>K_D$ and the entries of $\mathbf A$ have no
common nonzero complex zero. In this case $r(H)=2s$ and,
when $P=0$, $r(F)=s$.
\end{theorem}
\begin{proof}
We first compare the ranks in this theorem and in
Theorem~\ref{thm:h5-pencil}. Let $J(z)$ denote the $s\times m$
Jacobian of $\mathbf A$ at $z$, and put
\[
 c=\operatorname{codim}_{\C^s\times\C^m}
       \{(u,z):J(z)^{\mathsf T}u=0\}.
\]
We claim that
\begin{equation*}
                    \tfrac12 r(H)\le c\le r(F).
\end{equation*}
For fixed $z$, the $z$ derivatives of $F$ impose
$J(z)^{\mathsf T}x=-\nabla Q(z)$. The solution set is empty or
a translate of the kernel. Stratifying by the rank of $J(z)$
therefore gives $c\le r(F)$.

For the other inequality choose a nonempty irreducible locally closed
stratum $W$ of dimension $b$ on which $J$ has constant rank $j$ and
$c=m-b+j$. Such a stratum exists since the fibres over the rank-$j$
locus have dimension $s-j$. Put $Y=\overline{\mathbf A(W)}$ and
$h=\dim Y$. Over $\C$, generic smoothness allows us to shrink $W$
to a dense smooth open subset on which $y=\mathbf A(z)$ is smooth
in $Y$ and
\[
 d(\mathbf A|_W)_z(T_zW)=T_yY .
\]
The pairs $z,z'\in W$ with $\mathbf A(z)=\mathbf A(z')$ have
dimension at least $2b-h$, by the generic fibre dimension theorem.
For each such pair the two Jacobian images both contain $T_yY$,
so their sum has dimension at most $2j-h$. Hence
\[
 \dim\bigl(\ker J(z)^{\mathsf T}\cap\ker J(z')^{\mathsf T}\bigr)
 \ge s-2j+h.
\]
Every $x$ in this intersection gives a critical point $(x,z,z')$
of $H$. It follows that
$\dim\Sigma_H\ge (2b-h)+(s-2j+h)=s+2b-2j$, proving $r(H)\le2c$.

Now $c>K_D$ is precisely \eqref{eq:h5-inc} for this family.
Together with $r(F)>K_D$ it gives the full range by
Theorem~\ref{thm:h5-pencil}, proved independently in
Section~\ref{sec:newminor}. We give a direct proof for fixed powers
as well, since its fractional moment argument will also be used in
Proposition~\ref{prop:marginal}.

All friability indicators are bounded by one. We establish the
absolute minor-arc estimate with normalization $B^{-n}$, where
$n=s+m$. For a given smooth weight, separate the two blocks by
Fourier inversion after inserting compact cutoffs. The additional
linear phases and $\e(\alpha P),\e(\alpha Q)$ are absorbed in
the separate bounded functions of the two blocks.

Take a nonnegative smooth cutoff $\chi$ on $\R^s$ with
$\widehat\chi\ge0$ which is at least one on the required box.
A sufficiently dilated and scaled autocorrelation of a nonzero
nonnegative smooth bump suffices. Let $\psi$ be a nonnegative
smooth cutoff on $\R^m$ equal to one on the required box.
For bounded functions $|f|,|g|\le1$ supported in the indicated
scaled boxes, Cauchy--Schwarz in $\mathbf x$ gives
\begin{align*}
 &\left|B^{-n}\sum_{\mathbf x,\mathbf z}f(\mathbf x)g(\mathbf z)
         \e(\alpha\mathbf x\cdot\mathbf A(\mathbf z))\right|^2\\
 &\quad\ll B^{-s}\sum_{\mathbf x}\chi(\mathbf x/B)
  \left|B^{-m}\sum_{\mathbf z}g(\mathbf z)
         \e(\alpha\mathbf x\cdot\mathbf A(\mathbf z))\right|^2.
\end{align*}
For each pair $\mathbf z,\mathbf z'$ the kernel after expansion
is nonnegative. In fact with
$\boldsymbol\theta=\alpha(\mathbf A(\mathbf z)-\mathbf A(\mathbf z'))$
it equals
\[
 B^{-s}\sum_{\mathbf x}\chi(\mathbf x/B)
       \e(\mathbf x\cdot\boldsymbol\theta)
 =\sum_{\mathbf h\in\Z^s}\widehat\chi(B(\mathbf h-\boldsymbol\theta))
 \ge0 .
\]
We can therefore bound the right side by a constant times
$V_H=B^{-s-2m}S_{H,W}(\alpha;B)$ with
$W=\chi\otimes\psi\otimes\psi$. In particular $V_H\ge0$.
Integration over the Fourier parameters of the original weight
costs only its Fourier $L^1$ norm, giving the majorant
$O_w(V_H^{1/2})$ for the normalized sum.

On $\mfr_{B^{1/2}}(B)$ apply \eqref{eq:fractional-minor} to $H$
with $b=1/2$ and the loss parameter there smaller than
$(r(H)/2-K_D)/(2C_D)$. On the remaining arcs of height at most
$B^{1/2}$, \eqref{eq:major-approx} gives
\[
 V_H^{1/2}\le
 \bigl(q^{-s-2m}|A_H(q,a)|\,|I_{H,W}(\gamma)|\bigr)^{1/2}
 +O_j(B^{-j/4})
\]
for every sufficiently large $j$. Their total $\nu$-measure
is $O(B)$, where $\dd\nu=B^D\dd\alpha$. The tails of the first
term tend to zero by \eqref{eq:fractional-series} and
\eqref{eq:fractional-real}. This proves \eqref{eq:minor-hyp}
uniformly for the present family of coordinate indicators. Apply
Theorem~\ref{thm:conditional} and Corollary~\ref{cor:conditional-ball}.
For uniformity in $\eta$ take a finite mesh in $[\eta_1,1]$,
use monotonicity of the counts for nonnegative weights and continuity
of $\rho(1/\eta)$, then let the mesh size tend to zero.
The endpoint $\eta=1$ follows from Theorem~\ref{thm:dense}.
The leading coefficients are bounded uniformly in $t$.
Decomposing general weights into linear combinations of nonnegative
smooth weights finishes the analytic argument.

Suppose now $m=s$ and $\mathbf A^{-1}(0)=\{0\}$ over $\C$.
The morphism $\mathbf A:\C^s\to\C^s$ is finite. Indeed, by the
homogeneous Nullstellensatz its entries generate an ideal containing
all monomials of sufficiently high degree, so induction on degree
makes the polynomial ring a finite module over the ring they generate.
Let $V_j$ be the locus where the Jacobian of $\mathbf A$ has rank
at most $j$. Each component of $V_j$ has dimension at most $j$,
since the restriction of a finite morphism preserves dimension
and over $\C$ the generic differential rank equals the dimension
of the image. At a critical point of $H$ we have
$\mathbf A(\mathbf z)=\mathbf A(\mathbf z')$.
Consider first the closed correspondence
\[
 C_j=\{(\mathbf z,\mathbf z')\in V_j\times V_j:
       \mathbf A(\mathbf z)=\mathbf A(\mathbf z')\}.
\]
Its projection to $V_j$ in the first coordinate is finite, being a
closed restriction of the base change of the finite map $\mathbf A$
along $\mathbf A|_{V_j}$. Thus $\dim C_j\le\dim V_j\le j$.
The stratum on which the larger Jacobian rank equals $j$ lies in
$C_j$. Over each such pair, $\mathbf x$ annihilates both Jacobians
on the left, leaving at most $s-j$ dimensions.
Thus $\dim\Sigma_H\le s$, with equality on $\mathbf z=\mathbf z'=0$.
This proves $r(H)=2s$. For $P=0$, the $\mathbf x$ derivatives
force $\mathbf z=0$, where all remaining derivatives vanish since
$D\ge3$. Hence $r(F)=s$.
\end{proof}

For instance, both \eqref{eq:mixed-main} and \eqref{eq:trace-fixed} hold for
\[
 F(\mathbf x,\mathbf z)=\sum_{i=1}^s x_i z_i^{D-1}+Q(\mathbf z),
 \qquad s=K_D+1,
\]
with arbitrary integral $Q$ homogeneous of degree $D$.
This family has $2s$ coordinates and rank exactly $s$.

\section{The logarithmic boundary and accumulating families}\label{sec:log-boundary}

\begin{proposition}[Density and coverage at the logarithmic boundary]
\label{prop:log-density}
If $y=(\log B)^{1+o(1)}$ and $y\to\infty$, then
\begin{equation}\label{eq:log-scale-zero}
\Psi(B,y)=B^{o(1)},\qquad
\frac{\Psi(B,y)^n}{B^D}=B^{-D+o(1)}\longrightarrow0
\end{equation}
for fixed $n,D$. More precisely, for fixed $c>0$,
\begin{equation}\label{eq:log-Psi}
\log\Psi(B,c\log B)
=\bigl(\kappa(c)+o(1)\bigr)\frac{\log B}{\log\log B},
\quad
\kappa(c)=(1+c)\log(1+c)-c\log c.
\end{equation}
For fixed $A>1$ and $y=(\log B)^A$, a necessary condition at the level of powers
of $B$ for representing a positive proportion of targets in an
interval of length comparable to $B^D$ is
\begin{equation}\label{eq:coverage-barrier}
n(1-1/A)\ge D.
\end{equation}
\end{proposition}
\begin{proof}
For every fixed $\varepsilon>0$, eventually
$y\le(\log B)^{1+\varepsilon}$. Monotonicity and
\eqref{eq:polylog-size} give
$\limsup\log\Psi(B,y)/\log B\le\varepsilon/(1+\varepsilon)$.
Letting $\varepsilon\downarrow0$ proves \eqref{eq:log-scale-zero}.
For \eqref{eq:log-Psi} use \cite[Theorem~1.4, (1.15)]{HT},
\[
 \log\Psi(x,y)=Z\left(1+O\left(\frac1{\log y}
                              +\frac1{\log\log x}\right)\right),
\]
where
\[
Z=\frac{\log x}{\log y}\log\left(1+\frac{y}{\log x}\right)
+\frac{y}{\log y}\log\left(1+\frac{\log x}{y}\right).
\]
At $x=B$ and $y=c\log B$, we have
\[
 Z=\frac{\log B}{\log(c\log B)}
    \bigl(\log(1+c)+c\log(1+1/c)\bigr).
\]
The relative error is $O_c(1/\log\log B)$ and the expression in
parentheses equals $\kappa(c)$, with $\kappa(1)=\log4$.
Finally, the number of represented targets is at most the number
of admissible vectors, which is at most $(2\Psi(B,y))^n$.
If $n(1-1/A)<D$, this is $o(B^D)$ and proves
\eqref{eq:coverage-barrier}. Equality is not decided by this argument.
\end{proof}

The obstruction at a prescribed target can be stronger than the
coverage bound, even for forms of full rank.

\begin{proposition}[Paired-coordinate obstruction]\label{prop:paired-obstruction}
Let $D\ge3$ and let $s\ge1$ be an integer.
For $n=2s$, set
\[
F_0(\mathbf x)=\sum_{j=1}^s(x_{2j-1}^D-x_{2j}^D).
\]
Then $r(F_0)=n$ and
\begin{equation}\label{eq:paired-zero}
N_0(F_0,y,B)\ge\Psi(B/\sqrt n,y)^s.
\end{equation}
If $n>2D$ and $1<A<n/(n-2D)$, then
\[
\frac{N_0(F_0,(\log B)^A,B)}{\Psi(B,(\log B)^A)^n/B^D}
\longrightarrow\infty.
\]
For $n=2s+1$, set
\[
F_1(\mathbf x)=\sum_{j=1}^s(x_{2j-1}^D-x_{2j}^D)+x_n^D.
\]
Again $r(F_1)=n$. For $n+1>2D$ and
\begin{equation}\label{eq:paired-nonzero-range}
1<A<\frac{n+1}{n+1-2D},
\end{equation}
the analogous ratio at $t=1$ tends to infinity, even when the count
is restricted to primitive vectors with all coordinates nonzero.
A vector is primitive if $\gcd(x_1,\ldots,x_n)=1$.
Both forms have nonsingular integral $p$-adic points at the stated
target for every prime and nonzero nonsingular real zeros.
\end{proposition}
\begin{proof}
The gradients of these diagonal forms vanish only at the origin,
which proves the rank assertions. For $F_0$, every vector
$(m_1,m_1,\ldots,m_s,m_s)$ with positive $y$-friable
$m_j\le B/\sqrt n$ lies in the ball and has value zero.
Writing $\sigma=1-1/A$, Lemma~\ref{lem:polylog-fixedq} gives
a lower bound $B^{s\sigma+o(1)}$, whereas the proposed scale is
$B^{2s\sigma-D+o(1)}$. Their ratio tends to infinity if
$s\sigma<D$, equivalently $A<n/(n-2D)$.

For $F_1$ use the vectors
$(m_1,m_1,\ldots,m_s,m_s,1)$ with
$m_j\le B/\sqrt{2n}$. They lie in the ball for $B\ge2$,
are primitive, and have value one. Their number is at least
$\Psi(B/\sqrt{2n},y)^s=B^{s\sigma+o(1)}$.
Comparison with $B^{(2s+1)\sigma-D+o(1)}$ gives the exponent
$D-(s+1)\sigma>0$ precisely in \eqref{eq:paired-nonzero-range}.
The all-ones vector is an integral solution at the stated target
for both forms and has nonzero gradient over every $\Q_p$.
For $F_0$ it is also a nonzero real zero. For $F_1$, take the
first pair to be $(1,2^{1/D})$ and all remaining coordinates
equal to one. This gives a nonzero regular real zero.
\end{proof}

For $D=5$, the split form in $20$ variables exceeds the predicted
scale for every $1<A<2$. The primitive family at target $1$ in $21$
variables does so for $1<A<11/6$. Both examples meet the variable
condition of Theorem~\ref{thm:polylog}. In particular, at $A=5/3$
we have $\sigma=2/5$ and $n\sigma>6$ in both cases. The weighted
double series then converges absolutely and the scale grows, yet
the families above alone have size $B^{4+o(1)}$, compared with
$B^{3+o(1)}$ and $B^{17/5+o(1)}$, respectively. Thus the local
convergence condition does not suffice for \eqref{eq:polylog-main}.
The same constructions satisfy the general rank condition
\eqref{eq:main-rank} for all sufficiently large $n$.

\begin{proposition}[An explicit primitive family at $y\asymp\log B$]
\label{prop:log-family}
Let $F_1$ and $n=2s+1$ be as above. Let $P_1(y,B)$ count only
the solutions $(m_1,m_1,\ldots,m_s,m_s,1)$ with positive
$y$-friable $m_j$ and Euclidean norm at most $B$.
If $y=(\log B)^{1+o(1)}$ and $y\to\infty$, then
\begin{equation}\label{eq:log-family}
P_1(y,B)\sim\Psi(B,y)^s.
\end{equation}
In particular, for $y=c\log B$ with fixed $c>0$,
\[
\log P_1(c\log B,B)
=\bigl(s\kappa(c)+o(1)\bigr)\frac{\log B}{\log\log B}.
\]
\end{proposition}
\begin{proof}
The saddle-point estimate \cite[Theorem~2(i)]{HT86} gives
$\alpha(B,y)\to0$ in this range. The fixed-scale ratio in
\cite[Theorem~3]{HT86} therefore implies
$\Psi(c'B,y)/\Psi(B,y)\to1$ for every fixed $c'>0$.
For $0<c'<1$ use the theorem at $x=c'B$ with multiplier $1/c'$
and invert the ratio, since $\alpha(c'B,y)\to0$ as well.
The bounds
\[
\Psi(B/\sqrt{2n},y)^s\le P_1(y,B)\le\Psi(B,y)^s
\]
prove \eqref{eq:log-family}. Apply \eqref{eq:log-Psi} for the
last assertion.
\end{proof}

Proposition~\ref{prop:log-family} counts a particular subfamily
of the solutions of $F_1=1$. In view of \eqref{eq:log-scale-zero},
even this subfamily rules out an asymptotic on the scale
$\Psi(B,y)^n/B^D$ with a bounded
coefficient at the logarithmic boundary. Mere existence for all
sufficiently large $B$ gives little information here. Any fixed
integral solution with nonzero coordinates becomes $y(B)$-friable
once $y(B)$ exceeds the largest prime factor of their product.

\section{Averaged levels and the remaining general-form problem}\label{sec:outlook}

\begin{proposition}[Averaging over the target]\label{prop:averaged}
For every nonzero homogeneous form $F$, every fixed $u\ge1$, and
fixed real $a<b$,
\begin{align}
\sum_{aB^D<t\le bB^D}N_t(F,B^{1/u},B)
={}&\rho(u)^nB^n
\vol\{\mathbf z:\|\mathbf z\|_2\le1,\ a<F(\mathbf z)\le b\}\notag\\
&+o_{F,u,a,b}(B^n).\label{eq:averaged}
\end{align}
No rank condition is needed.
\end{proposition}
\begin{proof}
The left side counts the scaled signed friable vectors in the indicated
region. The one-dimensional Dickman limit and tensor products give
weak convergence on $[-1,1]^n$ of their counting measures,
normalized by $B^{-n}$, to $\rho(u)^n\dd\mathbf z$. The boundary is contained in the unit sphere
and the two polynomial level sets $F=a$ and $F=b$, all of which have
Lebesgue measure zero. This proves \eqref{eq:averaged}.
\end{proof}

The scale $B^n$ differs from the individual-level scale $B^{n-D}$.
For fixed $A>1$, $\sigma=1-1/A$, and real $a<b$, tensor convergence
from Lemma~\ref{lem:polylog-fixedq} also gives, without a rank assumption,
\begin{align}\label{eq:polylog-averaged}
\sum_{aB^D<t\le bB^D}N_t(F,(\log B)^A,B)
={}&\Psi(B,(\log B)^A)^n\sigma^n
\int_{\substack{\|\mathbf z\|_2\le1\\a<F(\mathbf z)\le b}}
\prod_j|z_j|^{\sigma-1}\dd\mathbf z\notag\\
&+o_{F,A,a,b}\bigl(\Psi(B,(\log B)^A)^n\bigr).
\end{align}
The limiting measure is absolutely continuous with respect to Lebesgue
measure, so the sphere and the nonconstant polynomial level sets have
measure zero. As in \eqref{eq:averaged}, this averaged formula does not
identify the number of solutions at an individual target.

Theorem~\ref{thm:dense} gives an error of order at most
$(1-\eta+1/\log B)B^{n-D}$ when $y=B^\eta$. For fixed
$\eta<1$ this does not identify the Dickman factor.
The following conjecture retains the rank threshold and
the uniformity in the target of Theorem~\ref{thm:dense}.

\begin{conjecture}[Fixed powers and all integer levels]\label{conj:fixed}
Suppose $D\ge3$ and $r(F)>K_D$. For every fixed $0<\eta<1$
one has, uniformly for $t\in\Z$,
\begin{equation}\label{eq:conjecture}
 N_t(F,B^\eta,B)=\rho(1/\eta)^n\Sf_F(t)J_F(t/B^D)B^{n-D}
                +o_{F,\eta}(B^{n-D}).
\end{equation}
\end{conjecture}

For fixed $t$, continuity replaces $J_F(t/B^D)$ by $J_F(0)$.
In particular the conjecture contains the fixed-level problem
in Birch's original range $r(F)>2C_D$.
Corollary~\ref{cor:conditional-ball} proves the assertion under
Hypothesis~\ref{hyp:minor} for all nonnegative test weights.
Theorem~\ref{thm:entire} proves it when
$r(F)>3K_D+4D2^{D-1}$. Theorems~\ref{thm:diagonal},
\ref{thm:mixed}, \ref{thm:trace} and \ref{thm:linear-block} give
additional cases, the last including forms of rank $K_D+1$.
Theorems~\ref{thm:h5-pencil} and~\ref{thm:h5-paired} prove
Hypothesis~\ref{hyp:minor} by two different moment estimates.
Corollary~\ref{cor:h5-ball} explains why these estimates also give
the ball formula without a separate rank assumption. The general implication from
$r(F)>K_D$ remains open here.

Classical differencing by itself does not remove this issue. After
differencing, the indicators of friability at shifted arguments remain
in the sums. Discarding them inside an absolute value does not preserve
cancellation. Nor can an unrestricted Weyl estimate be extended
uniformly to arbitrary bounded coordinate weights. For a diagonal
phase, choosing $w_j(x_j)=\e(-\alpha a_jx_j^D)$ cancels every factor
of that phase. Distribution in fixed residue classes establishes the
major arcs but provides no such general minor-arc bound. A linear change
of variables can also destroy coordinatewise friability.

Some rank restriction is essential. For example,
$F(x_1,x_2,x_3)=x_1^3-x_2^3+x_3^3$ is projectively nonsingular and
$F(m,m,1)=1$. For fixed $u>1$, the signed $B^{1/u}$-friable integers
$m$ with $2m^2+1\le B^2$ give $N_1(F,B^{1/u},B)\gg_u B$, although
$n-D=0$. This example lies outside the rank range of
Conjecture~\ref{conj:fixed}.

\begin{samepage}
For diagonal forms, Theorem~\ref{thm:polylog} gives an asymptotic
formula over an interval of friability bounds starting at a
sufficiently large logarithmic power. For general forms,
Theorem~\ref{thm:polylog-transfer} isolates the weighted local and
minor-arc assertions needed for each fixed $A>1$. Any extension
toward the logarithmic boundary must also account for the
accumulating families in Propositions~\ref{prop:paired-obstruction}
and \ref{prop:log-family}.
\end{samepage}

\subsection{Joint friability of selected coordinates}

There is a partial result for every general form with a small
surplus of rank over $K_D$. It gives an explicit range of fixed
powers for a lower bound, without the unspecified fibre constant
in Corollary~\ref{cor:existence}. Write
\[
 c_B(t)=\Sf_F(t)J_F(t/B^D),\quad q_\eta=\rho(1/\eta),\quad
 p_\eta=1-q_\eta.
\]
For $I\subset\{1,\ldots,n\}$ let $N_{t,I}$ count solutions
in the ball of radius $B$ with $x_i\in\mathcal S_\pm(B^\eta)$
for $i\in I$ and all other coordinates unrestricted.

\begin{proposition}\label{prop:marginal}
Let $r=r(F)>K_D$. For $|I|<r-K_D$ we have
\begin{equation}\label{eq:marginal}
 B^{D-n}N_{t,I}=q_\eta^{|I|}c_B(t)+o(1)
\end{equation}
uniformly for $\eta_1\le\eta\le1$ with $\eta_1>0$ fixed
and all $t\in\Z$.
\end{proposition}
\begin{proof}
Write the coordinates as $(x,z)$ with $x$ indexed by $I$ and
put $a=|I|$. The form
$H(x,z,z')=F(x,z)-F(x,z')$ is obtained from the difference
of two disjoint copies of $F$ by imposing $a$ independent linear
equalities. Lemma~\ref{lem:rank-drop} after a linear change of
coordinates gives $r(H)\ge2r-2a>2K_D$.
For a smooth test weight $w$ the normalized exponential sum
with the indicated restrictions on $x$ has square modulus
bounded, by Cauchy--Schwarz in $x$, by a constant times
\[
 B^{-(2n-a)}S_{H,W}(\alpha;B),
 \qquad W(x,z,z')=w(x,z)\overline{w(x,z')}.
\]
Indeed there are $O_w(B^a)$ possible $x$, and after
Cauchy--Schwarz we enlarge the sum of squares to all $x$.
The fractional moment argument in the proof of
Theorem~\ref{thm:linear-block} gives the required absolute
minor-arc estimate. For fixed $0<\eta<1$, on fixed arcs use
Lemma~\ref{lem:fixed-modulus} in the $a$ restricted coordinates
and ordinary Riemann sums in the others. This yields the factor $q_\eta^a$.
The truncation and ball approximation of
Theorem~\ref{thm:conditional} and
Lemma~\ref{lem:ball-transfer} are unchanged. At $\eta=1$ use
$N_t(F,B,B)\le N_{t,I}\le M_t(F,B)$, Theorem~\ref{thm:dense}
and \eqref{eq:unrestricted-ball}. Monotonicity and a finite
mesh now give uniformity in $\eta$.
\end{proof}

\begin{corollary}\label{cor:explicit-eta}
Suppose $j=\lfloor(r(F)-K_D)/2\rfloor\ge1$. For every fixed
\[
                 \exp(-j/n)<\eta<1
\]
there exists $c=c(n,j,\eta)>0$ such that, uniformly in $t\in\Z$,
\[
 B^{D-n}N_t(F,B^\eta,B)\ge c\,c_B(t)+o_{F,\eta}(1).
\]
In particular for fixed $t$ with $\Sf_F(t)J_F(0)>0$ the count
has order $B^{n-D}$ throughout this interval.
\end{corollary}
\begin{proof}
Set $p=p_\eta$ and let $Z$ have the binomial law with parameters
$n,p$. For each unrestricted solution let $X$ be the number of
coordinates which are zero or fail the friability condition.
For each set of $h\le2j-1<r(F)-K_D$ distinct coordinates,
inclusion--exclusion and Proposition~\ref{prop:marginal} give
normalized mass
\[
 c_B(t)\sum_{a=0}^h(-1)^a\binom ha q_\eta^a+o(1)
 =c_B(t)p^h+o(1)
\]
for failure at all $h$ coordinates. Expanding powers of $X$ and
using idempotence of indicators, we obtain for every fixed polynomial
$P$ of degree at most $2j-1$
\[
 B^{D-n}\!\!\sum_{\substack{\mathbf x\in\Z^n,\ F(\mathbf x)=t\\
                         \|\mathbf x\|_2\le B}}\!\!P(X)
   =c_B(t)\,\mathbb E P(Z)+o(1).
\]
Since $j/n\le1/2$, we have $\eta>1/2$ and
$p=-\log\eta<j/n$. Consider the polynomial
\[
 K(x)=\binom nj^{-1}\sum_{a=0}^j
       \binom xa\binom{n-x}{j-a}\left(-\frac{1-p}{p}\right)^a .
\]
It is orthogonal under this binomial law to polynomials of degree
less than $j$. Indeed write $Z=\sum_i Z_i$ with independent
Bernoulli variables of mean $p$. Then $K(Z)$ is the average over
$j$-subsets $S$ of $\prod_{i\in S}(1-Z_i/p)$. A monomial of
degree less than $j$ misses at least one centred factor.
Now $K(0)=1$ and $K(1)=1-j/(np)<0$. Choose a root
$\lambda\in(0,1)$ and put
\[
 g(x)=-\lambda K(x)/(x-\lambda),\qquad P(x)=(1-x)g(x)^2 .
\]
This polynomial $P$ has degree at most $2j-1$, equals one at
zero and is nonpositive at positive integers. Orthogonality gives
$\mathbb E[(Z-\lambda)g(Z)^2]=0$, so
\[
 \mathbb E P(Z)=(1-\lambda)\mathbb E g(Z)^2
       \ge(1-\lambda)(1-p)^n>0.
\]
Take $c=\mathbb E P(Z)$. The upper bound for the last assertion
follows from the unrestricted count.
\end{proof}

\section{Minor arcs for forms in two blocks}\label{sec:newminor}

We begin with two sufficient conditions for Hypothesis~\ref{hyp:minor}.
The first uses the dimensions of singular loci in a family of
directional derivatives. The second applies to paired powers and can
hold even below the rank in Theorem~\ref{thm:conditional}.

Some restriction is necessary. Take $n=1$, $F(x)=x^D$ and a nonzero
nonnegative smooth weight supported in $(0,1)$. By orthogonality and
Lemma~\ref{lem:fixed-modulus} with $q=1$,
$\int_\T |S_{\eta,w}|^2\dd\alpha\gg_{\eta,w} B$.
The major arcs of fixed height $T$ contribute $O_{T,w}(B^{2-D})$.
Since $\|S_{\eta,w}\|_\infty\ll_w B$, the normalized minor-arc
integral in \eqref{eq:minor-hyp} is $\gg_{\eta,w}B^{D-1}$ for large $B$
depending on $T$. This example lies outside the proposed range
$r(F)>K_D$.

\subsection{Two criteria for a partition}
Let $F$ have degree $D\ge3$ and write its variables as $(x,z)$ with
$x$ of length $s\ge1$, $z$ of length $m\ge1$, and $s+m=n$.
In this section we use plain letters for the two vectors and their
shifts, and boldface for a tuple of shifts. Throughout this
section write $\dd\nu_B(\alpha)=B^D\dd\alpha$. For fixed $L\ge1$ put
\begin{equation}\label{eq:h5-envelope}
 U_B^*(\alpha)=B^{-n}\sup_{|f|,|g|\le1}
 \left|\sum_{x,z} f(x)g(z)\e(\alpha F(x,z))\right|,
\end{equation}
where $x,z$ run through the integer points of their respective boxes
$[-LB,LB]^s$, $[-LB,LB]^m$. The supremum is pointwise in $\alpha$.
Here $f,g$ are complex-valued, and the supremum is continuous
since the coefficient sets are compact. Under either of the two
criteria below we shall prove, for some $\kappa>0$, that
\begin{equation}\label{eq:h5-result}
 \int_{\mfr_T(B)}U_B^*(\alpha)\dd\nu_B(\alpha)
 \ll_{F,L} T^{-\kappa}\qquad(2\le T\le B^{D/2}).
\end{equation}
This implies Hypothesis~\ref{hyp:minor} for every fixed
$0<\eta<1$. Choose $L$ with $\supp w\subset(-L,L)^n$.
Fourier inversion of $w$ separates its linear phases between the
blocks, and the two friability indicators are admissible in
\eqref{eq:h5-envelope}. Thus
$B^{-n}|S_{\eta,w}|\le\|\widehat w\|_1 U_B^*$.

For $u\in\C^s$ let
\[
 \mathbf A(z)=\nabla_x F(0,z),\qquad G_u(z)=u\cdot\mathbf A(z),\qquad
 d_j=\operatorname{codim}_{\C^s}\{u:r(G_u)\le j\}
 \quad(0\le j\le m).
\]
Ranks of forms in $z$ are computed in $m$ variables, with
$r(0)=0$. The ranks are taken over $\C$ unless a subscript $p$
specifies reduction modulo a prime.

\begin{theorem}\label{thm:h5-pencil}
Suppose there exist real numbers $a>2D$, $b>4D$ such that
\begin{equation}\label{eq:h5-test}
 \frac{d_j}{a}+\frac{j}{b}\ge1\quad(0\le j\le m),
 \qquad \frac4a+\frac{K_D-4}{b}<1 .
\end{equation}
Then \eqref{eq:h5-result} holds. If also $r(F)>K_D$, the
full range $(\log B)^A\le y\le B$ in \eqref{eq:mixed-main}
is admissible for all sufficiently large fixed $A$.
\end{theorem}

Only the terms of degree one in $x$ enter \eqref{eq:h5-test}.
All the other mixed terms may be present.
A convenient sufficient condition is
\begin{equation}\label{eq:h5-inc}
 \operatorname{codim}_{\C^s\times\C^m}
 \{(u,z):\nabla_z G_u(z)=0\}>K_D .
\end{equation}
On the stratum $r(G_u)=j$ the $z$-fibre has dimension $m-j$.
If $e_j$ is the codimension of that stratum, taken as $+\infty$
for an empty stratum, then $d_j=\min_{i\le j}e_i$. The codimension
in \eqref{eq:h5-inc} is therefore
$\min_j(e_j+j)=\min_j(d_j+j)$. Taking $a=b$ equal to this minimum
works since $K_D\ge4D$. For \eqref{eq:linear-block} the minimum
is at least $r(H)/2$ by the rank comparison in the proof of
Theorem~\ref{thm:linear-block}.

\begin{corollary}\label{cor:h5-generic}
Suppose $2D<s\le m$, $m>4D$ and
\begin{equation}\label{eq:h5-generic}
                 \frac4s+\frac{K_D-4}{m}<1.
\end{equation}
There is a nonempty Zariski-open subset of the space of forms of
degree $D$ in $s+m$ variables on which every integral form satisfies
\eqref{eq:h5-result}. The subset may be chosen to consist of
projectively nonsingular forms. Sufficient choices are
\[
 \begin{array}{c|rrrrrr}
 D&3&4&5&6&7&8\\ \hline
 s&10&14&19&26&36&49\\
 m&14&34&71&142&280&549\\
 n&24&48&90&168&316&598
 \end{array}
\]
\end{corollary}
\begin{proof}
In the product of the coefficient space with
$\mathbf P^{s-1}\times\mathbf P^{m-1}$ consider
$\nabla_z G_u(z)=0$. At each fixed pair $([u],[z])$ these are $m$
independent linear conditions on the coefficients. Indeed the map to
$G_u$ is surjective, and evaluation of the gradient at a nonzero point
is surjective by a linear change of coordinates and the monomials
$z_1^{D-1}, z_1^{D-2}z_i$ for $2\le i\le m$. The general projective
fibre over the coefficient space thus has dimension at most $s-2$.
This condition is open by properness and upper semicontinuity.

For $j<m$ the nonzero parameters of rank at most $j$ give projective
fibres in $z$ of dimension at least $m-j-1$. Passing back to affine
parameters and including $u=0$ gives $d_j\ge\min(s,m-j)$.
Thus $d_j/s+j/m\ge1$, also for $j=m$. Apply
Theorem~\ref{thm:h5-pencil} with $a=s,b=m$. The nonsingular locus
is nonempty and open, so the intersection is nonempty. On it
$r(F)=s+m>K_D$, since \eqref{eq:h5-generic} and $s\le m$ imply
$K_D/m<1$. Thus the full range in Theorem~\ref{thm:h5-pencil}
also applies.
\end{proof}

For example the bound on $d_j$ holds if
$A_i(z)=\sum_{\ell=1}^m c_{i\ell}z_\ell^{D-1}$ and every $s$ columns
of $(c_{i\ell})$ are independent. Indeed $r(G_u)$ counts the nonzero
coefficients, and any specified $m-j$ vanishing coefficients impose
$\min(s,m-j)$ independent conditions. In the cubic case $(s,m)=(10,14)$
gives $4/10+8/14=34/35$. These conditions depend on the form as
well as its number of variables.

For the second criterion recall $R_d$ from \eqref{eq:RD} in degree
$d\ge3$ and put $R_2=4$.
\begin{theorem}\label{thm:h5-paired}
Let $d=D-1$, $m=s$, and let
\[
 F(x,z)=P(x)+Q(z)+\sum_{i=1}^s c_i x_i z_i^d,\qquad
 c_i\in\Z\setminus\{0\},
\]
with arbitrary integral pure parts of degree $D$, possibly zero.
If $s>\max(2D,R_{D-1})$, then \eqref{eq:h5-result} holds.
In degrees $D=3,4,5,6,7,8$ the respective sufficient values of
$s$ are $7,9,15,23,34,47$.
\end{theorem}

When $P=0$ the rank is exactly $s$ since the $x$ derivatives force
$z=0$, where all the other derivatives vanish. In particular
the cubic example with $s=7$ and $P=0$ has rank seven.
The weighted and sharp-ball fixed-power formulae in this section
follow from \eqref{eq:h5-result} itself, as proved below.

\subsection{Passing from a moment to the fixed minor arcs}

\begin{lemma}\label{lem:h5-scale}
Suppose the mixed part of $F$ is nonzero. If for some $0<\beta<1$
and every $\varepsilon>0$ one has
\begin{equation}\label{eq:h5-frac}
                 \int_\T (U_B^*)^\beta\dd\nu_B
                    \ll_{\varepsilon,F,L}B^\varepsilon,
\end{equation}
then \eqref{eq:h5-result} holds.
\end{lemma}
\begin{proof}
The box form $G$ in \eqref{eq:box-form} is nonzero. Inserting smooth
product cutoffs equal to one on the boxes and extending the functions
by zero, we obtain from \eqref{eq:box-cs} and \eqref{eq:balanced-weyl}
\[
 \sup_{\alpha\in\mfr_R(B)} U_B^*(\alpha)
 \ll (\log(2B))^{C}R^{-\delta},\qquad
 \delta=r(G)/(4C_D)>0,\qquad 1\le R\le B^{D/2}.
\]
In the balanced approximation, either the denominator exceeds $R$
or $qB^D|\alpha-a/q|>R$. Consequently, for $R\ge2$ and
$R\le B^{D/2}$,
\begin{equation}\label{eq:h5-deep}
 \int_{\mfr_R(B)} U_B^*\dd\nu_B
 \ll_{\varepsilon} B^\varepsilon R^{-\delta(1-\beta)}.
\end{equation}
For $B\le R^4$ this is $\ll R^{-\kappa}$ by taking $\varepsilon$
small enough, with any fixed $0<\kappa<\min(1,\delta(1-\beta))$.

Suppose $B>R^4$, put $N=R^4$, and consider a point of
$\Mfr_{2R}(B)\setminus\Mfr_R(B)$ written
$\alpha=a/q+\gamma/B^D$, with $q\le2R$ and $q|\gamma|\le2R$.
Send each integer $v$ in $[-LB,LB]$ to an integer $v'$ in
$[-LN,LN]$ congruent to $v$ modulo $q$ minimizing
$|v/B-v'/N|$, breaking ties to the left. This distance is at most
$q/N$, including at the ends. At most $1+2B/N$ integers go to
a given $v'$ since they are spaced by $q$. Apply the map in
each coordinate, denoting the resulting block maps by $\pi_X,\pi_Z$.
The new coefficient
\[
 f'(x')=(N/B)^s\sum_{\pi_X(x)=x'} f(x)
\]
is bounded by $3^s$, and the corresponding $g'$ by $3^m$.
The rational phase is unchanged. Homogeneity and the bounded
derivatives of $F$ on the box give a phase error $O_F(|\gamma|q/N)$,
with dependence on $L$ understood. Hence
\[
 U_B^*(a/q+\gamma/B^D)
 \le 3^n U_N^*(a/q+\gamma/N^D)+O(R/N).
\]
The arcs of height $2R$ are disjoint at both scales since
$8R^2<N^D$. The map preserves the shell and the normalized measure
$\dd\gamma$. Its integrated error is $O(R^3/N)=O(R^{-1})$.
Indeed the normalized measure of the shell is at most
$\sum_{q\le 2R}4R\varphi(q)/q\le8R^2$.
Use \eqref{eq:h5-deep} at $N$ for the other term.
Sum over $R=2^jT$ while $R\le B^{D/2}$. At the final such $R$,
$B\le R^4$ and \eqref{eq:h5-deep} handles the entire complement.
This proves \eqref{eq:h5-result}.
\end{proof}

\begin{corollary}\label{cor:h5-ball}
Whenever \eqref{eq:h5-result} holds for every fixed $L\ge1$,
\eqref{eq:conditional-asymptotic} and \eqref{eq:conditional-ball}
hold with no further rank condition. Both errors are uniform for
$t\in\Z$ and $\eta_1\le\eta\le1$ for each fixed $0<\eta_1<1$.
\end{corollary}
\begin{proof}
The Fourier bound after \eqref{eq:h5-result} proves
Hypothesis~\ref{hyp:minor} for every nonnegative smooth weight
and each fixed $0<\eta<1$. Apply Lemma~\ref{lem:auto} with
$K=\{1\}$. In particular, both local factors converge absolutely
for smooth weights, and the ball density exists and is continuous.

At $\eta=1$, Lemma~\ref{lem:variable-local} with $y=B$ gives the
same fixed-arc limit as \eqref{eq:fixed-major}, with $\rho(1)=1$
and $H_B=\lfloor B\rfloor$. This covers smooth weights whose support
extends beyond the unit ball. The bound \eqref{eq:h5-result} still
applies. The truncation in Theorem~\ref{thm:conditional} and the
smooth approximations \eqref{eq:auto-squeeze} give both formulae
at this endpoint. For nonnegative weights and the ball, squeeze
the counts between consecutive values of a finite mesh in $\eta$.
The local factors are bounded uniformly in $t$ and
$\eta\mapsto\rho(1/\eta)^n$ is uniformly continuous on $[\eta_1,1]$.
Letting the mesh size tend to zero gives the stated uniformity.
Take differences of nonnegative smooth weights for the signed case.
\end{proof}

\subsection{A first difference in one block}
\begin{proof}[Proof of Theorem~\ref{thm:h5-pencil}]
Let $V_B(\alpha)$ be $B^{-n}$ times the supremum of the absolute
sum in \eqref{eq:h5-envelope} with the pointwise restrictions
replaced by
\[
 B^{-s}\sum_x|f(x)|^2\le1,\qquad B^{-m}\sum_z|g(z)|^2\le1.
\]
Thus $U_B^*\ll_L V_B\ll_L1$. The use of the stronger norm will also
give the last assertion of the theorem.

\emph{The parameter sets.}
For a prime $p$ and an integral form $G$ in $m$ variables write
$r_p(G)=m-s_p(G)$, with $s_p(G)$ as in the proof of
Theorem~\ref{thm:dw}. Uniformly for all sufficiently large $p$,
$1\le H$ and $2CH<p$, where $C\ge1$ is fixed, we have
\begin{equation}\label{eq:h5-ranks}
 \#\{u\in\Z^s:\|u\|_\infty\le CH,\ r_p(G_u)\le j\}
       \ll_{F,C} H^{s-d_j}.
\end{equation}
For $j<m$ the rank condition amounts to a projective critical
locus in $z$ of dimension at least $m-j-1$. This is a closed
condition on $u$ by upper semicontinuity for the projective family
over affine parameter space over $\Z$. Its defining equations have
bounded degree, since the family is fixed. The locus is a cone.
Projectivizing in $u$ shows that its dimension cannot exceed the
characteristic-zero dimension away from finitely many primes.
For $j=m$ the condition
is vacuous. Finally a variety of bounded degree and dimension $e$
has $O(H^e)$ points in such a box. Indeed, on each positive-dimensional
irreducible component slice by a nonconstant coordinate and induct
on dimension, using the degree bound for the hyperplane sections.
Reduction of the box modulo $p$ is injective.

\emph{Choice of moduli.}
Write $\lambda=4/a+(K_D-4)/b<1$. Choose $\tau>0$ sufficiently
small and then $\lambda<\beta<1$ sufficiently close to one so that
\[
  2(D+\tau)<a,\qquad 4(D+\tau)<b,\qquad
                 (D+\tau)\beta>D .
\]
In this proof and the proof of Proposition~\ref{prop:h5-higher},
$T$ is a parameter in the large-value estimate, independent of the arc height
in \eqref{eq:h5-result}. For $1\le T\le B^{D+\tau}$ set
\[
 H=T^{2/a},\qquad L_i=T^{2^i/b}\quad(1\le i\le D-2).
\]
Let $k$ be the largest $i\le D-2$ with $L_i\le\sqrt B$, so $k\ge1$.
Set $P=(B/L_k)^2$. We use distinct products
\[
 q=p\,m_1\cdots m_k,\qquad P<p\le2P,\quad
 \frac{B}{2H}<m_1\le\frac B H,\quad
 \frac{B}{2L_i}<m_i\le\frac B{L_i}\quad(2\le i\le k)
\]
of primes, allowing repetitions among the factors.
All defining intervals have length at least a fixed positive power
of $B$. In particular $p>B$ and $H\le B^{1-c}$ for a fixed $c>0$.
For $1\le j\le D-2$ define
\[
 \mathcal V_j=\left(\frac B{L_j}\right)^2\frac B H\prod_{i=2}^j\frac B{L_i}
 =B^{j+2}T^{-(2/a+(2^{j+2}-4)/b)}.
\]
Then $\mathcal V_k\ge \mathcal V_{D-2}=B^DT^{-\lambda/2}$,
since $\mathcal V_i/\mathcal V_{i-1}=B/L_i^2<1$ for $i>k$.
There are $\gg \mathcal V_k/(\log(2B))^D$ distinct products by unique
factorization and the prime number theorem. Each is comparable to
$\mathcal V_k$ and has $\varphi(q)\gg_D q$. The covering calculation in
Lemma~\ref{lem:trace-moment}, using these products in place of its
$\mathcal Q$, gives
\begin{equation}\label{eq:h5-cover}
 \operatorname{meas}\{\alpha:\text{no reduced }c_0/q
       \text{ within }B^{-D}\}
 \ll B^D \mathcal V_k^{-2}(\log(2B))^{2D+3}
 \ll B^{-D}T^{\lambda}(\log(2B))^{2D+3}.
\end{equation}
Here $q$ ranges only over the specified products.

\emph{Removing the weights.}
At a covered point put $\alpha=c_0/q+\xi$ modulo one with
$|\xi|\le B^{-D}$. Take a smooth nonnegative cutoff $\chi(z/B)$
equal to one on the $z$ box, and extend both functions by zero.
Split $x$ into classes modulo $m_1$. Apply Cauchy--Schwarz first
in $z$, removing $g$, then over the $m_1^s$ residue classes.
Writing the other variable in the square as $x+m_1u$, this gives
\begin{align*}
 &\left|B^{-n}\sum_{x,z} f(x)g(z)\e(\alpha F(x,z))\right|^2\\
 &\quad\le m_1^s B^{-2s}\sum_{u,x}|f(x+m_1u)f(x)|
 \left| B^{-m}\sum_{z\in\Z^m}\chi(z/B)
   \e\bigl(\alpha(F(x+m_1u,z)-F(x,z))\bigr)\right|.
\end{align*}
Only $\|u\|_\infty\le 4LH$ occurs, and for each $u$ the sum of
the products of the two absolute weights over $x$ is at most $B^s$ by
Cauchy--Schwarz. The displacement $\xi$ enters a smooth weight
in $z/B$ with uniformly bounded derivatives since both $x$ points
are in the box. The rational phase has denominator $p m_2\cdots m_k$
and polynomial
\[
 g_{x,u}(z)=\frac{F(x+m_1u,z)-F(x,z)}{m_1}.
\]
This polynomial is integral. Its part of degree $D-1$ in $z$ is
exactly $G_u(z)$. Terms of higher $x$ degree leave only lower
degrees in $z$.

The remaining normalized $z$ sum is
$\ll L_1^{-r_p(G_u)}$ uniformly in $x,u$. For clarity, apply the
backwards induction of Theorem~\ref{thm:dw} starting at index one
with this polynomial. At each $i=2,\ldots,k$ difference in the
$z$ variables using $m_i v$ with $\|v\|_\infty<L_i$.
The leading form becomes its directional derivative. At the last
index the frequency is $c_0/p$ and $\sqrt p/B\le\sqrt2/L_k$.
The completion estimate of \cite[Lemma~2.3]{DW} therefore gives
$O(L_k^{-r_p(G')})$, where $G'$ is the final homogeneous
part of degree $D-k$. A zero leading
form modulo $p$ costs only the trivial bound. The shift average of
\cite[Lemmas~2.2 and~2.4]{DW} and $L_i=L_{i-1}^2$ give the stated
bound by descent. When $k=1$ only the completion is needed.
All steps use $p$-ranks until the first shift is averaged.

Using \eqref{eq:h5-ranks}, the first difference now gives
\begin{align*}
 V_B(\alpha)^2
 &\ll H^{-s}\sum_{\|u\|_\infty\le4LH} L_1^{-r_p(G_u)}
 \ll\sum_{j=0}^m H^{-d_j} L_1^{-j}\\
 &\ll \sum_{j=0}^m T^{-2(d_j/a+j/b)}
 \ll T^{-2}.
\end{align*}
In particular this estimate is simultaneous in the two block
weights. The separate choices of $H$ and $L_1$ account for the
two different denominators in \eqref{eq:h5-test}.

\emph{Integration.}
With $v_0=C_*B^{-D-\tau}$, split the distribution integral for
$V_B^\beta$ at $v_0$. For $v_0\le v\le C_*$ put $T=C_*/v$
in \eqref{eq:h5-cover}, with $C_*$ sufficiently large. We get
\[
 \int_\T V_B^\beta\dd\nu_B
 \ll B^D v_0^\beta+
 (\log(2B))^{2D+3}\int_{v_0}^{C_*}v^{\beta-1-\lambda}\dd v .
\]
The first term is bounded since $(D+\tau)\beta>D$, and the integral
is bounded since $\beta>\lambda$. This proves \eqref{eq:h5-frac}.
As $d_0\ge a>0$ the mixed part is nonzero, and
Lemma~\ref{lem:h5-scale} proves \eqref{eq:h5-result}.

For the logarithmic-power range, the same box inequality as in
Lemma~\ref{lem:h5-scale} applies to $V_B$ by its $L^2$ formulation.
Hence
\[
 \int_{\mfr_R(B)}V_B\dd\nu_B
 \ll (\log(2B))^{C'}R^{-\delta(1-\beta)}
 \qquad(1\le R\le B^{D/2}).
\]
This implies \eqref{eq:trace-shell} for every fixed cutoff
$\chi_0$ there. For example, multiplying an $L^2(\mu_X)$ input
by the product cutoff converts it to a function of normalized
counting $L^2$ norm $\ll_{\chi_0}\|f\|_{L^2(\mu_X)}$ on a larger
box. The exponents are independent of the box and the cutoff.
Lemma~\ref{lem:projection} now applies under $r(F)>K_D$.
\end{proof}

\begin{corollary}\label{cor:h5-lift}
Let $H$ be an integral degree-$D$ form in $s$ variables with
$r(H)>K_D$. In $2s$ variables suppose the part of $F$ linear in
$x$ is $x\cdot\nabla H(z)$. Then \eqref{eq:h5-result} and
\eqref{eq:mixed-main} hold, the latter for sufficiently large
fixed $A$. This includes $F(x,z)=H(x+z)$, of rank exactly $r(H)$.
\end{corollary}
\begin{proof}
Set $u=z$ in the incidence in \eqref{eq:h5-inc}. Euler's identity
gives $(D-1)\nabla H(z)=0$. Cutting a cone by a linear subspace
cannot increase its codimension in the new ambient space, by the
dimension theorem. Hence the codimension in \eqref{eq:h5-inc} is
at least $r(H)$. Also, upon setting $x=0$ the $x$ derivatives of
$F$ alone impose $\nabla H(z)=0$, whence $r(F)\ge r(H)$.
For $H(x+z)$ the linear change $(x,z)\mapsto(x+z,z)$ gives equality.
For example, take $D=3$ and $H(z)=\sum_{i=1}^{13}z_i^3$.
The resulting form has $26$ variables and rank $13=K_3+1$.
\end{proof}

\subsection{Several differences before removing the last weight}
For an integer $1\le h\le D-2$ take $u_1\in\C^s$ and
$u_2,\ldots,u_h\in\C^n$. If $\partial_v$ denotes directional
differentiation in $(x,z)$, define
\[
 G_{\mathbf u}(z)=
 (\partial_{u_h}\cdots\partial_{u_2}\partial_{(u_1,0)}F)(0,z),
 \qquad
 \mathcal R_h=\operatorname{codim}
 \{(\mathbf u,z):\nabla_z G_{\mathbf u}(z)=0\}
\]
in the product of the indicated shift spaces and $\C^m$.
For $h=1$ this is the codimension in \eqref{eq:h5-inc}.
These codimensions are nondecreasing. Indeed, in passing from $h-1$
to $h$ restrict $u_h$ to $(0,z)$ in the gradient equations,
after differentiating. Euler's identity gives the previous
equations multiplied by $D-h$.

\begin{proposition}\label{prop:h5-higher}
If for some $1\le h\le D-2$ one has
\begin{equation}\label{eq:h5-higher}
 \mathcal R_h>\max\{K_D,D2^{h+1}\},
\end{equation}
then \eqref{eq:h5-result} holds.
\end{proposition}
\begin{proof}
Put $r=\mathcal R_h$ and take $a=b=r$ in the choice of moduli
above. Choose $\tau>0$ so small that $2^{h+1}(D+\tau)<r$ and
then $\max(K_D/r,D/(D+\tau))<\beta<1$. Write
$H_i=T^{2^i/r}$ including $H_0=T^{1/r}$. We have $H_i=L_i$ for $i\ge1$,
$H_1=H$ and $H_h\le\sqrt B$, so $k\ge h$.
The covering bound \eqref{eq:h5-cover} has exponent $\lambda=K_D/r$.

Work with the pointwise bounds on the weights in \eqref{eq:h5-envelope}.
After the first Cauchy--Schwarz step keep the sum in $x$ inside the
absolute value for each $u_1$. Thus the normalized square is
$\ll H_1^{-s}\sum_{u_1}|\Sigma_1(u_1)|$, where $\Sigma_1$ is the
$B^{-n}$-normalized sum in $x,z$ with the two shifted $x$ weights,
the smooth $z$ cutoff and the differenced phase. The frequency
is $c_0m_1/q$ after the displacement is absorbed.
At steps $2\le i\le h$ apply the shift inequality in all $n$
coordinates, with shift $m_i u_i$ and $\|u_i\|_\infty\le C H_i$.
As in the first step, splitting into residue classes modulo $m_i$
and applying Cauchy--Schwarz gives
\[
 |\Sigma_{i-1}|^2\ll H_i^{-n}\sum_{u_i}|\Sigma_i| .
\]
Here $\Sigma_i$ has the same normalization and is formed by
multiplying a translate of the previous summand by its complex
conjugate at the original point. The polynomial difference is
divided by $m_i$ and the frequency multiplied by $m_i$.
The nonsmooth weights still depend only on $x$ and are bounded
by one. All displacement and cutoff factors have bounded
derivatives in $z/B$ uniformly in the shifts, since $m_iH_i\le B$.

At step $h$ take absolute values after summing in $z$, and
bound the remaining $x$ weights trivially. The degree $D-h$ part
in $z$ is $G_{\mathbf u}$, since each divided difference
differentiates the top part and the terms still containing $x$
have smaller $z$ degree. Completion and descent in $z$ as above
therefore give $|\Sigma_h|\ll H_h^{-r_p(G_{\mathbf u})}$.

For a fixed prefix $u_1,\ldots,u_i$ let $r_i$ be the codimension
of the remaining fibre of the incidence defining $\mathcal R_h$,
over $\overline{\mathbf F}_p$, in the remaining shifts and $z$.
Thus $r_h=r_p(G_{\mathbf u})$ and $r_0\ge r$ for all sufficiently
large $p$. Given a prefix of length $i-1$, write $e_i$ for the
dimension of the $i$th shift space. The locus of $u_i$ with
$r_i\le j$ has codimension at least $(r_{i-1}-j)_+$ by the
fibre dimension theorem. Indeed the remaining fibres over that
locus have dimension at least the remaining ambient dimension
minus $j$. These are bounded-degree loci uniformly in the prefix
and $p$, by the same projective argument as for \eqref{eq:h5-ranks}.
The equations are homogeneous in the remaining variables and
the prefix can be included among the parameters. The box count gives
\[
 H_i^{-e_i}\sum_{u_i} H_i^{-r_i}
 \ll \sum_{j=0}^{m}H_i^{-j-(r_{i-1}-j)_+}
 \ll H_i^{-r_{i-1}} .
\]
All fibres contain $z=0$, so their codimensions are at most $m$.
Taking the square root at each step and using $H_i=H_{i-1}^2$
now gives $U_B^*(\alpha)\ll H_0^{-r_0}\le T^{-1}$ on the covered
set. Thus the distribution integral has exponent
$\lambda=K_D/r<\beta$ as required. Integration down to a constant
times $B^{-(D+\tau)}$ and
Lemma~\ref{lem:h5-scale} prove the result.
\end{proof}

For example let $D\ge4$ and let the mixed part be
$\sum_{i=1}^s x_i^2z_i^{D-2}$ with $m=s$. The first derivative
test sees the zero map. At $h=2$ the equations are
$u_{1,i}(u_2)_{x_i}z_i^{D-3}=0$ for $1\le i\le s$, up to a nonzero
constant. They have codimension $s$. Thus $s>K_D$ suffices for
$D\ge5$, and $s>32$ suffices for $D=4$.

\subsection{A mean value for dilations}
\begin{proof}[Proof of Theorem~\ref{thm:h5-paired}]
Put $v=\max(d+1,R_d/2)$, so that $s>2v$. Take a nonnegative
smooth compactly supported function $\chi$ at least one on
$[-L,L]$ with $\widehat\chi\ge0$. To obtain it, dilate and
multiply the autocorrelation of a nonzero nonnegative smooth bump
by a positive constant. Take
a nonnegative even smooth compactly supported $\psi$ equal to one
on $[-L,L]$. Write
\[
 g(\theta)=B^{-1}\sum_{z\in\Z}\psi(z/B)\e(\theta z^d),
 \qquad W(\alpha)=B^{-1}\sum_{u\in\Z}\chi(u/B)|g(u\alpha)|^2 .
\]
Both are bounded uniformly in $B$. We will show
\begin{equation}\label{eq:h5-dilation}
                    \int_\T W(\alpha)^v\dd\alpha
                   \ll_\varepsilon B^{-d-1+\varepsilon}.
\end{equation}
The averaging in $u$ supplies a full extra power of $B$.

First,
\begin{equation}\label{eq:h5-two}
 \int_\T |g|^{2v}\ll_\varepsilon B^{-d+\varepsilon},
 \qquad
 \int_\T |g|^v\ll_\varepsilon B^{-(d+1)/2+\varepsilon}.
\end{equation}
For $d\ge3$ the first estimate follows from
Lemma~\ref{lem:endpoint} in degree $d$ and boundedness of $g$.
Partial summation and the triangle inequality in $L^{R_d}$ pass
from initial intervals to $\psi$, treating the two signs separately.
For every $d\ge2$ the second and fourth moments are
$O(B^{-1})$ and $O_\varepsilon(B^{-2+\varepsilon})$, respectively.
Indeed a nonzero difference of two $d$th powers has
$O_\varepsilon(B^\varepsilon)$ representations in the box, since
the difference of the arguments divides it and each fixed nonzero
difference of arguments leaves a nonconstant polynomial equation.
Zero has $O(B)$ representations. For $d=2$, $v=3$ and these facts
give both estimates by boundedness and interpolation.

For $d\ge3$ we have $v\ge2d-2$. For $d=3,4,5$ the corresponding values of $v$ are
$4,7,34/3$, respectively. For $d\ge6$ use $R_d>d(d+1)/2$ and
$d(d+1)/4\ge2d-2$. Interpolating the fourth and $2v$th moments
at $v$ gives the saving
\[
 \frac{2v+d(v-4)}{2v-4}\ge\frac{d+1}2 ,
\]
as claimed.

Let $h=|g|^v$ and write $b_\ell=\widehat h(\ell)$, using the
Fourier series convention with negative sign in the transform.
For every $0<\varepsilon<1$,
\begin{equation}\label{eq:h5-sob}
 \sum_{\ell\ne0}|\ell|^\varepsilon |b_\ell|^2
 \ll B^{d\varepsilon}\int_\T |g|^{2v}.
\end{equation}
Indeed $g$ is a trigonometric polynomial of degree $O(B^d)$.
Bernstein's inequality and H\"older's inequality give
\[
 \|h'\|_2\le v\|g\|_{2v}^{v-1}\|g'\|_{2v}
       \ll B^d\|g\|_{2v}^v .
\]
Here $v>1$ ensures differentiability at zeros. Interpolate the
Parseval identities for $h$ and $h'$ to obtain \eqref{eq:h5-sob}.

The term $u=0$ in $W$ is $O(B^{-1})$. For the remaining sum
apply Jensen's inequality with exponent $v/2$ to obtain
\[
 W(\alpha)^v\ll B^{-v}+|J(\alpha)|^2,\qquad
 J(\alpha)=B^{-1}\sum_{u\ne0}\chi(u/B)h(u\alpha).
\]
Its constant coefficient is $O(|b_0|)$. For $\ell\ne0$,
\[
 \widehat J(\ell)=B^{-1}\sum_{u\mid\ell,\ u\ne0}\chi(u/B)b_{\ell/u},
\]
where both signs of $u$ are included. Squaring by Cauchy--Schwarz,
using the divisor bound and then writing $\ell=ut$ gives
\begin{align*}
 \sum_{\ell\ne0}|\widehat J(\ell)|^2
 &\ll_\varepsilon B^{-2}
 \sum_{0<|u|\ll B}\sum_{t\ne0}|ut|^\varepsilon |b_t|^2\\
 &\ll_\varepsilon B^{-1+(d+1)\varepsilon}
                    \int_\T|g|^{2v}.
\end{align*}
Now use \eqref{eq:h5-two} for this term and $|b_0|^2$, and
$v\ge d+1$ for the omitted term. Renaming $\varepsilon$ proves
\eqref{eq:h5-dilation}.

Absorb both pure phases in the block weights in \eqref{eq:h5-envelope}.
Cauchy--Schwarz in $x$ with the product of the $\chi$ cutoffs
gives a kernel in $z,z'$ whose factors are
\[
 B^{-1}\sum_{u\in\Z}\chi(u/B)
   \e\bigl(c_i\alpha u(z_i^d-(z_i')^d)\bigr)\ge0
\]
by Poisson summation. Hence the absolute $z,z'$ weights can be
majorized by the products of $\psi$ cutoffs, and expanding back in
$u$ gives
\[
                (U_B^*(\alpha))^2\ll\prod_{i=1}^s W(c_i\alpha).
\]
H\"older's inequality, \eqref{eq:h5-dilation} and invariance of
Haar measure under multiplication by a nonzero integer now imply
\[
 \int_\T (U_B^*)^{2v/s}\dd\nu_B
 \ll B^D \prod_{i=1}^s
 \left(\int_\T W(c_i\alpha)^v\dd\alpha\right)^{1/s}
 \ll_\varepsilon B^\varepsilon .
\]
Since $2v/s<1$, Lemma~\ref{lem:h5-scale} finishes the proof.
\end{proof}

\subsection{A pointwise result for every form}

The next estimate requires no rank condition. It also describes
which part of Hypothesis~\ref{hyp:minor} is left after pointwise
cancellation. For a nonzero integral form $H$ of degree $D$ in $l$
variables put
\[
 Z_H(\alpha,h)= B^{-l}
 \sum_{\substack{v\in\mathcal S_\pm(B^\eta)^l\\
                 \|v\|_\infty\le LB}}
          \e\bigl(\alpha H(v)+h(v)\bigr),
\]
where $h$ ranges over arbitrary real polynomials of degree below $D$.

\begin{proposition}\label{prop:h5-point}
For every nonzero $H$ and fixed $0<\eta<1$,
\begin{equation}\label{eq:h5-point}
 \lim_{T\to\infty}\limsup_{B\to\infty}
 \sup_{\alpha\in\mfr_T(B)}\ \sup_{\deg h<D}|Z_H(\alpha,h)|=0 .
\end{equation}
For every $F$ with $2r(F)>K_D$ and every fixed $p>2$ this gives
\begin{equation}\label{eq:h5-high}
 \lim_{T\to\infty}\limsup_{B\to\infty}
 \int_{\mfr_T(B)} |B^{-n}S_{\eta,w}(\alpha;B)|^p\dd\nu_B(\alpha)=0 .
\end{equation}
\end{proposition}
\begin{proof}
We first record an elementary fact about ordinary one-variable
sums on intervals of length $O(B)$. A polynomial of degree $d$
whose leading coefficient $\theta$ tends to an irrational number
gives a sum $o(B)$ uniformly in all lower coefficients. The same
holds if $\theta\to0$ and $|\theta|B^d\to\infty$.
For $d=1$ use the geometric sum. For $d>1$ apply van der Corput's
inequality with shifts up to $J\le B$. The square of the normalized
sum is bounded by a constant times $J^{-1}$ plus the average
absolute normalized correlations for $1\le j\le J$. The
difference has leading coefficient $dj\theta$. In the irrational
case take $J$ fixed, use induction and then let $J$ grow. In the
second case put
\[
 U=\max(1,(|\theta|B^{d-1})^{-1}),\qquad V=\min(B,|\theta|^{-1}),
 \qquad J=\lfloor\sqrt{UV}\rfloor .
\]
Since $V/U\to\infty$, for each fixed $c>0$ the differences with
$cJ\le j\le J$ satisfy the second induction hypothesis uniformly.
The smaller shifts cost $O(c)$, so let $c$ tend to zero.

Consider any sequence $B,T\to\infty$, $\alpha\in\mfr_T(B)$ and
pass to a subsequence on which $\alpha$ converges modulo one.
If the limit is $a/q$, then
$B^D\|\alpha-a/q\|_\T\to\infty$. Splitting into progressions
modulo $q$ removes the rational term in a phase with top
coefficient $b\alpha$, for any fixed nonzero integer $b$.
The preceding argument, also in the irrational case, therefore
gives $o(B)$ for all such ordinary sums. It gives $o(B^k)$ for an
ordinary sum on a box in $k$ variables with top part $\alpha G$,
where $G$ is any fixed nonzero integral form of degree $D$.
Indeed slice along a primitive integral direction $v$ with
$G(v)\ne0$, completing it to a unimodular basis. There are
$O(B^{k-1})$ lines and the intersections are intervals.

If $H$ has a mixed monomial, choose a partition across that
monomial. Apply \eqref{eq:box-cs} with normalized counting measures
on the two boxes, putting $h$ in the kernel. The resulting ordinary
sum has nonzero top form given by the four-term difference of $H$.
The lower terms remain of degree below $D$, so the preceding
box estimate applies.

Otherwise choose a coordinate with coefficient $b\ne0$ and fix
the others. Treat both signs separately. Write $N=\lfloor LB\rfloor$,
$f(j)=\one_{\{P^+(j)\le B^\eta\}}$ for $j\ge1$ and $a(j)$ for the
unit phase with top coefficient $\pm b\alpha$. For any fixed
finite set of primes $\mathcal P$ put $M=\sum_{p\in\mathcal P}1/p$,
$D_{\mathcal P}(j)=\sum_{p\in\mathcal P,\,p\mid j}1$.
Expanding the square shows
$\sum_{j\le N}(D_{\mathcal P}(j)-M)^2\le NM+O_{\mathcal P}(1)$.
For large $B$ we have $f(pj)=f(j)$ for each of these primes, so
\[
 M\sum_{j\le N} f(j)a(j)
 =\sum_{k\le N} f(k)\sum_{\substack{p\in\mathcal P\\pk\le N}} a(pk)
       +O(N\sqrt M)+O_{\mathcal P}(\sqrt N).
\]
By Cauchy--Schwarz the square of the first term on the right is
at most $N(NM+o_{\mathcal P}(N))$. Indeed each off-diagonal
correlation has top coefficient $\pm b(p^D-p'^D)\alpha$,
so the ordinary sum estimate applies. Divide by $MN$ and let
$M\to\infty$ using divergence of the sum of the reciprocals of the
primes. This proves \eqref{eq:h5-point} by the subsequence criterion.

Fourier inversion now gives the corresponding pointwise estimate
for $B^{-n}S_{\eta,w}$. Assume now $2r(F)>K_D$. The second moment
of this normalized sum against $\nu_B$ is bounded uniformly in $B$. By orthogonality and absolute values it is at
most a constant times $B^{D-2n}$ times the unrestricted count for
$F(x)-F(x')=0$ in the doubled box. The rank is $2r(F)>K_D$,
so Theorem~\ref{thm:dw} applies with a smooth majorant. Taking
out the power $p-2$ by the pointwise estimate proves
\eqref{eq:h5-high}.
\end{proof}

\begin{corollary}\label{cor:h5-separated}
Suppose the variables can be written as $u,x_1,\ldots,x_k$,
where $u$ is an auxiliary block (possibly empty) and each $x_i$
is a nonempty block. Suppose
\[
          F=Q(u)+\sum_{i=1}^k P_i(x_i,u),\qquad
          H_i(x_i)=P_i(x_i,0)\ne0 .
\]
Here $Q$ and the $P_i$ are integral homogeneous forms of degree
$D$, with $Q$ allowed to vanish. Collect all pure $u$ terms in $Q$.
Suppose there are positive even integers $p_i$ with
$p_i r(H_i)>K_D$ for each $i$ and $\sum_i 1/p_i>1$.
Then Hypothesis~\ref{hyp:minor} holds.
\end{corollary}
\begin{proof}
Fix a friable $u$ in the box. Fourier inversion of $w$ leaves a product of
normalized sums $Z_i$ of the type in \eqref{eq:h5-point}, one
per block, and a factor of modulus at most one. We claim
$\int_\T |Z_i|^{p_i}\dd\nu_B\ll1$ uniformly in $u$ and the Fourier
parameters. Expand the even power and use orthogonality. Each
Fourier phase has modulus one, and the remaining equation is the
equality of two sums of $p_i/2$ values of $P_i(\cdot,u)$ on
disjoint variables. Its leading form has rank $p_i r(H_i)$ and
its scaled coefficients are bounded since $\|u\|_\infty\ll B$.
Discard the restrictions in the count and use
Theorem~\ref{thm:dw} with a smooth majorant. This proves the claim.
Write $\theta=(\sum_i1/p_i)^{-1}<1$. On the minor arcs keep
$\prod_i|Z_i|^\theta$ for H\"older with exponents $p_i/\theta$.
The remaining powers tend to zero in the order of limits in
\eqref{eq:h5-point}. Summing over $u$ with normalized counting
measure and integrating against $|\widehat w|$ completes the proof.
\end{proof}

The bound \eqref{eq:h5-high} has exponent $p>2$, whereas
Hypothesis~\ref{hyp:minor} needs $p=1$. The measure of the full
circle under $\nu_B$ is $B^D$, so pointwise decay and the second
moment do not justify that passage.

The criteria in Theorem~\ref{thm:h5-pencil} and
Proposition~\ref{prop:h5-higher} depend on a coordinate partition. For instance,
$\mathcal R_h\le\min(s,m)$ since the incidence contains both
$u_1=0$ and $z=0$. Thus \eqref{eq:h5-higher} cannot settle
the general case in $K_D+1$ variables. The pointwise supremum
in \eqref{eq:h5-envelope} also absorbs every pure phase, so
it gives no cancellation for a sum of two pure parts alone.
The implication from $r(F)>K_D$ to Hypothesis~\ref{hyp:minor}
for arbitrary forms remains unresolved here.

\renewcommand{\bibliofont}{\small}

\end{document}